\documentclass[11pt]{article}
\usepackage[margin=1in]{geometry}
\usepackage[T1]{fontenc}
\usepackage{lmodern,microtype}
\usepackage{amsmath,amsthm,xcolor}
\usepackage[hidelinks,hypertexnames=false]{hyperref}
\usepackage[nameinlink,noabbrev]{cleveref}
\numberwithin{equation}{section}
\newtheorem{theorem}{Theorem}[section]
\newtheorem{lemma}[theorem]{Lemma}
\newtheorem{proposition}[theorem]{Proposition}
\newtheorem{corollary}[theorem]{Corollary}
\theoremstyle{definition}

\newtheorem{assumption}[theorem]{Assumption}
\newtheorem{example}[theorem]{Example}

\usepackage{amssymb,mathtools,booktabs,array,graphicx,needspace}
\usepackage[section]{placeins}
\allowdisplaybreaks

\renewcommand{\topfraction}{.93}
\renewcommand{\bottomfraction}{.88}
\renewcommand{\textfraction}{.07}
\renewcommand{\floatpagefraction}{.70}

\newcommand{\E}{\mathbb E}
\newcommand{\dd}{\,\mathrm d}
\newcommand{\KL}{\operatorname{KL}}
\newcommand{\SKL}{\operatorname{SKL}}
\newcommand{\Cov}{\operatorname{Cov}}
\newcommand{\Div}{\operatorname{div}}
\newcommand{\Lip}{\operatorname{Lip}}
\newcommand{\norm}[1]{\left\|#1\right\|}
\hypersetup{pdftitle={Higher-Order Expansions and Bias Correction for Entropic Self-Transport}}
\title{Higher-Order Expansions and Bias Correction\\
for Entropic Self-Transport}
\author{Alex Kokot\thanks{Department of Statistics, University of Washington, Seattle, WA, USA.}
\and Marina Meila\thanks{David R. Cheriton School of Computer Science, University of Waterloo, Waterloo, ON, Canada.}
\and Alex Luedtke\thanks{Department of Health Care Policy, Harvard Medical School, Boston, MA, USA.}}
\date{}
\begin{document}
\maketitle
\begin{abstract}
Entropic optimal transport from a distribution to itself (self-EOT)
has recently been used to estimate densities, scores and diffusion
operators. We compare these estimators with their classical Gaussian
kernel counterparts by expanding the self-EOT potential $f_\varepsilon$
as the regularization parameter $\varepsilon$ tends to zero.
For squared Euclidean cost and a sufficiently regular density $\rho$
on $\mathbb R^d$, we prove
\[
 f_\varepsilon=-\frac{\varepsilon d}{4}\log(\pi\varepsilon)
 -\frac{\varepsilon}{2}\log\rho
 -\frac{\varepsilon^2}{8}\frac{\Delta\sqrt\rho}{\sqrt\rho}
 +o_{L^2(\rho)}(\varepsilon^2).
\]
The quadratic term gives the leading bias of the density estimator
proportional to $e^{-2f_\varepsilon/\varepsilon}$.
For a standard Gaussian, self-EOT halves the leading density and score
biases relative to Gaussian kernel estimation at matched bandwidths.
For other densities, the kernel estimates can be more accurate locally.
Under stronger regularity assumptions on $\rho$, we extend the
expansion to any fixed order. Since the cubic term vanishes, Richardson
extrapolation of the self-EOT log density at just two bandwidths gives
$O(\varepsilon^3)$ errors in density and score. For diffusion operators,
extrapolation yields approximations of any prescribed order.
For any fixed $m\ge1$, we approximate $f_\varepsilon$ to within
$O(\varepsilon^{m+1})$ in $L^2(\rho)$ using $m$ symmetric Sinkhorn
updates, each requiring one Gaussian convolution. For empirical
inputs, the discrepancy between computed and prescribed marginals
bounds the potential error and gives a stopping rule.
\end{abstract}

\par\medskip

\section{Introduction}

A Gaussian kernel density estimate (KDE) places a Gaussian at each
observation and averages the resulting densities. Entropic optimal
transport from a distribution to itself (self-EOT) also uses a
Gaussian kernel when the cost is squared Euclidean distance. It
assigns more weight to nearby pairs of observations, then balances
the weights so that each member of a random pair has the original
distribution. Recent work uses self-EOT to estimate
densities~\cite{LC23,WR}, scores~\cite{Mordant,AHMP} and diffusion
operators~\cite{MC,WR,ChL}.

\begin{figure}
 \centering
 \includegraphics[width=\linewidth]{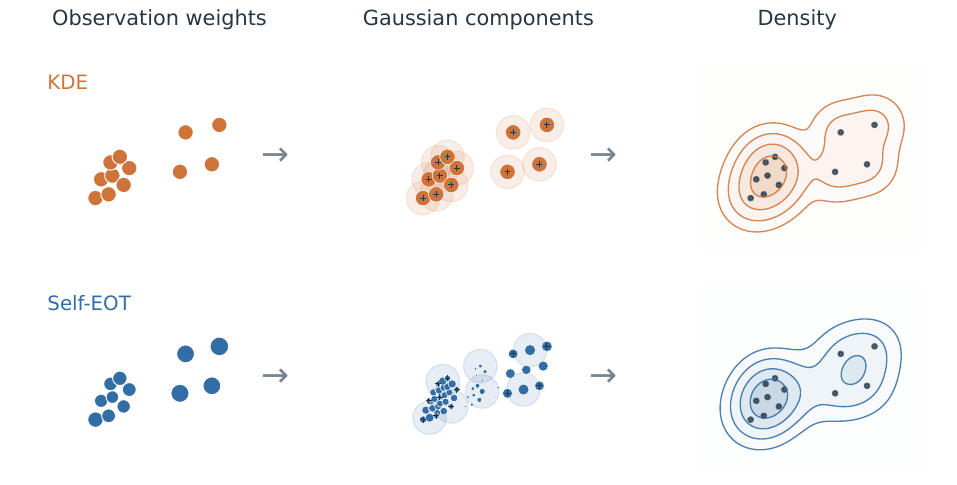}
 \caption{Matching Gaussian widths on twelve observations.
At $\varepsilon=0.8$, the matched KDE and self-EOT both have
Gaussian components with covariance $0.2I_2$. Left, point areas show the observation weights
before and after balancing. Center, KDE places one Gaussian at each
observation. Squaring the balanced mixture gives 12 components at
the observations and 66 at midpoints of distinct pairs. Point areas
show component probabilities and shaded circles mark one standard
deviation for selected components. Right, both densities use the same
contour levels.}
 \label{emp:components}
\end{figure}

To obtain the self-EOT density estimate, we reweight the Gaussians
in the KDE by the factors that balance the pairs, then square the
mixture and normalize. Each cross term is proportional to a Gaussian
centered midway between the two observations with half the original
variance (Figure~\ref{emp:components}). Using the same kernel for
both methods would therefore give self-EOT narrower components.
At matched widths, self-EOT halves the leading density and score
biases for a standard Gaussian population. We show how the comparison
depends on the underlying density and how to reduce the bias.

\Needspace{9\baselineskip}
\subsection{Background}

In optimal transport, the diagonal coupling $Y=X$ matches
a probability distribution to itself at zero cost. Entropic
regularization spreads this coupling while keeping both marginals
fixed. For a probability measure $\mu$ on $\mathbb R^d$ with finite
second moment, the resulting \emph{entropic self-transport} (self-EOT)
problem is
\begin{equation}\label{main:eot}
 \pi_\varepsilon\in\arg\min_{\pi\in\Pi(\mu,\mu)}
 \left\{\int|x-y|^2\dd\pi(x,y)
       +\varepsilon\KL(\pi\Vert\mu\otimes\mu)\right\},
 \qquad \varepsilon>0,
\end{equation}
where $\Pi(\mu,\mu)$ is the set of joint distributions with both
marginals $\mu$ and $\KL$ denotes the Kullback--Leibler divergence.
Self-transport also enters the computation of Sinkhorn
divergences~\cite{GPC,FS} and the construction of coordinates for
manifold learning~\cite{MC,WR,ChL}.

For $(X,Y)\sim\pi_\varepsilon$, the mean displacement $\E[Y-X]$
vanishes, yet the conditional displacement can reveal how the
density varies near $x$. If $\mu$ has a sufficiently regular density $\rho$,
the rescaled conditional displacement
$\tfrac4\varepsilon\E[Y-X\mid X=x]$ converges in $L^2(\rho)$ to
the score $\nabla\log\rho(x)$ as $\varepsilon\downarrow0$~\cite{AHMP}.
This motivates the self-EOT score estimator~\cite{Mordant}
in~\eqref{main:score-conditionals}. Comparing its bias with that
of the KDE score requires the next term in the expansion.

The Gaussian KDE estimates the score through its log gradient
\cite{FH,CM}. Normalizing the Gaussian kernel at each starting
point also gives a random walk~\cite{CL}. To see how balancing
changes Gaussian smoothing, consider the simplest way to generate
a pair of nearby points.

Suppose $X\sim\mu$ has density $\rho$. Adding independent Gaussian
noise with density $p_\varepsilon(z)=(\pi\varepsilon)^{-d/2}e^{-|z|^2/\varepsilon}$
gives a pair $(X,Y)$ with joint density
$\gamma_\varepsilon(x,y)=\rho(x)p_\varepsilon(x-y)$ and marginals
\[
 \int\gamma_\varepsilon(x,y)\dd y=\rho(x),\qquad
 \int\gamma_\varepsilon(x,y)\dd x=(p_\varepsilon*\rho)(y).
\]
Self-EOT requires both marginals to equal $\rho$. To give $x$ and $y$
equal roles, replace $\rho(x)$ in the joint density by the geometric
mean $\sqrt{\rho(x)\rho(y)}$. This leaves the weight unchanged when
$x=y$, precisely where the Gaussian kernel is largest. By symmetry,
the two marginals now agree, but their common value
$\sqrt\rho\,(p_\varepsilon*\sqrt\rho)$ need not equal $\rho$.
Symmetric Sinkhorn scaling~\cite{FS} repeatedly adjusts the weights
at both endpoints to match the prescribed marginal. We show that
the error in this marginal controls the error in the logarithms
of the balancing factors. We can therefore approximate the factors
by matching the marginal one order at a time.

\subsection{Main results and comparisons}

The optimal coupling $\pi_\varepsilon$ in \eqref{main:eot} has the
symmetric Gibbs density~\cite{Nutz}
\begin{equation}\label{main:schrodinger}
 \frac{\dd\pi_\varepsilon}{\dd(\mu\otimes\mu)}(x,y)
 =\exp\!\left(\frac{f_\varepsilon(x)+f_\varepsilon(y)-|x-y|^2}
                   {\varepsilon}\right).
\end{equation}
The multiplier at $x$ is $e^{f_\varepsilon(x)/\varepsilon}$.
The potential $f_\varepsilon$ is chosen so that both marginals
equal $\mu$. Mordant~\cite[Proposition~4]{Mordant} identifies the
quadratic term in $f_\varepsilon$ under smoothness assumptions on a
rescaled exponential of the potential. We derive the expansion on
$\mathbb R^d$ from assumptions on the input density alone
(Theorem~\ref{main:expansion}).
Assume $\mu=\rho\dd x$ has finite second moment, with $\rho=e^{-V}$,
$V\in C^2$ and bounded $D^2V$. Then
\begin{equation}\label{main:intro-expansion}
 f_\varepsilon=-\frac{d\varepsilon}{4}\log(\pi\varepsilon)
               -\frac\varepsilon2\log\rho
               -\frac{\varepsilon^2}{8}\frac{\Delta\sqrt\rho}{\sqrt\rho}
               +o_{L^2(\rho)}(\varepsilon^2).
\end{equation}
Here $\pi$ is the mathematical constant and $\Delta$ denotes the Laplace
operator. The remainder divided by $\varepsilon^2$ converges to zero in
$L^2(\rho)$, with $\|g\|_{L^2(\rho)}^2=\E_\rho|g|^2=\int |g|^2\rho\dd x$.
One additional bounded log-density derivative gives the same expansion
in $H^1(\rho)$, which also controls the gradient in $L^2(\rho)$ (Corollary~\ref{main:gradient-expansion}).

The potential thus encodes the log density together with an explicit
smoothing correction. We use this first to assess self-EOT as a
statistical estimator, then to approximate self-EOT itself with Gaussian convolution.

\begingroup
\setlength{\leftmargini}{2.5em}
\medskip\noindent\textbf{Bias of self-EOT and Gaussian estimators.}\phantomsection\label{main:intro-population}
Following the convention in diffusion maps~\cite{WR}, we use
\emph{bias} for the difference between the estimate computed from
the true distribution and the target. For KDE this equals statistical
bias because the expectation of the empirical KDE is the population
KDE. Appendices~\ref{app:bias} and~\ref{app:linearizations}
explain how the two are related for nonlinear estimators.

Motivated by the $\log\rho$ term in \eqref{main:intro-expansion},
we normalize the exponential studied in~\cite{Mordant} to obtain
the density $\bar q_\varepsilon\propto e^{-2f_\varepsilon/\varepsilon}$.
On a sample, this is the normalized square of the Gaussian mixture
in Figure~\ref{emp:components}. Its components have half the covariance
of $p_\varepsilon$ (Section~\ref{main:density-section}), so the matched KDE is
$k_\varepsilon:=p_{\varepsilon/2}*\rho$.
Let $s_{E,\varepsilon}$ and $s_{K,\varepsilon}$ denote their respective
scores and write $h:=\sqrt\rho$.

\medskip
\begin{enumerate}
\setlength{\itemsep}{.3\baselineskip}
\item \label{main:contribution-density}\textbf{Leading density and score biases can favor either self-EOT or KDE.}
\begin{equation}\label{main:intro-density-result}
 \begin{aligned}
 \bar q_\varepsilon-\rho
 &=\frac{\varepsilon\rho}{4}\left(
   \frac{\Delta h}{h}
   -\E_\rho\!\left[\frac{\Delta h}{h}\right]\right)+o(\varepsilon),
 & k_\varepsilon-\rho
 &=\frac\varepsilon8\Delta\rho+o(\varepsilon),\\
 s_{E,\varepsilon}-\nabla\log\rho
 &=\frac\varepsilon4\nabla\!\left(\frac{\Delta h}{h}\right)+o(\varepsilon),
 & s_{K,\varepsilon}-\nabla\log\rho
 &=\frac\varepsilon8\nabla\!\left(\frac{\Delta\rho}{\rho}\right)+o(\varepsilon).
 \end{aligned}
\end{equation}
The density and score remainders are in $L^1$ and $L^2(\rho)$, respectively.
Neither estimator uniformly dominates the other, as shown in Propositions~\ref{main:density}--\ref{main:scores}
and Examples~\ref{main:gaussian-bias-example}--\ref{main:kde-bias-example}.

\item \label{main:contribution-corrections}\textbf{A midpoint sampler cancels the leading density bias.}
Wormell and Reich~\cite{WR} show on a flat torus that halving the
Gaussian variance when smoothing the balancing weights removes the
first-order error in estimating $\sqrt\rho$. On $\mathbb R^d$, we
show that squaring this estimate gives a probability density and
derive a direct sampler. For $(X,Y)\sim\pi_\varepsilon$ and independent
$G\sim N(0,I_d)$, Proposition~\ref{main:midpoint} gives
\begin{equation}\label{main:intro-corrections-result}
 \frac{X+Y}{2}+\sqrt{\frac{\varepsilon}{8}}\,G
 \sim r_\varepsilon,\qquad
 \|r_\varepsilon-\rho\|_1=o(\varepsilon).
\end{equation}

\item \label{main:contribution-diffusion}\textbf{Combining noise levels improves the approximation of the Langevin generator.}
For smooth $g$, let $T_\varepsilon g(x)=\E[g(Y)\mid X=x]$.
As $\varepsilon\downarrow0$, $(T_\varepsilon g-g)/\varepsilon$
converges to the Langevin generator applied to $g$, $\mathcal Lg=(\Delta g+\nabla\log\rho\cdot\nabla g)/4$
\cite{AHMP}. To improve on the $O(\varepsilon)$ error at one noise
level, we apply Richardson extrapolation~\cite{RG} to combine
$p\ge2$ noise levels $c_i\varepsilon$ with fixed, distinct $c_i>0$. Under the uniform
regularity assumptions for order-$p$ extrapolation in
Section~\ref{app:high-order-laplacian},
\begin{equation}\label{main:intro-diffusion-result}
 \begin{gathered}
 w_i=\prod_{j\ne i}\frac{c_j}{c_j-c_i},\quad
 \left\|\sum_{i=1}^p w_i
       \frac{T_{c_i\varepsilon}g-g}{c_i\varepsilon}
       -\mathcal Lg\right\|_\infty=O(\varepsilon^p).
 \end{gathered}
\end{equation}
\end{enumerate}
\edef\selfeotresultnumber{\number\value{enumi}}

\medskip\noindent\textbf{Approximation of self-EOT.}\phantomsection\label{main:intro-self-eot}
Each symmetric Sinkhorn update~\cite{FS} costs one Gaussian
convolution, so the cost of balancing depends on when we stop. We show
how many updates suffice to recover the population expansion to a
given order and how to bound the remaining error on a finite sample
(Section~\ref{main:approximation}).

\medskip
\begin{enumerate}
\setcounter{enumi}{\selfeotresultnumber}
\setlength{\itemsep}{.3\baselineskip}
\item \label{main:contribution-updates}\textbf{Each symmetric Sinkhorn update gains one order of accuracy as $\varepsilon\downarrow0$.}
Let $\bar q_{\varepsilon,m}$ and $f_{\varepsilon,m}$ denote the
normalized density and potential after $m$ updates, and let $H$
denote Hellinger distance. For fixed $m\ge1$, Theorem~\ref{main:fixed-updates} gives
\begin{equation}\label{main:intro-two-update-result}
 \begin{aligned}
 H(\bar q_{\varepsilon,m},\bar q_\varepsilon)&=O(\varepsilon^m),\quad
 \|f_{\varepsilon,m}-f_\varepsilon\|_{L^2(\rho)}
       &=O(\varepsilon^{m+1}).
 \end{aligned}
\end{equation}
\item \label{main:contribution-series}\textbf{Self-EOT potential and cost admit explicit expansions to any fixed order.}
Earlier expansions~\cite{AHMP,MP25} imply that the optimal value
$\mathcal C_\varepsilon$ of~\eqref{main:eot} has no cubic term. We show that the
cancellation occurs in the potential itself and extends to all
higher odd powers. Under the bounded-score assumptions of
Corollary~\ref{main:potential-series}, fix $m\ge2$. For
coefficient functions $c_n$ determined by $\rho$, we obtain the following expansion
with a uniform remainder,
\begin{equation}\label{main:intro-series-result}
 \begin{gathered}
 f_\varepsilon=-\frac{d\varepsilon}{4}\log(\pi\varepsilon)
       -\frac\varepsilon2\log\rho
       +\sum_{n=1}^{m-1}\varepsilon^{n+1}c_n
       +O_\infty(\varepsilon^{m+1}),\\
 c_{2j}=0\ (2j<m),\qquad
 \mathcal C_\varepsilon=2\E_\rho f_\varepsilon.
 \end{gathered}
\end{equation}

\item \label{main:contribution-certificate}\textbf{Marginal errors certify a stopping rule for Sinkhorn iterations.}
Our marginal error bound controls the potential error without
requiring the exact solution. Replacing $f_\varepsilon$ by an iterate $\widetilde f$ in
\eqref{main:schrodinger} gives a common marginal density
$\widetilde\rho$. Write $\eta:=\widetilde\rho/\rho$.
Lemma~\ref{main:residual} and Proposition~\ref{main:row-tolerance} give,
for $\eta-1\in L^2(\rho)$ and $\inf_x\eta(x)>0$,
\begin{equation}\label{main:intro-marginal-result}
 \|\widetilde f-f_\varepsilon\|_{L^2(\rho)}
 \le\frac{\varepsilon\|\eta-1\|_{L^2(\rho)}}
               {\min(1,\inf_x\eta(x))}.
\end{equation}
For empirical data, each ratio is a row sum divided by its
target weight. We can stop as soon as the bound falls below the
desired tolerance, even if the row sums still differ from their targets.
\end{enumerate}
\endgroup

Appendix~\ref{app:statistics} combines the population bias bounds with
empirical transport estimates~\cite{MNW} to bound the Hellinger risk of
both self-EOT densities. Appendix~\ref{app:numerics} compares the
estimators when each bandwidth is selected on independent data.

\begin{figure}[htbp]
 \centering
 \includegraphics[width=\linewidth]{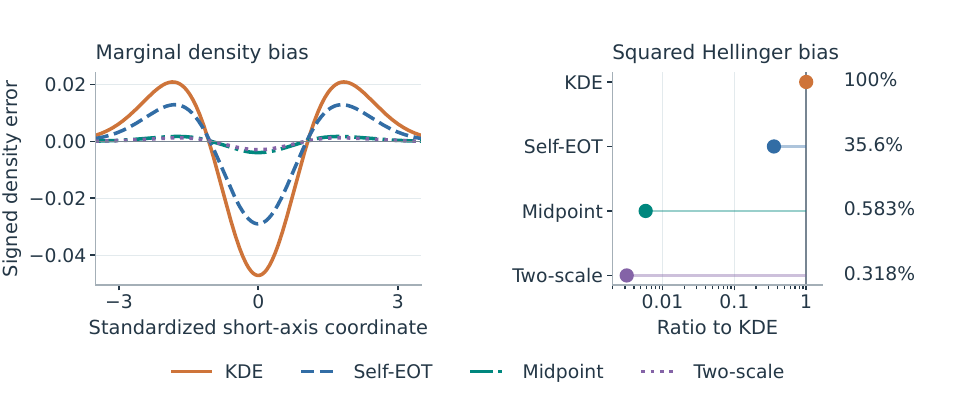}
 \caption{Density bias for a bivariate Gaussian with covariance eigenvalues
$0.35$ and $1.4$. The left panel shows the bias in the marginal density
along the standardized short axis, where the target is $N(0,1)$.
The right panel shows $H^2(p,\rho)/H^2(k_\varepsilon,\rho)$
for each bivariate approximation $p$ on a logarithmic scale. The midpoint
and two-scale corrections retain $0.58\%$ and $0.32\%$ of the KDE's squared
Hellinger error, respectively.
The midpoint and two-scale corrections are defined in Section~\ref{main:positive-corrections}.}
 \label{main:figure}
\end{figure}

\subsection{Related work}\label{main:related}

Small-regularization limits connect entropic and unregularized transport.
Nutz and Wiesel~\cite{NW22} establish convergence of the potentials,
Chiarini et al.~\cite{CCGT23} study their gradients, and Bernton et
al.~\cite{BGN22} analyze concentration of the coupling. In self-transport
the limiting map is the identity. Agarwal et al.~\cite[Theorem~2]{AHMP}
show that the first correction reveals the score.

Mulcahy and Pal~\cite[Theorem~2]{MP26} extend this result to distinct
marginals. Let $B_0$ be the optimal map from $\rho$ to a second density
and let $(X,Y)$ follow the entropic coupling of these two laws.
The corresponding map is $B_\varepsilon(x)=\E[Y\mid X=x]$.
Under their smoothness and strong log-concavity assumptions, the
expansion in our normalization is
\[
 B_\varepsilon=B_0+\tfrac{\varepsilon}{4}\nabla\log\rho
                  +o_{L^2(\rho)}(\varepsilon).
\]
Only the source density enters the first correction. For self-EOT,
$B_0(x)=x$, so $4(B_\varepsilon(x)-x)/\varepsilon$ converges to the
score. To compare its bias with that of KDE, we need the next term
in the map. Since $s_{E,\varepsilon}=-2\nabla f_\varepsilon/\varepsilon$
by~\eqref{main:score-conditionals}, this amounts to differentiating
the quadratic term in the potential.

Mordant~\cite[Proposition~4]{Mordant} identifies this term
under uniform $C^4$ control of the rescaled exponential of the potential.
Their score analysis also assumes a differentiable remainder
\cite[Assumption~20]{Mordant}. We derive both expansions on
$\mathbb R^d$ from assumptions on the density alone. A finite second
moment and a $C^2$ log density with bounded Hessian suffice
for~\eqref{main:intro-expansion}. One additional bounded derivative
gives the score comparison in~\eqref{main:intro-density-result}.

For a broad class of costs the first correction to the transport
value is of order $\varepsilon\log(1/\varepsilon)$~\cite{CPT23}.
For squared distance, the next terms involve entropy~\cite{Pal24}
and Fisher information integrated along the displacement
interpolation~\cite{CT}. These terms motivate extrapolation for
Sinkhorn divergences~\cite{CRLVP20}. Mulcahy and
Pal~\cite[Proposition~15]{MP25} establish the expansion on $\mathbb R^d$
for two marginals with finite entropies and finite integrated Fisher
information.

For equal marginals the interpolation is constant, so the quadratic
term reduces to $\tfrac{\varepsilon^2}{16}\E_\rho|\nabla\log\rho|^2$.
Agarwal et al.~\cite[Corollary~1]{AHMP} sharpen the Euclidean remainder
to $o(\varepsilon^3)$ in our normalization. Mulcahy and
Pal~\cite[Corollary~2]{MP25} give the corresponding expansion on
manifolds. Under stronger smoothness assumptions on $\rho$, we explain
why the cubic term vanishes and compute the coefficients to any fixed
order (Corollary~\ref{main:potential-series}).

The Langevin limits for self-transport~\cite{AHMP,MP25} connect our
analysis to diffusion maps~\cite{CL}, bi-stochastic kernels~\cite{MC}
and graph Laplacians~\cite{ChL}. Landa and Cheng~\cite{LC23} derive
scaling expansions on compact manifolds. On a flat torus, Wormell and
Reich~\cite{WR} establish second-order accuracy for the approximation
of the diffusion semigroup and propose halving the Gaussian variance when smoothing
the balancing weights to estimate $\sqrt\rho$. On $\mathbb R^d$, we obtain an explicit sampler for the
resulting density~\eqref{main:intro-corrections-result} and approximate
the generator to any fixed order~\eqref{main:intro-diffusion-result}.

Eckstein and Nutz~\cite{EN22} study coupling stability under marginal
perturbations. For symmetric scaling, Cheng and
Landa~\cite[Lemmas~3.2--3.3]{ChL} use positive semidefiniteness to
control the error of an approximate scaling. We use this property
of the Gaussian kernel to bound the $L^2(\rho)$ error in the log
scaling by the relative marginal error (Lemma~\ref{main:residual}).
This bound justifies the expansions and gives the stopping rule
in~\eqref{main:intro-marginal-result}.

Convergence analyses of Sinkhorn iteration typically let the number of
updates grow~\cite{GN,WR}. Gaussian bridges admit explicit formulas
\cite{Bunne23} and a separate convergence analysis~\cite{ADM26}.
We fix the number of symmetric updates and let $\varepsilon$ decrease.
Each update raises the order of accuracy by one, so a fixed number of
Gaussian convolutions suffices for any prescribed order
\eqref{main:intro-two-update-result}. This complements Nystr\"om
acceleration of kernel products~\cite{ABRN}.

At fixed regularization, Mena and Niles-Weed~\cite{MNW} establish
sample-complexity bounds for entropic costs, and del Barrio et
al.~\cite{DBGLNW23} prove a central limit theorem centered at the
population cost. Linearizing the Schr\"odinger system yields limit laws
for potentials, maps, plans and divergences~\cite{GKRS,GSLN}.
Mordant~\cite{Mordant} studies statistical limits as regularization
decreases. In
Section~\ref{app:linearizations}, we linearize the square root of the
midpoint density to isolate the effect of estimating the balancing weights.

Table~\ref{main:notation} collects the notation for the estimators,
expansions and iteration bounds.

\begin{table}[htbp]
\caption{Notation used in the main text.}
\label{main:notation}
\centering\small
\begin{tabular*}{\linewidth}{@{\extracolsep{\fill}}llr@{}}
\toprule
Symbol & Meaning & Reference \\\midrule
$\mu$, $\rho$ & Input law and population density, $\mu=\rho\,\dd x$ & \eqref{main:eot}\\
$\varepsilon$, $\pi_\varepsilon$ & Regularization parameter and self-EOT coupling & \eqref{main:eot}\\
$f_\varepsilon$ & Symmetric self-EOT potential & \eqref{main:schrodinger}\\
$p_t$, $P_t$ & Gaussian density with covariance $tI_d/2$ and convolution by $p_t$ & \eqref{main:heat}\\
$h$, $u_\varepsilon$ & Square root $h=\sqrt\rho$ and factor solving $u_\varepsilon P_\varepsilon u_\varepsilon=\rho$ & \eqref{main:marginal}\\
$\phi_\varepsilon$ & Log correction $\log(u_\varepsilon/h)$ & \eqref{main:sketch-target}\\
$q_\varepsilon$, $m_\varepsilon$, $\bar q_\varepsilon$ & Unnormalized self-EOT density, its mass and $q_\varepsilon/m_\varepsilon$ & \eqref{main:q}\\
$k_\varepsilon$ & Matched Gaussian KDE $P_{\varepsilon/2}\rho$ & \eqref{main:kde}\\
$s_{E,\varepsilon}$, $s_{K,\varepsilon}$ & Scores of $\bar q_\varepsilon$ and $k_\varepsilon$, respectively & \eqref{main:score-conditionals}\\
$r_\varepsilon$ & Density of the Gaussian-smoothed self-EOT midpoint & \eqref{main:sampler}\\
$T_\varepsilon$, $\mathcal L$ & Self-EOT transition operator and limiting generator & \eqref{main:transition}, \S\ref{main:diffusion-section}\\
$q_{\varepsilon,j}$, $f_{\varepsilon,j}$ & Unnormalized density and potential after $j$ updates & \eqref{uniform:eq:iteration}, Thm.~\ref{main:fixed-updates}\\
$H(p,q)$ & Hellinger distance $\|\sqrt p-\sqrt q\|_{L^2(\dd x)}$ & Prop.~\ref{main:hellinger}\\
$d_i$ & Computed row sum divided by its target, ideally $d_i=1$ & \S\ref{main:certificates}\\
\bottomrule
\end{tabular*}
\end{table}
\Needspace{6\baselineskip}
\section{Expansion of the self-EOT potential}\label{main:inverse-section}

\subsection{Proof strategy}\label{main:proof-strategy}
We seek the potential $f_\varepsilon$ for which both marginals of
the self-EOT coupling equal the input density $\rho$. By symmetry,
it suffices to match the first marginal. To express this condition
in terms of the Gaussian kernel from the introduction, let $P_t$ denote
convolution with $p_t$. For $t>0$,
\begin{equation}\label{main:heat}
 p_t(z):=(\pi t)^{-d/2}e^{-|z|^2/t},\qquad
 P_tg:=p_t*g=e^{t\Delta/4}g.
\end{equation}
Set $u_\varepsilon:=(\pi\varepsilon)^{d/4}\rho e^{f_\varepsilon/\varepsilon}$.
Then \eqref{main:schrodinger} gives the Lebesgue density
$\pi_\varepsilon(x,y)=u_\varepsilon(x)p_\varepsilon(x-y)u_\varepsilon(y)$.
Integrating over $y$ yields the marginal equation
\begin{equation}\label{main:marginal}
 \rho(x)=\int\pi_\varepsilon(x,y)\dd y
 =u_\varepsilon(x)\,(P_\varepsilon u_\varepsilon)(x).
\end{equation}
We write this pointwise product as $u_\varepsilon P_\varepsilon u_\varepsilon$.
As $\varepsilon\downarrow0$, $P_\varepsilon$ approaches the identity.
The limiting equation $u^2=\rho$ suggests
$h:=\sqrt\rho$ as a first approximation to $u_\varepsilon$.
We will show that
\begin{equation}\label{main:sketch-target}
 \phi_\varepsilon:=\log(u_\varepsilon/h)
 =-\frac{\varepsilon}{8}\frac{\Delta h}{h}+o_{L^2(\rho)}(\varepsilon).
\end{equation}
The definition of $u_\varepsilon$ gives the exact identity
\begin{equation}\label{main:potential-coordinate}
 f_\varepsilon=-\frac{d\varepsilon}{4}\log(\pi\varepsilon)
              -\varepsilon\log h+\varepsilon\phi_\varepsilon,
\end{equation}
so \eqref{main:sketch-target} supplies the second-order term in the
potential expansion \eqref{main:intro-expansion}.

To see where the coefficient in \eqref{main:sketch-target} comes
from, replace $u_\varepsilon$ by $h$ at both endpoints. This gives the
approximate joint density and its common marginal,
\begin{equation}\label{main:joint-ansatz}
 \widetilde\pi_{\varepsilon,0}(x,y)
    :=h(x)p_\varepsilon(x-y)h(y),\qquad
 \widetilde\rho_{\varepsilon,0}=hP_\varepsilon h.
\end{equation}
Since $\rho=h^2$, the ratio of this marginal to the target is
$P_\varepsilon h/h$. To first order, Gaussian smoothing replaces $h$
by $h+\varepsilon\Delta h/4$. We can offset this change by adjusting
the two endpoint factors equally. For a smooth compactly supported
function $v$, set $\widetilde u_{\varepsilon,v}:=he^{\varepsilon v}$.
Then
\begin{equation}\label{main:trial-calculation}
 \frac{\widetilde u_{\varepsilon,v}P_\varepsilon\widetilde u_{\varepsilon,v}}{\rho}
 =1+\varepsilon\left(2v+\frac{\Delta h}{4h}\right)+o(\varepsilon).
\end{equation}
The factor of two comes from adjusting both endpoints. Each must
therefore cancel half the smoothing error, giving $v_*:=-\Delta h/(8h)$.

To pass from the marginal to the potential, observe that
\[
 \left\|\log\frac{u_\varepsilon}{\widetilde u_{\varepsilon,v}}\right\|_{L^2(\rho)}
 =\|\phi_\varepsilon-\varepsilon v\|_{L^2(\rho)}.
\]
Lemma~\ref{main:residual} bounds this quantity by a constant times
the relative marginal error in $L^2(\rho)$. Since $v_*$ may be
unbounded, we first apply the lemma to smooth, compactly supported
approximations of $v_*$ and then pass to the limit
(Section~\ref{main:population-expansion}). Under stronger smoothness
assumptions, the same cancellation determines successive terms in the
expansion. Section~\ref{main:approximation} shows how symmetric Sinkhorn
updates compute them with one Gaussian convolution per update.

\subsection{From marginal error to joint error}\label{main:joint-stability-section}

The calculation in Section~\ref{main:proof-strategy} tells us how
closely a candidate marginal matches $\rho$. We now use that
discrepancy to bound the errors in the potential and the joint law.

For a positive factor $\widetilde u$, the candidate joint
$\widetilde\pi(x,y)=\widetilde u(x)p_\varepsilon(x-y)\widetilde u(y)$
has marginal $\widetilde\rho$, marginal ratio $\eta$ and total mass $Z$
given by
\[
 \widetilde\rho=\widetilde uP_\varepsilon\widetilde u,\qquad
 \eta=\widetilde\rho/\rho,\qquad Z=\int\widetilde\pi=\E_\rho\eta.
\]
The corresponding potential satisfies
\[
 \widetilde f=\varepsilon\log(\widetilde u/\rho)
 -(d\varepsilon/4)\log(\pi\varepsilon),\qquad
 f_\varepsilon-\widetilde f=\varepsilon\log(u_\varepsilon/\widetilde u).
\]
Cheng and Landa~\cite[Lemmas~3.2--3.3]{ChL} use positive
semidefiniteness of the kernel to control errors in the scaling
factors. Here the potential error depends on their log ratio.
We use the same property of $P_\varepsilon$ to bound this log ratio
directly by the relative marginal error $\eta-1$, provided
$\widetilde\rho$ stays above a fixed fraction of $\rho$.

\begin{lemma}[Marginal error controls the log scaling]\label{main:residual}\label{core:lem:inverse}
Let $P$ be a symmetric positive semidefinite integral operator with a positive
measurable kernel, using a fixed reference measure for integration.
Let $u$ be positive and measurable with $uPu=\rho$, $\int\rho=1$.
For a positive measurable approximation
$\widetilde u$, put $\eta=\widetilde uP\widetilde u/\rho$ and
$\delta=\log(u/\widetilde u)$. If $\eta\ge c>0$ and $\eta-1\in L^2(\rho)$, then
\begin{equation}\label{main:inverse-bound}
 \left\|\log\frac u{\widetilde u}\right\|_{L^2(\rho)}
       \le\frac{\|\eta-1\|_{L^2(\rho)}}{\min(c,1)}.
\end{equation}
\end{lemma}

\begin{proof}
Lemma~\ref{core:lem:residual-integrability} justifies the integral
manipulations below. Let $Z=\int\widetilde uP\widetilde u=\E_\rho\eta$ be the approximate
pair's mass and $A=\int\widetilde uPu$ its cross term with the exact
factor. Since $\int uPu=1$, we can expand
\[
 \int(u-\widetilde u)P(u-\widetilde u)=1+Z-2A\ge0.
\]
Its sign follows from positive semidefiniteness.

The marginal equations express this same cross term in two useful ways.
Let $\mu$ be the probability measure with density $\rho$ relative to the
reference measure. All expectations below are under $\mu$:
\begin{align*}
 A&=\int\frac{\widetilde u}{u}\,(uPu)
       =\int\frac{\widetilde u}{u}\dd\mu
       =\E e^{-\delta},\\
 A&=\int uP\widetilde u
       =\int\frac{u}{\widetilde u}\,
                    (\widetilde uP\widetilde u)
 =\int\frac{u}{\widetilde u}\,
                    \left(\frac{\widetilde uP\widetilde u}{\rho}\right)\dd\mu
       =\E[\eta e^\delta].
\end{align*}
The second line uses kernel symmetry.
We now separate each exponential into its constant and linear terms,
leaving the nonnegative remainders
\[
 B:=\E\{\eta(e^\delta-1-\delta)+(e^{-\delta}-1+\delta)\}.
\]
Writing $c_0=\min(c,1)$, their pointwise lower bound gives
\[
 B\ge c_0\E(e^\delta+e^{-\delta}-2)
       \ge c_0\|\delta\|_{L^2(\rho)}^2.
\]
For the upper bound, expand $B$ and use the two expressions for $A$,
\begin{align*}
 B&=\underbrace{\bigl(\E[\eta e^\delta]+\E e^{-\delta}\bigr)}_{A+A}
     -\underbrace{\bigl(\E\eta+1\bigr)}_{Z+1}
     +\underbrace{\bigl(\E\delta-\E[\eta\delta]\bigr)}
                    _{\E[(1-\eta)\delta]}\\
  &=2A-Z-1+\E[(1-\eta)\delta] = \mathbb{E}[(1-\eta)\delta] - \int(u-\widetilde u)P(u-\widetilde u).
\end{align*}
Dropping the last term and applying
Cauchy--Schwarz gives
\[
 B \leq \E_\rho[(1-\eta)\delta]
   =\E_\rho\!\left[(1-\eta)\log\frac{u}{\widetilde u}\right]
   \le\|1-\eta\|_{L^2(\rho)}\|\delta\|_{L^2(\rho)}.
\]
Combining the lower and upper bounds yields the result
\(
 c_0\|\delta\|_{L^2(\rho)}^2
       \le\|\eta-1\|_{L^2(\rho)}\|\delta\|_{L^2(\rho)}.
\)

\end{proof}

The Gaussian factorization
$P_\varepsilon=P_{\varepsilon/2}^*P_{\varepsilon/2}$ on $L^2(\dd x)$
verifies the lemma's positive semidefiniteness assumption.
For density estimation, the relevant quantity is
$(P_\varepsilon u_\varepsilon)^2$, whose normalization gives the self-EOT
density in Section~\ref{main:density-section}. The next lemma controls its
square root directly through the marginal discrepancy.

\begin{lemma}[Stability of the smoothed scaling function]\label{main:root-result}
Let $u_\varepsilon P_\varepsilon u_\varepsilon=\rho$, $\int\rho=1$,
and let $\widetilde u\ge0$ have finite marginal mass
$\int\widetilde\rho<\infty$, where
$\widetilde\rho=\widetilde uP_\varepsilon\widetilde u$. Then
\begin{equation}\label{main:root-stability}
 \begin{aligned}
 \|P_\varepsilon(u_\varepsilon-\widetilde u)\|_{L^2(\dd x)}
 &\le\|P_{\varepsilon/2}(u_\varepsilon-\widetilde u)\|_{L^2(\dd x)}\\
 &\le\|\sqrt\rho-\sqrt{\widetilde\rho}\|_{L^2(\dd x)}.
 \end{aligned}
\end{equation}
\end{lemma}
Appendix~\ref{app:main-stability-proofs} proves this bound by comparing
the square roots of the two marginals.
To complete the joint approximation proposed in
Section~\ref{main:proof-strategy}, we normalize the candidate as
$\widehat\pi=\widetilde\pi/Z$ and compare it with $\pi_\varepsilon$.
In their log likelihood ratio the common Gaussian kernel cancels,
leaving the two endpoint errors and a normalization constant. Lemma~\ref{main:residual} therefore also gives the
following joint bound.

\begin{figure}[htbp]
 \centering
 \includegraphics[width=\linewidth]{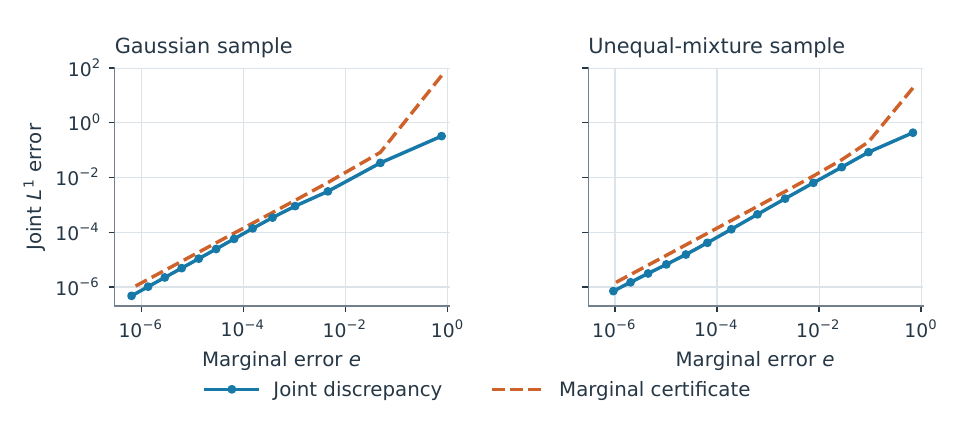}
 \caption{Marginal accuracy controls joint accuracy. Each point is a
positive symmetric scaling on one fixed 2048-point input, at
$\varepsilon=0.25$. The horizontal axis is the relative marginal error
$e$; the vertical axis compares the normalized joint with a converged
balanced reference. The bound is $\sqrt{2/(Zc_0)}\,e$, with the
reference tolerance included. All thirteen saved iterates are shown,
including the loose initial bound when $c_0$ is small. Appendix~\ref{app:numerics:work} gives the protocol.}
 \label{main:joint-calibration}
\end{figure}

\begin{proposition}[Marginal error controls the joint distribution]\label{main:joint-stability}
Suppose $\eta-1\in L^2(\rho)$ and $c:=\inf_x\eta(x)>0$.
Write $c_0=\min(1,c)$ and $e=\|\eta-1\|_{L^2(\rho)}$. Then
\begin{equation}\label{main:joint-kl}
 \KL(\pi_\varepsilon\Vert\widehat\pi)
  +\KL(\widehat\pi\Vert\pi_\varepsilon)
 \le\frac{2\operatorname{Var}_\rho(\eta)}{Zc}
 \le\frac{2e^2}{Zc_0},
\end{equation}
and consequently
\begin{equation}\label{main:joint-error}
 \|\widehat\pi-\pi_\varepsilon\|_{L^1(\dd x\dd y)}
       \le\sqrt{\frac{2}{Zc_0}}\,e.
\end{equation}
\end{proposition}
Appendix~\ref{app:main-stability-proofs} proves the joint bound, and
Figure~\ref{main:joint-calibration} tests it on fixed finite inputs.

\paragraph{Applying the bound to the first ansatz}
The candidate in \eqref{main:joint-ansatz} has relative marginal error
$\eta_{\varepsilon,0}-1=(P_\varepsilon h-h)/h$.
To control this ratio even where $\rho$ is small, we bound the
variation of $\log\rho$ over a Gaussian step. Throughout, norms of
derivatives are operator norms induced by the Euclidean norm.

\begin{samepage}
\begin{assumption}[Population regularity]\label{main:regularity}
We distinguish two levels of smoothness for the log density.
\par\smallskip\noindent\textbf{Base.}\phantomsection\label{main:regularity-base}
The probability density $\rho=e^{-V}$ on $\mathbb R^d$ has finite
second moment, $V\in C^2(\mathbb R^d)$ and $L:=\|D^2V\|_\infty<\infty$.
\par\smallskip\noindent\textbf{Strong.}\phantomsection\label{main:regularity-score}
The base assumption holds, $V\in C^3(\mathbb R^d)$ and
$\|D^3V\|_\infty<\infty$.
\end{assumption}
\end{samepage}

Although the score $\nabla\log\rho$ may be unbounded, its
derivative is bounded by $L$. Taylor's theorem therefore gives
\[
 \left|\log\frac{h(x+z)}{h(x)}
           -\frac12\nabla\log\rho(x)\cdot z\right|
       \le\frac L4|z|^2.
\]
Appendix~\ref{app:core-heat} uses this quadratic remainder to prove the
marginal expansion and lower bound needed for stability.

By Lemma~\ref{core:lem:score-moments}, $h$ and its derivatives through
order two are square integrable with respect to Lebesgue measure,
i.e., $h\in H^2(\dd x)$. Also $\Delta h/h,\nabla\log\rho\in L^2(\rho)$. Taking $v=0$ in
Proposition~\ref{main:trial-expansion} yields
\begin{equation}\label{main:ansatz-marginal}
 \frac{\eta_{\varepsilon,0}-1}{\varepsilon}
     \longrightarrow\frac{\Delta h}{4h}\quad\text{in }L^2(\rho),
 \qquad \inf_x\eta_{\varepsilon,0}(x)\longrightarrow1.
\end{equation}

For the first guess \eqref{main:joint-ansatz}, $Z\to1$,
$c_0\to1$ and $e=O(\varepsilon)$ by \eqref{main:ansatz-marginal}.
Proposition~\ref{main:joint-stability} therefore bounds its normalized
joint error by $O(\varepsilon)$ in $L^1$.

\subsection{Correcting the ansatz}\label{main:population-expansion}

The relative marginal error in \eqref{main:ansatz-marginal} has
leading term $\varepsilon\Delta h/(4h)$. To cancel it, we adjust both factors
of $h$ in \eqref{main:joint-ansatz}, as in the proof sketch
\eqref{main:trial-calculation}.
For a smooth compactly supported function $v$, set
\[
 \widetilde u_{\varepsilon,v}=he^{\varepsilon v}.
\]
Replacing $u_\varepsilon$ by $\widetilde u_{\varepsilon,v}$ in
\eqref{main:marginal} gives
\begin{equation}\label{main:approximate-pair}
 \widetilde\pi_{\varepsilon,v}(x,y)
   =\widetilde u_{\varepsilon,v}(x)p_\varepsilon(x-y)
       \widetilde u_{\varepsilon,v}(y),\qquad
 \widetilde\rho_{\varepsilon,v}
   =\widetilde u_{\varepsilon,v}P_\varepsilon\widetilde u_{\varepsilon,v}.
\end{equation}
To apply Lemma~\ref{main:residual}, we need the first-order expansion
of the relative marginal error in $L^2(\rho)$ and a uniform lower
bound on the marginal ratio.

\begin{proposition}[Marginal error of the corrected ansatz]\label{main:trial-expansion}\label{core:lem:heat}
Under the \hyperref[main:regularity-base]{base assumption}, fix
$v\in C_c^\infty$ and let
$\eta_{\varepsilon,v}=\widetilde\rho_{\varepsilon,v}/\rho$.
With $c_{\varepsilon,v}=e^{-2\varepsilon\|v\|_\infty}(1+L\varepsilon/4)^{-d/2}$,
we have
\begin{equation}\label{core:eq:trial-residual}
 \frac{\eta_{\varepsilon,v}-1}{\varepsilon}
       \longrightarrow\frac{\Delta h}{4h}+2v\quad\text{in }L^2(\rho),
 \qquad
 \inf_x\eta_{\varepsilon,v}(x)\ge c_{\varepsilon,v}\longrightarrow1.
\end{equation}
\end{proposition}
Appendix~\ref{app:core-heat} proves the expansion and lower bound.
We can now justify the passage from the marginal expansion
\eqref{core:eq:trial-residual} to the potential expansion
\eqref{main:intro-expansion}.

\begin{theorem}[Expansion of the self-EOT potential]\label{main:expansion}
Under the \hyperref[main:regularity-base]{base assumption}, let $u_\varepsilon$ be the
scaling in \eqref{main:marginal} and $h=\sqrt\rho$. Then
\begin{equation}\label{main:phi}
 \begin{aligned}
 \frac{\log(u_\varepsilon/h)}{\varepsilon}
     &\longrightarrow-\frac{\Delta h}{8h}\quad\text{in }L^2(\rho),\\
 f_\varepsilon
     &=-\frac{d\varepsilon}{4}\log(\pi\varepsilon)-\varepsilon\log h
       -\varepsilon^2\frac{\Delta h}{8h}+o_{L^2(\rho)}(\varepsilon^2).
 \end{aligned}
\end{equation}
\end{theorem}

\begin{proof}
The coefficient $\Delta h/(4h)+2v$ vanishes for $v_*=-\Delta h/(8h)$. We cannot apply
Proposition~\ref{main:trial-expansion} directly to $v_*$, since
$v_*$ need not be smooth or compactly supported. By Lemma~\ref{core:lem:score-moments},
$v_*\in L^2(\rho)$, so we can approximate it in this norm by smooth,
compactly supported functions. For any such approximation $v$,
the coefficient is $2(v-v_*)$.

Recall $\phi_\varepsilon=\log(u_\varepsilon/h)$. Since
$\log(u_\varepsilon/\widetilde u_{\varepsilon,v})
=\phi_\varepsilon-\varepsilon v$, Lemma~\ref{main:residual} gives
\begin{equation}\label{main:scaled-inverse}
 \|\phi_\varepsilon/\varepsilon-v\|_{L^2(\rho)}
  \le\frac{\|(\eta_{\varepsilon,v}-1)/\varepsilon\|_{L^2(\rho)}}
                 {\min(1,\inf_x\eta_{\varepsilon,v}(x))}.
\end{equation}
Proposition~\ref{main:trial-expansion} gives a denominator tending to
one and a numerator tending to $2\|v-v_*\|_{L^2(\rho)}$. Hence
\[
 \limsup_{\varepsilon\downarrow0}
 \|\phi_\varepsilon/\varepsilon-v\|_{L^2(\rho)}
                       \le2\|v-v_*\|_{L^2(\rho)}.
\]
The triangle inequality then gives
\[
 \limsup_{\varepsilon\downarrow0}
 \|\phi_\varepsilon/\varepsilon-v_*\|_{L^2(\rho)}
                       \le3\|v-v_*\|_{L^2(\rho)}.
\]
Since $C_c^\infty$ is dense in $L^2(\rho)$, taking the infimum over
$v$ gives zero on the right. Substituting the limit for $\phi_\varepsilon/\varepsilon$ into
\eqref{main:potential-coordinate} gives the potential expansion.

\end{proof}

To estimate the score, we need to differentiate the expansion of
$f_\varepsilon$. The $L^2(\rho)$ bound in Theorem~\ref{main:expansion}
does not control derivatives of the remainder. We instead differentiate
the marginal equation. This relates the gradient correction to the
change in the score after one self-EOT averaging step.

\begin{lemma}[Score correction identity]\label{main:score-correction-identity}
Under the \hyperref[main:regularity-base]{base assumption}, let
$T_\varepsilon g(x)=\E[g(Y)\mid X=x]$ for $(X,Y)\sim\pi_\varepsilon$.
Then
\begin{equation}\label{main:score-response}
 (I+T_\varepsilon)\nabla\phi_\varepsilon
       =\tfrac12(I-T_\varepsilon)\nabla\log\rho,\qquad
 \|(I+T_\varepsilon)^{-1}\|_{L^2(\rho)\to L^2(\rho)}\le1.
\end{equation}
\end{lemma}
\begin{proof}
Conditionally on $X=x$, the density of $Y$ is proportional to
$p_\varepsilon(x-y)u_\varepsilon(y)$. Hence
\[
 \nabla\log P_\varepsilon u_\varepsilon
 =\frac{P_\varepsilon(u_\varepsilon\nabla\log u_\varepsilon)}
          {P_\varepsilon u_\varepsilon}
 =T_\varepsilon(\nabla\log u_\varepsilon).
\]
Differentiating $\log\rho=\log u_\varepsilon+\log P_\varepsilon u_\varepsilon$
therefore gives
\[
 \nabla\log\rho=(I+T_\varepsilon)\nabla\log u_\varepsilon
       =(I+T_\varepsilon)(\tfrac12\nabla\log\rho+\nabla\phi_\varepsilon).
\]
Rearranging yields the identity. Lemma~\ref{core:lem:conditional-score}
justifies differentiation through the convolution and proves the inverse bound.
\end{proof}

The strong assumption bounds the first two derivatives of the score.
We can therefore expand $T_\varepsilon(\nabla\log\rho)$ to first order.
This gives the same potential expansion with control of the gradient,
where $\|g\|_{H^1(\rho)}^2:=\E_\rho[|g|^2+|\nabla g|^2]$.

\begin{corollary}[Differentiated potential expansion]\label{main:gradient-expansion}
Under the \hyperref[main:regularity-score]{strong assumption},
\[
 \begin{aligned}
 \frac{\phi_\varepsilon}{\varepsilon}
     &\longrightarrow-\frac{\Delta h}{8h}\quad\text{in }H^1(\rho),\\
 f_\varepsilon
     &=-\frac{d\varepsilon}{4}\log(\pi\varepsilon)-\varepsilon\log h
       -\varepsilon^2\frac{\Delta h}{8h}+o_{H^1(\rho)}(\varepsilon^2).
 \end{aligned}
\]
\end{corollary}
\begin{proof}
It remains to prove convergence of the gradients. By
Lemma~\ref{main:score-correction-identity},
\[
 \frac{\nabla\phi_\varepsilon}{\varepsilon}
 =-\frac12(I+T_\varepsilon)^{-1}
       \frac{(T_\varepsilon-I)\nabla\log\rho}{\varepsilon}.
\]
The difference quotient converges in $L^2(\rho)$ to
$\tfrac12\nabla(\Delta h/h)$, and the inverse converges strongly to
$I/2$ by Corollary~\ref{core:lem:conditional-moments}.
The uniform inverse bound therefore gives
$\nabla\phi_\varepsilon/\varepsilon\to-\tfrac18\nabla(\Delta h/h)$.
Appendix~\ref{app:potential-derivative-proof} derives the coefficient
and justifies combining the two limits.
\end{proof}

Some later estimates require uniform control in $x$. Even the strong
assumption allows an unbounded score, as for a Gaussian density.
When the score is bounded, we have
$|\log[h(x+z)/h(x)]|\le\frac12\|\nabla\log\rho\|_\infty|z|$
uniformly in $x$. Appendix~\ref{uniform:sec:generator} develops the
corresponding higher-order estimates.
For a nonnegative integer $s$, write $C_b^s(\mathbb R^d)$ for the space
of functions whose derivatives through order $s$, including the function
itself, are bounded and continuous. Its norm is
\[
 \|g\|_{C_b^s}:=\sum_{|\alpha|\le s}\|\partial^\alpha g\|_\infty.
\]
The subspace $C_{\mathrm{ub}}^s(\mathbb R^d)$ consists of functions whose
derivatives through order $s$ are also uniformly continuous. Equivalently,
\[
 C_{\mathrm{ub}}^s
 :=\left\{g\in C_b^s:\lim_{z\to0}
       \|g(\,\cdot+z)-g\|_{C_b^s}=0\right\}.
\]
Here $\alpha$ is a multi-index and $\partial^\alpha$ its partial derivative.
For vector-valued functions these conditions apply to each component.
We use these spaces in the uniform extrapolation and expansion results
below. Each result specifies its error norm.
\section{Connections to classical estimators}\label{main:classical}

Landa and Cheng~\cite{LC23} used doubly stochastic scaling to estimate
sampling densities on manifolds in the presence of noise. Here we use
the expansion of the self-EOT potential in Theorem~\ref{main:expansion}
to study a related estimator on $\mathbb R^d$. We compare its density
and score biases with those of a Gaussian KDE.

A Gaussian KDE places one kernel at each observation. The self-EOT
density also places kernels at the midpoints of pairs of observations.
To isolate the effect of this change, we compare the two estimators
at the same Gaussian bandwidth.

\subsection{Density estimation at matched Gaussian scales}\label{main:density-section}
The first term in~\eqref{main:intro-expansion} that depends on $x$
is $-(\varepsilon/2)\log\rho(x)$. Multiplying the potential by
$-2/\varepsilon$ and exponentiating therefore recovers $\rho$ to
leading order, up to a constant. We therefore define
\begin{equation}\label{main:q}
 q_\varepsilon=(P_\varepsilon u_\varepsilon)^2=(\pi\varepsilon)^{-d/2}e^{-2f_\varepsilon/\varepsilon},\qquad
 m_\varepsilon=\int q_\varepsilon\dd x,\qquad
 \bar q_\varepsilon=q_\varepsilon/m_\varepsilon.
\end{equation}
To identify the component widths, consider a discrete input
$\mu_n=\sum_iw_i\delta_{x_i}$ with probability weights $w_i$.
Let $\alpha_i=e^{f_\varepsilon(x_i)/\varepsilon}$ be its balancing
factors and define the unnormalized Gaussian mixture
\[
 G_\varepsilon(x)=\sum_iw_i\alpha_i e^{-|x-x_i|^2/\varepsilon}.
\]
The marginal constraints determine the factors and pair probabilities:
\begin{equation}\label{main:finite}
 \alpha_iG_\varepsilon(x_i)=1,\qquad
 \pi_{ij}=w_iw_j\alpha_i\alpha_j e^{-|x_i-x_j|^2/\varepsilon}.
\end{equation}
Extending the first equation to all $x$ gives
$e^{-f_\varepsilon(x)/\varepsilon}=G_\varepsilon(x)$. Thus the
empirical counterpart of~\eqref{main:q} is the normalized square
$\bar q_{n,\varepsilon}=G_\varepsilon^2/\int G_\varepsilon^2$.

\begin{figure}[htbp]
 \centering
 \includegraphics[width=\linewidth]{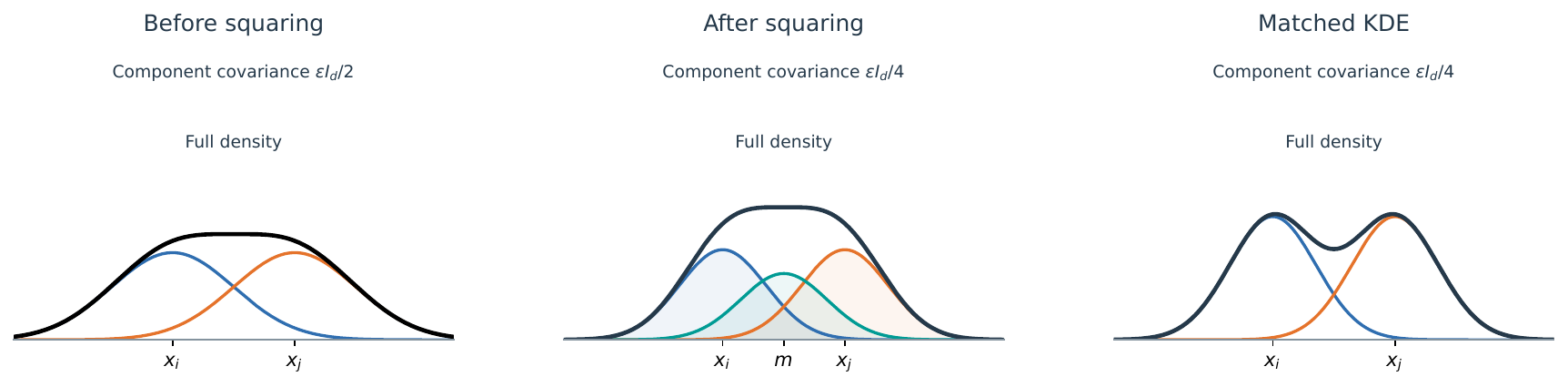}
 \caption{Matching the Gaussian components for $x_i=-1$, $x_j=1$
and $\varepsilon=2$. Squaring the mixture on the left halves the
component covariance and adds a component at the midpoint $m$
(center). From left to right, the three components have masses
proportional to $1$, $2e^{-1}$ and $1$. The matched KDE (right)
uses the same covariance at the two observations. Black curves
show the three normalized densities.}
 \label{main:matched-scale-visual}
\end{figure}

Each component of $G_\varepsilon$ has covariance $\varepsilon I_d/2$.
Squaring multiplies every pair of components, and completing the square gives
\[
 e^{-|x-x_i|^2/\varepsilon}e^{-|x-x_j|^2/\varepsilon}
 \propto
 e^{-2|x-(x_i+x_j)/2|^2/\varepsilon},
\]
where the proportionality factor is independent of $x$.
For the two observations in Figure~\ref{main:matched-scale-visual},
let $g_i$ and $g_j$ denote the two summands in $G_\varepsilon$.
Then
\[
 G_\varepsilon^2
 =\underbrace{g_i^2}_{x_i}
 +\underbrace{2g_i g_j}_{(x_i+x_j)/2}
 +\underbrace{g_j^2}_{x_j},
\]
where the labels give the component centers. All three components
have covariance $\varepsilon I_d/4$, regardless of their overlap. The same calculation applies to every pair
(Lemma~\ref{main:effective-bandwidth}), so the matched KDE is
\begin{equation}\label{main:kde}
 k_\varepsilon=P_{\varepsilon/2}\rho,
 \qquad\text{Gaussian covariance }\varepsilon I_d/4.
\end{equation}

At this bandwidth, both density estimates have the same Laplacian
term in their bias. The additional term for self-EOT depends on the
squared score and its mean, the Fisher information
$I(\rho):=\E_\rho|\nabla\log\rho|^2$.

\begin{proposition}[Density and normalizing mass]\label{main:density}
Under the \hyperref[main:regularity-base]{base assumption}, the
normalizing mass $m_\varepsilon$ and self-EOT density
$\bar q_\varepsilon$ defined in~\eqref{main:q} satisfy
\begin{align}
 m_\varepsilon&=1-\frac\varepsilon{16}I(\rho)+o(\varepsilon),\label{main:mass}\\
 \bar q_\varepsilon &=\rho+\frac\varepsilon8\Delta\rho
       -\frac\varepsilon{16}\rho\bigl(|\nabla\log\rho|^2-I(\rho)\bigr)
       +o_{L^1}(\varepsilon).\label{main:density-bias}
\end{align}
\end{proposition}

\begin{proof}
We expand $\sqrt{q_\varepsilon}=P_\varepsilon u_\varepsilon$ in
$L^2$ so that squaring gives an $L^1$ expansion of $q_\varepsilon$. With $h=\sqrt\rho$,
Lemma~\ref{core:lem:smoothed-factor} gives
$P_{\varepsilon/2}u_\varepsilon=h+o_{L^2}(\varepsilon)$.
Applying $P_{\varepsilon/2}$ once more yields
\[
 P_\varepsilon u_\varepsilon=P_{\varepsilon/2}h+o_{L^2}(\varepsilon)
 =h+\tfrac\varepsilon8\Delta h+o_{L^2}(\varepsilon).
\]
Squaring and using $\rho=h^2$ gives
\begin{equation}\label{main:score-a}
 q_\varepsilon=\rho+\tfrac\varepsilon4 h\Delta h+o_{L^1}(\varepsilon),
 \qquad \frac{\Delta h}{h}=\frac{\Delta\rho}{2\rho}-\tfrac14|\nabla\log\rho|^2.
\end{equation}
Since $\int h\Delta h\,\dd x=-I(\rho)/4$ by Lemma~\ref{core:lem:score-moments},
integration gives~\eqref{main:mass}. Dividing by $m_\varepsilon$
centers the squared score at $I(\rho)$, giving~\eqref{main:density-bias}.
\end{proof}

The matched KDE has bandwidth $b=\sqrt{\varepsilon}/2$.
Its usual Gaussian bias expansion \cite{WS90} gives
\[
 k_\varepsilon-\rho=\tfrac\varepsilon8\Delta\rho+o_{L^1}(\varepsilon).
\]
Subtracting this expression from \eqref{main:density-bias} isolates
the leading effect of balancing.

\begin{corollary}[Comparison of $\bar q_\varepsilon$ and $k_\varepsilon$]
Under the assumptions of Proposition~\ref{main:density}, the
self-EOT density $\bar q_\varepsilon$ in~\eqref{main:q} and the
matched KDE $k_\varepsilon$ in~\eqref{main:kde} satisfy
\begin{equation}\label{main:intro-density-gap}
 \bar q_\varepsilon-k_\varepsilon
 =-\frac\varepsilon{16}\bigl(|\nabla\log\rho|^2-I(\rho)\bigr)\rho
                       +o_{L^1}(\varepsilon).
\end{equation}
\end{corollary}
To first order, self-EOT assigns less mass than KDE to the region
where $|\nabla\log\rho|^2>I(\rho)$ and more to the region where
$|\nabla\log\rho|^2<I(\rho)$.

Whether this redistribution brings the estimate closer to $\rho$
depends on the shape of the density. We quantify the effect in
Hellinger distance using the same square-root expansion
(Appendix~\ref{app:core:s4}).

\begin{proposition}[Approximation errors in Hellinger distance]\label{main:hellinger}
Under the assumptions of Proposition~\ref{main:density}, consider
the self-EOT density $\bar q_\varepsilon$ in~\eqref{main:q} and
the matched KDE $k_\varepsilon$ in~\eqref{main:kde}. With Hellinger
distance $H(p,q)=\|\sqrt p-\sqrt q\|_{L^2(\dd x)}$, we have
\begin{equation}\label{main:hellinger-risks}
 \begin{aligned}
 H(\bar q_\varepsilon,\rho)
 =\tfrac\varepsilon8\operatorname{SD}_\rho\!\left(\frac{\Delta h}{h}\right)+o(\varepsilon),\quad H(k_\varepsilon,\rho)
 =\tfrac\varepsilon8\operatorname{SD}_\rho\!\left(\frac{\Delta\rho}{2\rho}\right)+o(\varepsilon).
 \end{aligned}
\end{equation}
Here $\operatorname{SD}_\rho$ denotes standard deviation under $\rho$.
The KDE coefficient is positive, and
\begin{equation}\label{main:hellinger-gap}
 H^2(k_\varepsilon,\bar q_\varepsilon)
  =\frac{\varepsilon^2}{1024}
       \operatorname{Var}_\rho(|\nabla\log\rho|^2)+o(\varepsilon^2).
\end{equation}
\end{proposition}

\subsection{Scores and denoising}\label{main:score-section}

The two scores differ in the conditional mean toward which they
point. For KDE, draw $U\sim\rho$ and independent noise
$N\sim N(0,\varepsilon I_d/4)$. Then $U+N$ has density
$k_\varepsilon$, and Tweedie's identity~\cite{Efron} expresses its
score through the posterior mean of $U$. For self-EOT, draw
$(X,Y)\sim\pi_\varepsilon$ and use the conditional mean of $Y$.
Writing $s_{K,\varepsilon}:=\nabla\log k_\varepsilon$ and
$s_{E,\varepsilon}:=\nabla\log\bar q_\varepsilon$, we have
\begin{equation}\label{main:score-conditionals}
 s_{K,\varepsilon}(x)=\frac4\varepsilon
       \bigl(\E[U\mid U+N=x]-x\bigr),\qquad
 s_{E,\varepsilon}(x)=-\frac2\varepsilon\nabla f_\varepsilon(x)
       =\frac4\varepsilon\bigl(\E_{\pi_\varepsilon}[Y\mid X=x]-x\bigr).
\end{equation}
By \eqref{main:q}, $s_{E,\varepsilon}=2\nabla\log P_\varepsilon u_\varepsilon$,
and differentiating the Gaussian gives
\[
 \nabla\log P_\varepsilon u_\varepsilon(x)
 =\frac{\int 2(y-x)p_\varepsilon(x-y)u_\varepsilon(y)\dd y}
         {\varepsilon P_\varepsilon u_\varepsilon(x)}
 =\frac2\varepsilon\bigl(\E_{\pi_\varepsilon}[Y\mid X=x]-x\bigr).
\]

\begin{figure}
 \centering
 \includegraphics[width=.8\linewidth]{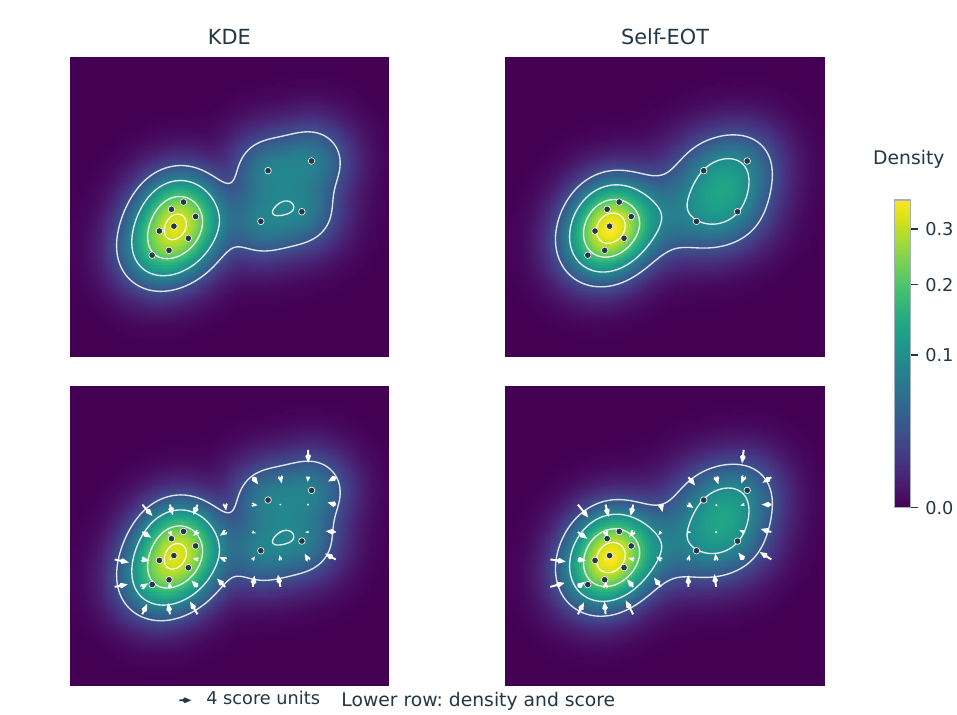}
 \caption{Density and score estimates from the same sparse twelve-point cloud,
with $\varepsilon=0.8$. Columns compare the matched KDE and self-EOT.
The upper row shows densities and the lower row additionally overlays their score fields.
Colors and white contours use common density levels. The points and
balancing factors are those of Figure~\ref{emp:components}. By \eqref{main:score-conditionals}, a score
arrow multiplied by $\varepsilon/4$ gives its denoising displacement.}
 \label{emp:denoising}
\end{figure}

Figure~\ref{emp:denoising} shows how balancing changes the density and
its denoising field. Differentiating \eqref{main:intro-expansion} removes
the spatial constant (Corollary~\ref{main:gradient-expansion}). The factor
$-2/\varepsilon$ in \eqref{main:score-conditionals} then turns the quadratic
term in the potential into the leading score bias.

\begin{proposition}[The score correction]\label{main:scores}
Under the \hyperref[main:regularity-score]{strong assumption}, the
self-EOT score $s_{E,\varepsilon}$ and KDE score $s_{K,\varepsilon}$
defined in~\eqref{main:score-conditionals} satisfy, in $L^2(\rho)$,
\begin{align}
 s_{E,\varepsilon}
  &=\nabla\log\rho+\frac\varepsilon4\nabla\!\left(\frac{\Delta h}{h}\right)
          +o(\varepsilon),\label{main:score-expansion}\\*
 s_{K,\varepsilon}-s_{E,\varepsilon}
  &=\frac\varepsilon{16}\nabla|\nabla\log\rho|^2+o(\varepsilon).
 \label{main:score-difference}
\end{align}
\end{proposition}
For the first line, differentiate~\eqref{main:q} and recall the
log correction $\phi_\varepsilon=\log(u_\varepsilon/h)$
from~\eqref{main:sketch-target}. This gives
$s_{E,\varepsilon}=\nabla\log\rho-2\nabla\phi_\varepsilon$,
whose expansion follows from Corollary~\ref{main:gradient-expansion}.
The matched KDE score satisfies
\[
 s_{K,\varepsilon}=\nabla\log\rho
       +\tfrac\varepsilon8\nabla(\Delta\rho/\rho)+o_{L^2(\rho)}(\varepsilon)
\]
by Appendix~\ref{app:score-comparison-proof}. Subtracting the
self-EOT expansion and using~\eqref{main:score-a} gives the second line.

\begin{example}[Bias for a Gaussian density]\label{main:gaussian-bias-example}
For $\rho=N(0,1)$, $(\log\rho)'(x)=-x$ and $I(\rho)=1$. Substituting these
into \eqref{main:density-bias} and \eqref{main:score-expansion} gives
\[
 \begin{aligned}
 k_\varepsilon-\rho&=\tfrac\varepsilon8(x^2-1)\rho+o(\varepsilon),
 &\bar q_\varepsilon-\rho&=\tfrac\varepsilon{16}(x^2-1)\rho+o(\varepsilon),\\
 s_{K,\varepsilon}+x&=\tfrac\varepsilon4x+o(\varepsilon),
 &s_{E,\varepsilon}+x&=\tfrac\varepsilon8x+o(\varepsilon).
 \end{aligned}
\]
Balancing halves both leading biases. We demonstrate this gain in Figure~\ref{main:figure}.
\end{example}

\begin{figure}[htbp]
 \centering
 \includegraphics[width=.8\linewidth]{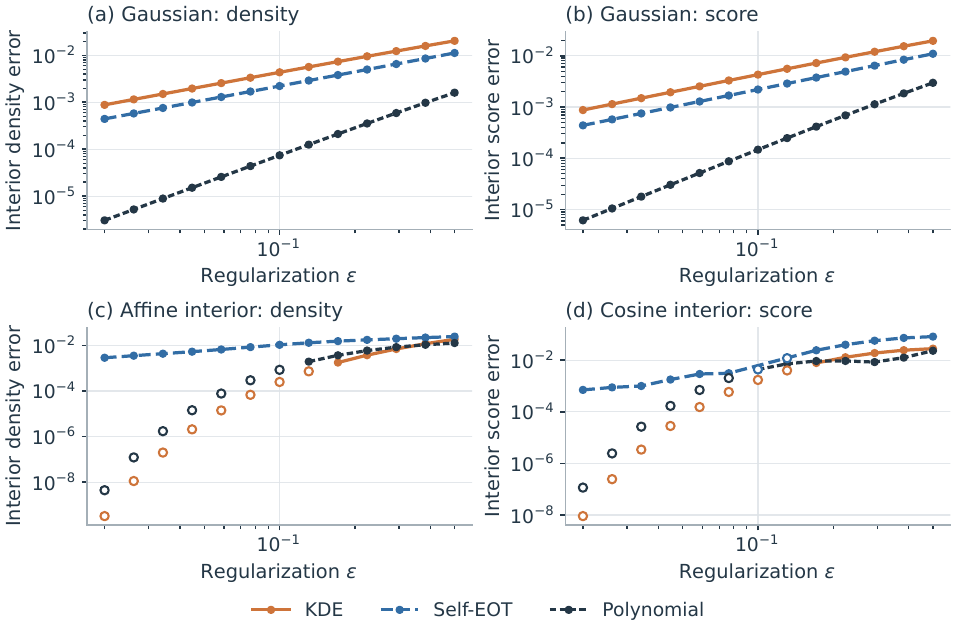}
 \caption{Density and score bias at matched component covariance. Gaussian examples
favor self-EOT, while affine-density and cosine-score interiors favor KDEs. Errors are evaluated on $[-0.5,0.5]$, using
Lebesgue $L^2$ for density and input-weighted $L^2$ for score. The polynomial comparator uses the fourth-order Gaussian kernel in
Section~\ref{app:boundary}. Open circles mark errors that change by more than $5\%$ when the mesh
is refined, and their whiskers span the values from the coarse and refined meshes.
}
 \label{emp:bias-comparisons}
\end{figure}

\begin{example}[When the leading KDE bias vanishes]\label{main:kde-bias-example}
In each example let $Z$ denote the normalizing constant of the full
density. On an interval where $\rho(x)=(\alpha+\beta x)/Z>0$,
the curvature $\rho''$ vanishes. Hence
\[
 k_\varepsilon-\rho=\tfrac\varepsilon8\rho''+o(\varepsilon)
                  =o(\varepsilon),\qquad
 \bar q_\varepsilon-\rho
   =\tfrac{\varepsilon\rho}{16}
           \left(I(\rho)-\frac{\beta^2}{(\alpha+\beta x)^2}\right)+o(\varepsilon).
\]
For $\beta\ne0$, the self-EOT coefficient is not identically zero on the
interval. For score estimation, take $\rho(x)=\cos x/Z$ on an interval
inside $(-\pi/2,\pi/2)$. Since $\rho''/\rho=-1$ there,
\[
 s_{K,\varepsilon}-(\log\rho)'
   =\tfrac\varepsilon8(\rho''/\rho)'+o(\varepsilon)=o(\varepsilon),
 \qquad
 s_{E,\varepsilon}-(\log\rho)'
   =-\tfrac\varepsilon8\tan x\sec^2x+o(\varepsilon).
\]
We add smooth exponential-tail completions to both examples to make them compatible with our results. Their
construction and the uniform interior estimates are in
Section~\ref{app:computation:s5}; Figure~\ref{emp:bias-comparisons}
illustrates the comparisons.
\end{example}

\subsection{Higher-order approximation of the Langevin generator}\label{main:diffusion-section}

Leading eigenfunctions of a kernel transition operator can reveal
slowly varying features of a distribution and provide coordinates
for dimension reduction~\cite{nadler:06}. The self-EOT coupling
defines such a walk through the same conditional law that gives
the score in~\eqref{main:score-conditionals}. For a test function
$g$, its transition operator is
\begin{equation}\label{main:transition}
 T_\varepsilon g(x)
    =\E_{\pi_\varepsilon}[g(Y)\mid X=x]
    =\frac{P_\varepsilon(u_\varepsilon g)(x)}
            {P_\varepsilon u_\varepsilon(x)},
 \qquad \rho T_\varepsilon=\rho.
\end{equation}
Both marginals of $\pi_\varepsilon$ equal $\rho$, so the resulting
random walk preserves $\rho$ at every bandwidth.
The KDE denoising posterior defines another transition operator,
\[
 Q_\varepsilon g(x)=\E[g(U)\mid U+N=x]
   =\frac{P_{\varepsilon/2}(\rho g)(x)}{P_{\varepsilon/2}\rho(x)}.
\]
The invariant distribution of this walk is proportional to
$\rho P_{\varepsilon/2}\rho$, which approaches
$\rho^2/\int\rho^2$ as $\varepsilon\downarrow0$. See
Section~\ref{app:computation:s3} for more details.

Under the conditions
of Theorem~\ref{main:laplacian-extrapolation},
\[
 \frac{T_\varepsilon g-g}{\varepsilon}
       =\mathcal Lg+O(\varepsilon),\qquad
 \mathcal Lg=\tfrac14(\Delta g+\nabla\log\rho\cdot\nabla g).
\]
Here $\mathcal L$ is the backward Fokker--Planck operator for the
Langevin diffusion with invariant density $\rho$~\cite{nadler:06}.
The factor $1/4$ comes from the Gaussian kernel in~\eqref{main:heat}.

Richardson extrapolation~\cite{RG} combines estimates at different
bandwidths to cancel successive terms in their bias expansions.
For example, the leading bias cancels between two scales,
\[
 2\frac{T_{\varepsilon/2}-I}{\varepsilon/2}
     -\frac{T_\varepsilon-I}{\varepsilon}
       =\mathcal L+O(\varepsilon^2),
\]
on smooth test functions. For any fixed $p\ge2$,
the weights in~\eqref{main:intro-diffusion-result} cancel the first
$p-1$ bias terms and give $O(\varepsilon^p)$ uniform error under
the regularity assumptions of Section~\ref{app:high-order-laplacian}.
Using $p$ symmetric Sinkhorn updates to approximate the scaling
at each bandwidth preserves this rate (Proposition~\ref{computation:prop:finite-laplacian}).
Section~\ref{app:numerics:diffusion} compares the invariant laws
and graph estimates numerically.
\section{Density corrections}\label{main:positive-corrections}

Even at exact balance, the self-EOT density generally has a bias
of order $\varepsilon$. We remove the leading term in two ways.
Halving the Gaussian variance while keeping the balancing weights
fixed gives a direct sampler. Combining log densities at two
bandwidths gives cubic accuracy for density and score estimation
(Corollary~\ref{main:positive-cubic}).

\subsection{Midpoint correction}\label{main:midpoint-section}

Following Wormell and Reich~\cite{WR}, we replace $P_\varepsilon$
by $P_{\varepsilon/2}$ in $(P_\varepsilon u_\varepsilon)^2$
while keeping $u_\varepsilon$ fixed. Recall that $h=\sqrt\rho$ and
that~\eqref{main:phi} suggests $u_\varepsilon\approx h-\varepsilon\Delta h/8$.
Smoothing $h$ with $P_t$ adds $t\Delta h/4$ to first order.
Thus $t=\varepsilon/2$ cancels the correction in the scaling, whereas
$t=\varepsilon$ leaves a term $\varepsilon\Delta h/8$.
Since $h\in H^2(\dd x)$,
\[
 P_{\varepsilon/2}\left(h-\frac\varepsilon8\Delta h\right)
   =h+\frac\varepsilon8\Delta h-\frac\varepsilon8\Delta h
                       +o_{L^2(\dd x)}(\varepsilon)
   =h+o_{L^2(\dd x)}(\varepsilon).
\]
The square $(P_{\varepsilon/2}u_\varepsilon)^2$ is already a
probability density. To sample from it, draw $(X,Y)\sim\pi_\varepsilon$
and an independent $G\sim N(0,I_d)$, and return
\begin{equation}\label{main:sampler}
 Z=\frac{X+Y}{2}+\sqrt{\frac\varepsilon8}\,G.
\end{equation}
For finite data, this amounts to choosing a midpoint with the pair
probabilities $\pi_{ij}$ in~\eqref{main:finite} and adding Gaussian
noise. The resulting density is
$r_{n,\varepsilon}(z)=\sum_{ij}\pi_{ij}
 p_{\varepsilon/4}(z-(x_i+x_j)/2)$.

To identify the population density $r_\varepsilon$ of $Z$, complete
the square in the product of the two Gaussian kernels
(Lemma~\ref{comparison:lem:midpoint-density}),
\begin{equation}\label{main:factorization}
 p_\varepsilon(x-y)p_{\varepsilon/4}(z-(x+y)/2)
   =p_{\varepsilon/2}(z-x)p_{\varepsilon/2}(z-y).
\end{equation}
Multiplying by $u_\varepsilon(x)u_\varepsilon(y)$ and integrating gives
\[
 \begin{aligned}
 r_\varepsilon(z)
 &=\iint [u_\varepsilon(x)p_{\varepsilon/2}(z-x)]
          [u_\varepsilon(y)p_{\varepsilon/2}(z-y)]\dd x\dd y\\
 &=\left(\int u_\varepsilon(x)p_{\varepsilon/2}(z-x)\dd x\right)^2
   =(P_{\varepsilon/2}u_\varepsilon(z))^2.
 \end{aligned}
\]
\begin{proposition}[Midpoint bias]\label{main:midpoint}
Under the \hyperref[main:regularity-base]{base assumption},
\begin{equation}\label{main:mid-bias}
 H(r_\varepsilon,\rho)=o(\varepsilon),\qquad
 \|r_\varepsilon-\rho\|_1=o(\varepsilon).
\end{equation}
\end{proposition}
Indeed, Lemma~\ref{core:lem:smoothed-factor} gives
$H(r_\varepsilon,\rho)=\|P_{\varepsilon/2}u_\varepsilon-h\|_2=o(\varepsilon)$.
The second bound follows from $\|r_\varepsilon-\rho\|_1\le2H(r_\varepsilon,\rho)$.
Under the stronger assumptions of Corollary~\ref{main:positive-cubic},
expanding $P_{\varepsilon/2}u_\varepsilon$ one order further gives
$H(r_\varepsilon,\rho)=O(\varepsilon^2)$
(Proposition~\ref{extensions:prop:midpoint-second}).

\subsection{Log-density extrapolation}\label{main:higher-order}

Multiplicative bias correction has a long history in density
estimation~\cite{JLN}. We apply Richardson extrapolation~\cite{RG}
to log densities. Exponentiating gives a product of estimates at
different bandwidths, with powers chosen to cancel successive bias
terms. Unlike an additive correction with negative
weights, the resulting product stays positive.

\begin{proposition}[Bias cancellation by log-density extrapolation]
\label{extensions:prop:general-extrapolation}
Let $\rho$ be a strictly positive $C^1$ probability density on $\mathbb R^d$, and suppose positive densities $q_t$
satisfy, for an integer $p\ge2$,
\[
 \log(q_t(x)/\rho(x))=\gamma(t)+\sum_{r=1}^{p-1}a_r(x)t^r+R_t(x),
 \qquad a_r\in C_{\mathrm{ub}}^1,\quad
 \|R_t\|_{C_b^1}\le Ct^p,
\]
where $\gamma(t)$ is constant across $x$. For distinct positive
$c_1,\ldots,c_p$, put
\[
 \ell_j=\prod_{k\ne j}\frac{c_k}{c_k-c_j},\qquad
 \rho_\varepsilon^{[p]}
   =\frac{\prod_{j=1}^p q_{c_j\varepsilon}^{\ell_j}}
          {\int\prod_{j=1}^p q_{c_j\varepsilon}^{\ell_j}}.
\]
For sufficiently small $\varepsilon$, this is a positive probability
density, with
\begin{equation}\label{main:positive-extrapolation-bound}
 \|\rho_\varepsilon^{[p]}/\rho-1\|_\infty
 +\|\nabla\log\rho_\varepsilon^{[p]}-\nabla\log\rho\|_\infty
       =O(\varepsilon^p).
\end{equation}
\end{proposition}
Since $\sum_j\ell_j=1$ and $\sum_j\ell_jc_j^r=0$ for $1\le r<p$,
\[
 \sum_j\ell_j\log q_{c_j\varepsilon}
 =\log\rho+\sum_j\ell_j\gamma(c_j\varepsilon)
     +O_{C_b^1}(\varepsilon^p).
\]
Normalization removes the sum of constants $\sum_j\ell_j\gamma(c_j\varepsilon)$.
Section~\ref{extensions:sec:general-extrapolation} proves the resulting
density and score bounds.

For self-EOT, the key is the missing cubic term in the potential
(Section~\ref{main:potential-coefficients}). Since
$\log\bar q_\varepsilon=-2f_\varepsilon/\varepsilon$ up to an additive
constant, the log density has no spatially varying quadratic term.
Under the assumptions of the next corollary,
\[
 \log(\bar q_\varepsilon/\rho)
   =\gamma(\varepsilon)+\frac\varepsilon4\frac{\Delta h}{h}
      +O_{C_b^1}(\varepsilon^3),
 \qquad \gamma(\varepsilon)\text{ constant in $x$}.
\]
Subtracting the expansion at $2\varepsilon$ from twice the expansion
at $\varepsilon$ cancels the linear term. Normalizing the resulting
quotient removes the constant $2\gamma(\varepsilon)-\gamma(2\varepsilon)$.

\begin{figure}[htbp]
 \centering
 \includegraphics[width=.8\linewidth]{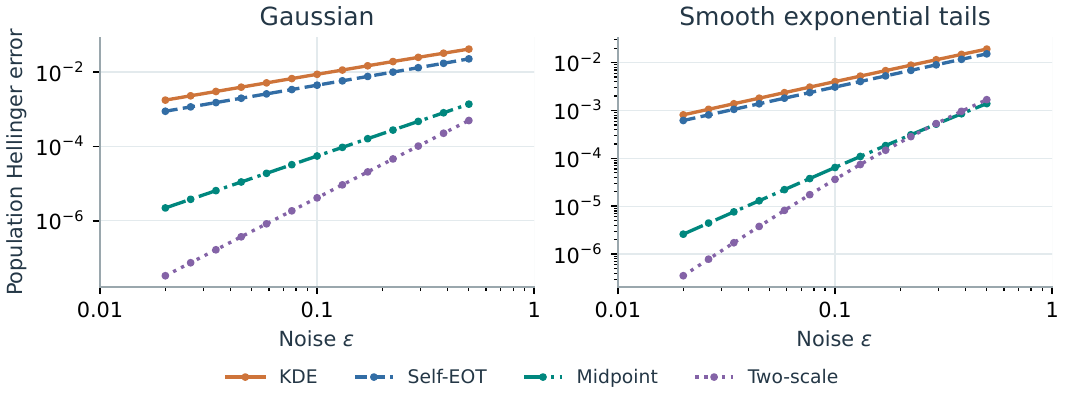}
 \caption{Population Hellinger error for a Gaussian density and
$\rho(x)\propto\exp(-\sqrt{1+x^2})$. KDE and ordinary self-EOT
retain first-order bias. Both corrections remove the leading term.}
 \label{emp:positive-orders}
\end{figure}

\begin{corollary}[Cubic self-EOT correction]\label{main:positive-cubic}
If $\nabla\log\rho\in C_{\mathrm{ub}}^6$ and $\rho$ has finite
second moment, the normalized quotient
$\rho_\varepsilon^R=(\bar q_\varepsilon^2/\bar q_{2\varepsilon})/
\int(\bar q_\varepsilon^2/\bar q_{2\varepsilon})$ has relative-density
and score errors, in the norms of
\eqref{main:positive-extrapolation-bound}, of order $O(\varepsilon^3)$.
\end{corollary}
The weights $(2,-1)$ give the score
$\nabla\log\rho_\varepsilon^R=2s_{E,\varepsilon}-s_{E,2\varepsilon}$
(Section~\ref{extensions:sec:two-scale}).
Figure~\ref{main:figure} compares population biases at one bandwidth.
Figure~\ref{emp:positive-orders} shows their decay as $\varepsilon$
decreases for a Gaussian and a density with bounded score.

\FloatBarrier

The midpoint cancellation also holds for the mean of the empirical
estimator when the sample is large enough relative to the bandwidth.
Under the assumptions of Corollary~\ref{main:sampling-rate},
Section~\ref{app:bias} gives a sufficient condition for
$\|\E r_{n,\varepsilon}-\rho\|_1=o(\varepsilon)$.
Section~\ref{app:numerics:selection} compares finite-sample risks
when each method selects its bandwidth on independent data.

\FloatBarrier
\Needspace{7\baselineskip}
\section{Approximating self-EOT}\label{main:approximation}

Computing entropic optimal transport between two discrete
distributions is a matrix scaling problem. The row sums of the
transport matrix specify how much mass each source sends, and the
column sums specify how much each destination receives. Sinkhorn's
algorithm alternately rescales the rows and columns of a kernel
matrix to match these prescribed sums~\cite{GN}.

For self-EOT, symmetry lets us update rows and columns together.
Given observations $x_i$ with weights $w_i$, we start with the
weighted Gaussian kernel
$\Gamma_{ij}=w_iw_j e^{-|x_i-x_j|^2/\varepsilon}$. The target
sum is $w_i$ for both row $i$ and column $i$~\eqref{main:finite}.

Suppose row $i$ has half its target mass. Doubling the row gives
it the correct sum but breaks symmetry. The symmetric Sinkhorn
update~\cite{FS} splits the correction between the row and
the corresponding column, multiplying each by $\sqrt2$.
In general, if row $i$ has $d_i$ times its target mass, we
multiply row $i$ and column $i$ by $1/\sqrt{d_i}$. Thus
\[
 d_i=\frac{\sum_j\Gamma_{ij}}{w_i},\qquad
 \Gamma_{ij}^+=\frac{\Gamma_{ij}}{\sqrt{d_i d_j}}.
\]
If every row has half its target mass, this doubles every entry
and restores both marginals in one step. When the ratios differ,
entries in the same row receive different corrections through
their columns. We therefore recompute the ratios and repeat.

Each update requires one multiplication by the Gaussian kernel
matrix. We show that for smooth population densities each such
step gains one order of accuracy in $\varepsilon$. For a given
sample, we use the row sums to decide when to stop.

\subsection{Symmetric updates}\label{uniform:sec:iterations}

To study the accuracy of a fixed number of updates, we follow
the density estimate through the iteration. The first update
will give a Gaussian KDE.

Let $u$ be the current scaling factor for a population density
$\rho$. Integrating over the second observation gives the
analogue of a row sum,
\[
 \int u(x)p_\varepsilon(x-y)u(y)\dd y=u(x)(P_\varepsilon u)(x).
\]
Dividing this marginal by its target $\rho$ gives the ratio
$\eta$ used in the symmetric update~\cite[Eq.~(25)]{FS},
\[
 \eta=\frac{uP_\varepsilon u}{\rho},\qquad
 u^+=\frac{u}{\sqrt\eta}.
\]
At exact balance, $u_\varepsilon P_\varepsilon u_\varepsilon=\rho$,
so the unnormalized density in~\eqref{main:q} satisfies
$q_\varepsilon=(P_\varepsilon u_\varepsilon)^2
=(\rho/u_\varepsilon)^2$. The second expression lets us read
off the update for the density. Setting $q=(\rho/u)^2$ gives
\[
 q^+=\left(\frac{\rho}{u^+}\right)^2
     =q\eta
     =\frac{qu}{\rho}P_\varepsilon u
     =\sqrt q\,P_\varepsilon\!\left(\frac{\rho}{\sqrt q}\right).
\]
We start with the unnormalized pair density $\rho(x)p_\varepsilon(x-y)\rho(y)$,
so initially $u=\rho$ and $q=1$. The iteration becomes
\begin{equation}\label{uniform:eq:iteration}
 q_{\varepsilon,0}=1,\qquad
 q_{\varepsilon,j+1}
   =\sqrt{q_{\varepsilon,j}}\,
       P_\varepsilon\left(\rho/\sqrt{q_{\varepsilon,j}}\right).
\end{equation}
The first iterate $q_{\varepsilon,1}=P_\varepsilon\rho$ is a KDE with kernel covariance $\varepsilon I_d/2$, twice that of
$k_\varepsilon=P_{\varepsilon/2}\rho$. The second is the explicit correction
\[
 q_{\varepsilon,2}=\sqrt{P_\varepsilon\rho}\,
       P_\varepsilon\!\left(\frac\rho{\sqrt{P_\varepsilon\rho}}\right).
\]
Normalizing gives an approximation to the balanced density,
\[
 \bar q_{\varepsilon,j}=\frac{q_{\varepsilon,j}}{\int q_{\varepsilon,j}},
 \qquad \bar q_\varepsilon=\frac{q_\varepsilon}{\int q_\varepsilon},
 \qquad j\ge1.
\]

\begin{theorem}[Accuracy after \(m\) symmetric Sinkhorn updates]\label{main:fixed-updates}
Fix $m\ge1$. Suppose $V=-\log\rho\in C^{2m}(\mathbb R^d)$ has bounded
derivatives of orders $2,\ldots,2m$ and
$\int |x|^2\rho(x)\dd x<\infty$.
For all sufficiently small $\varepsilon$, the iterates
\eqref{uniform:eq:iteration} satisfy the following bounds with a
constant $C_m$ that may depend on $m$,
\begin{equation}\label{uniform:eq:iteration-hellinger}
 \|\sqrt{q_{\varepsilon,m}}-\sqrt{q_\varepsilon}\|_{L^2(\dd x)}
   +H(\bar q_{\varepsilon,m},\bar q_\varepsilon)
                                         \le C_m\varepsilon^m.
\end{equation}
Set $f_{\varepsilon,m}=-(\varepsilon/2)\log((\pi\varepsilon)^{d/2}q_{\varepsilon,m})$. Then
\begin{equation}\label{uniform:eq:weighted-potential}
 \|f_{\varepsilon,m}-f_\varepsilon\|_{L^2(\rho)}
       \le C_m\varepsilon^{m+1}.
\end{equation}
\end{theorem}

To see why each update gains an order, write
$e_j=\tfrac12\log(q_{\varepsilon,j}/q_\varepsilon)$.
To first order, $e_{j+1}=(e_j-T_\varepsilon e_j)/2$
(Section~\ref{updates:sec:mechanism}). A constant error disappears,
and a smooth error differs from its local average by order
$\varepsilon$. Sections~\ref{app:weighted-updates}--\ref{app:fixed-update-proof}
justify this approximation for the successive iterates.
Figure~\ref{emp:updates} illustrates the predicted rates, with the
numerical protocol in Appendix~\ref{app:numerics:work}.

\begin{figure}[htbp]
 \centering
 \includegraphics[width=.8\linewidth]{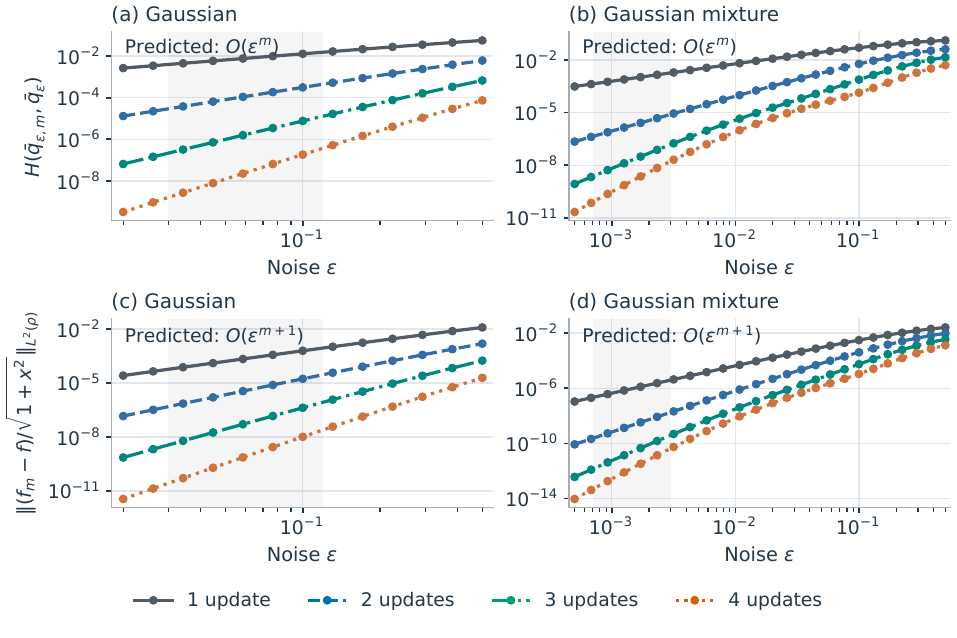}
 \caption{Error after $m=1,\ldots,4$ Gaussian updates, measured against
fully balanced population self-EOT at the same $\varepsilon$.
Top panels show Hellinger distance between the normalized densities and
bottom panels show $\|(f_{\varepsilon,m}-f_\varepsilon)/\sqrt{1+|x|^2}\|_{L^2(\rho)}$.
This downweights the tails, so \eqref{uniform:eq:weighted-potential}
also bounds the plotted error.
The legend gives the update count. The annotations give the theorem's
predicted powers $\varepsilon^m$ and $\varepsilon^{m+1}$. Shading marks the windows used to fit slopes.
Both axes are logarithmic.}
 \label{emp:updates}
\end{figure}

\subsection{Potential and cost coefficients}\label{main:potential-coefficients}

The first $m$ updates determine the expansion of $f_\varepsilon$
through order $m$. A symmetry of the marginal equation explains why
all odd powers beyond the linear term vanish. In particular, the
cubic term vanishes, leaving no quadratic term in $\log q_\varepsilon$
to cancel in Corollary~\ref{main:positive-cubic}.

\begin{corollary}[Potential and cost expansions]\label{main:potential-series}
Fix $m\ge2$. If $\nabla\log\rho\in C_{\mathrm{ub}}^{2m-1}$ and $\rho$ has
finite second moment, there are coefficients $c_n$, determined by $\rho$,
such that
\begin{equation}\label{main:eq:potential-series}
 f_\varepsilon=-\frac{d\varepsilon}{4}\log(\pi\varepsilon)
      -\frac\varepsilon2\log\rho
      +\sum_{n=1}^{m-1}\varepsilon^{n+1}c_n
      +O_\infty(\varepsilon^{m+1}),\qquad c_{2j}=0\quad(2j<m).
\end{equation}
With $h=\sqrt\rho$, the first coefficient is $c_1=-\Delta h/(8h)$.
Writing $\mathcal C_\varepsilon$ for the value in \eqref{main:eot}, the
cost expansion follows from $\mathcal C_\varepsilon=2\E_\rho f_\varepsilon$.
\end{corollary}
In particular, $m=4$ gives
\begin{equation}\label{main:cost-fourth}
 \mathcal C_\varepsilon
 =-\frac{d\varepsilon}{2}\log(\pi\varepsilon)
   -\varepsilon\int\rho\log\rho
   +\frac{\varepsilon^2}{16}I(\rho)
   -\frac{\varepsilon^4}{768}\E_\rho\!\left|\nabla\!\left(\frac{\Delta h}{h}\right)\right|^2
   +O(\varepsilon^5).
\end{equation}
Example~\ref{uniform:ex:quartic-potential} evaluates the quartic
coefficient. We explain here why the cubic term vanishes.

\begin{proof}[Cancellation of odd powers in $f_\varepsilon$ beyond order one]
By~\eqref{main:potential-coordinate}, the term
$\varepsilon^{n+1}c_n$ in $f_\varepsilon$ corresponds to
$\varepsilon^n c_n$ in $\phi_\varepsilon=\log(u_\varepsilon/h)$.
Write $t$ for the formal expansion variable and
$C(t):=\sum_{n=1}^{m-1}c_nt^n$. We show that $C(t)$ and $-C(-t)$
solve the same coefficient equation, whose solution is unique.
Substituting $u_t=he^{C(t)}$ in $u_tP_tu_t=h^2$ gives
\[
 (he^{C(t)})P_t(he^{C(t)})=h^2,
 \qquad P_t(he^{C(t)})=he^{-C(t)}.
\]
Here all equalities are modulo $t^m$, meaning equality of coefficients
through degree $m-1$. Exponentials and products are truncated at that
degree. Write the heat polynomial and its inverse as
\[
 \mathsf H_t=\sum_{k=0}^{m-1}\frac{t^k\Delta^k}{4^kk!},\qquad
 \mathsf J_t=\sum_{k=0}^{m-1}\frac{(-t)^k\Delta^k}{4^kk!}.
\]
These are finite polynomial operations on the coefficients. Write
$[t^n]F$ for the coefficient of $t^n$ in $F$. Their product is the
identity at every retained degree, since
\[
 [t^n](\mathsf J_t\mathsf H_t)
 =\frac{\Delta^n}{4^nn!}\sum_{k=0}^n\binom nk(-1)^k=0
 \quad(1\le n<m),\qquad [t^0](\mathsf J_t\mathsf H_t)=I.
\]
Applying $\mathsf J_t$ to the coefficient equation exchanges its two
factors. Replacing $t$ by $-t$ then gives
\[
 \mathsf J_t(he^{-C(t)})=he^{C(t)},\qquad
 \mathsf H_t(he^{-C(-t)})=he^{C(-t)}.
\]
Thus $-C(-t)$ satisfies the same coefficient equation as $C(t)$.

To see why that equation determines the coefficients uniquely, suppose
$C_{n-1}(t)=\sum_{k<n}c_kt^k$ has cancelled all degrees below $n$.
A candidate coefficient $v=v(x)$ enters once at each endpoint.
Adding $t^nv$ therefore changes the degree-$n$ coefficient of the
marginal by $2h^2v$,
\[
 (he^{C_{n-1}+t^nv})\mathsf H_t(he^{C_{n-1}+t^nv})
 =(he^{C_{n-1}})\mathsf H_t(he^{C_{n-1}})+2t^nh^2v
 \pmod{t^{n+1}}.
\]
Starting with $C_0=0$, the required coefficients are therefore
\begin{equation}\label{uniform:eq:coefficient-recursion}
 \begin{gathered}
 R_n=[t^n]\left\{
   e^{C_{n-1}}h^{-1}\mathsf H_t(he^{C_{n-1}})-1\right\},\\
 c_n=-\tfrac12R_n,\qquad C_n=C_{n-1}+t^nc_n,
                   \qquad 1\le n<m.
 \end{gathered}
\end{equation}
For example, $R_1=\Delta h/(4h)$ gives $c_1=-\Delta h/(8h)$.
The factor $h>0$ ensures that each step has exactly one solution.
Hence $C(t)=-C(-t)$, so $c_n=(-1)^{n+1}c_n$ and $c_{2j}=0$.
\end{proof}
Proposition~\ref{uniform:prop:potential-series} and its proof supply the
analytic remainder estimates, including the integral versions under finite
second moment.

\subsection{A stopping criterion for Sinkhorn iterations}\label{main:certificates}

On a fixed sample, let $a_i$ be the cumulative multiplier for
observation $x_i$. The current matrix and its row ratios are
\[
 \Gamma^a_{ij}=w_iw_j a_iK_{ij}a_j,\qquad
 K_{ij}=e^{-|x_i-x_j|^2/\varepsilon},\qquad
 d_i=a_i\sum_jK_{ij}w_ja_j.
\]
The deviations of $d_i$ from one tell us when to stop the Sinkhorn
iteration. Write $f_a(i)=\varepsilon\log a_i$ for the current
potential and $f_*$ for its value at exact balance. For the midpoint
sampler, draw $(x_i,x_j)$ with probability
$\Gamma^a_{ij}/\sum_{k,\ell}\Gamma^a_{k\ell}$ and add Gaussian
noise to the midpoint as in~\eqref{main:sampler}. Denote the
resulting density by $r_a$.

\begin{proposition}[Error bounds from approximate marginal constraints]\label{main:certificate-result}\label{main:row-tolerance}
If $\max_i|d_i-1|\le\tau<1$, then
\[
 \|f_a-f_*\|_{L^2(w)}\le\frac{\varepsilon\tau}{1-\tau},
 \qquad
 \|r_a-r_{n,\varepsilon}\|_1\le\frac{\sqrt2\tau}{1-\tau}.
\]
Here $\|v\|_{L^2(w)}^2=\sum_iw_iv_i^2$, and $r_{n,\varepsilon}$ uses
the exactly balanced empirical joint.
\end{proposition}
The potential bound follows from Lemma~\ref{main:residual} applied
to the finite weighted kernel. For the midpoint bound, we first
control the error in the pair probabilities. Taking midpoints and
adding independent Gaussian noise cannot increase the $L^1$ distance
(Section~\ref{app:computation:s2}). We can thus stop as soon as the
bound for the desired output falls below its tolerance. On two 2048-point inputs at $\varepsilon=0.25$, a
$10^{-3}$ midpoint target is certified in five or six kernel products,
versus 35 or 36 for the same solver continued to tight marginal
precision (Section~\ref{app:numerics:work}).

\begin{figure}[htbp]\centering
\includegraphics[width=.67\linewidth]{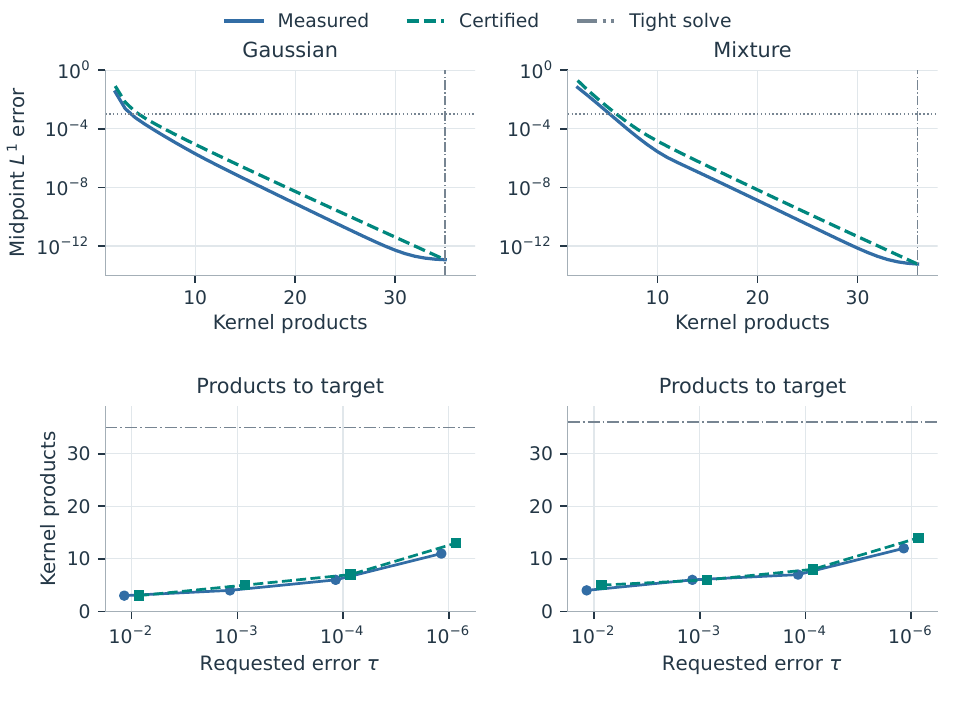}
\caption{Work at a prescribed midpoint accuracy on two 2048-point inputs,
$\varepsilon=0.25$. Upper panels show measured $L^1$ error, including
the reference allowance, and its observable bound. Lower panels plot
the first product counts attaining each requested error, measured
using the reference or certified without it. Grey lines mark the same
algorithm continued to tight marginal precision. Counts include the
final check and exclude common kernel construction and density evaluation.}
 \label{emp:work-accuracy}\end{figure}

These bounds measure the error incurred by stopping early.
Even at exact balance, smoothing bias and sampling error remain
(Section~\ref{main:positive-corrections} and Appendix~\ref{app:statistics}).

\FloatBarrier
\section{Discussion}\label{main:discussion}

Much of the appeal of Gaussian kernel methods lies in their
simplicity. A single convolution estimates the density, and
differentiating its logarithm gives an estimate of the score.
Self-EOT uses the same Gaussian kernel but also balances the weights
of pairs of observations. To isolate the effect of balancing, we
compared the two estimators at matched Gaussian component widths
(Section~\ref{main:density-section}).

The expansion of the self-EOT potential reveals a difference in
what the two methods smooth. KDE smooths the density $\rho$ directly.
To first order, self-EOT applies the same Gaussian smoothing to
$h=\sqrt\rho$, then squares the result and normalizes it. Whether
this reduces the bias depends on the shape of $\rho$.

For a standard Gaussian, balancing halves the leading density and
score biases (Example~\ref{main:gaussian-bias-example}). On an interval
where $\rho$ is affine with nonzero slope, however, $\rho''=0$ while
$h''<0$. There the leading density bias of KDE vanishes, whereas
the leading self-EOT bias is generally nonzero
(Example~\ref{main:kde-bias-example}).

We can also compare the two estimators over the entire distribution. By
\eqref{main:hellinger-risks}, the leading Hellinger errors at matched
widths are proportional to the standard deviations under $\rho$
of $\Delta\rho/(2\rho)$ for KDE and $\Delta h/h$ for self-EOT.
Since $\Delta\rho/(2\rho)=\Delta h/h+|\nabla\log\rho|^2/4$,
expanding the variance shows that KDE has smaller leading error
precisely when
\[
 \operatorname{Cov}_\rho\!\left(\frac{\Delta h}{h},|\nabla\log\rho|^2\right)
 <-\tfrac18\operatorname{Var}_\rho(|\nabla\log\rho|^2).
\]
In this case the squared score offsets enough of the variation
in $\Delta h/h$ to favor KDE.

Both methods allow us to cancel the leading bias by combining
estimates at two bandwidths. For KDE this generally leaves a
second-order error.
For sufficiently smooth densities with bounded score, self-EOT
achieves third-order accuracy with the same two bandwidths.

To understand this gain, recall that the leading density bias
comes from the quadratic term in $f_\varepsilon$.
Mordant~\cite[Proposition~4]{Mordant} identifies this term under
smoothness assumptions on a rescaled exponential of the potential.
We derive it from a finite second moment and a $C^2$ log density
with bounded Hessian. The accuracy of the correction, however,
depends on the next term.

Agarwal et
al.~\cite[Corollary~1]{AHMP} show that the self-transport cost
has no cubic term. Mulcahy and Pal~\cite[Corollary~2]{MP25}
give the corresponding result on manifolds (Section~\ref{main:related}).
Since $\mathcal C_\varepsilon=2\E_\rho f_\varepsilon$, cancellation
could occur upon averaging alone. We prove that it occurs pointwise.
For any fixed $m\ge2$, a finite second moment and
$\nabla\log\rho\in C_{\mathrm{ub}}^{2m-1}$ suffice to expand the
potential and cost on $\mathbb R^d$ through order $m$. Symmetry of
the marginal equation eliminates every odd power from $3$ through
$m$ (Corollary~\ref{main:potential-series}). The fourth-order cost
term measures the size of the leading score bias. It equals
$-\varepsilon^4\|b_\rho\|_{L^2(\rho)}^2/48$, where
$b_\rho=\tfrac14\nabla(\Delta h/h)$ is the bias coefficient
in~\eqref{main:score-expansion} (see~\eqref{main:cost-fourth}).

Pointwise cancellation lets us use Richardson extrapolation~\cite{RG}
directly on the log density, much as Chizat et al.~\cite{CRLVP20}
use it on Sinkhorn divergences. Since $f_\varepsilon$ has no cubic
term, $\log q_\varepsilon=-2f_\varepsilon/\varepsilon
-(d/2)\log(\pi\varepsilon)$ has no quadratic term.
Thus $2\log q_\varepsilon-\log q_{2\varepsilon}$ cancels the linear
term and, after exponentiation and normalization, gives cubic
accuracy for both relative density and score
(Corollary~\ref{main:positive-cubic}).

The gain can be substantial even when each method selects its own
bandwidth on validation data. In the one-dimensional experiments
of Figure~\ref{emp:confirmation}, the corrected density had $42\%$
of the mean integrated squared error of the separately tuned KDE
for the Gaussian and $53\%$ for the mixture. The Gaussian score
comparison in one dimension was less conclusive
(Section~\ref{app:numerics:selection}).

When the goal is to generate observations, the midpoint correction
has a practical advantage. Signed weights, useful in local polynomial regression,
can give negative density estimates in higher-order kernel smoothing~\cite{FG97,WS90}. Extrapolating log densities
preserves positivity, but the resulting quotient of Gaussian
mixtures no longer gives a simple rule for drawing a component.
Wormell and Reich~\cite{WR} suggest halving the Gaussian variance
when smoothing the balancing weights to estimate $\sqrt\rho$.
We show that on $\mathbb R^d$ squaring this estimate gives a density
with a direct sampler. Adding Gaussian noise to the midpoint of
a self-EOT pair removes the leading density bias
\eqref{main:sampler}--\eqref{main:mid-bias}.

The marginal constraint has a further advantage when a kernel is
used repeatedly to simulate a diffusion. In the mixture of
Figure~\ref{app:numerics:rare-mass}, the region nearest the smallest
component has probability $0.108$ under the input law. The Gaussian
posterior walk assigns it stationary probability $0.023$ at
$\varepsilon=0.12$. The self-EOT walk preserves its full mass at
every bandwidth.

Preserving the stationary law alone does not determine how accurately
the walk approximates the diffusion over time. Wormell and
Reich~\cite{WR} obtain second-order accuracy for the
diffusion semigroup on a flat torus. We approximate the generator
on $\mathbb R^d$ to any fixed order $p$ under the regularity
conditions of Theorem~\ref{main:laplacian-extrapolation}.

The cost of balancing depends on which of these properties we
wish to retain. Exact balance guarantees stationarity, but a few
iterations can suffice for high-order approximation. Ghosal and
Nutz~\cite{GN} study convergence as the iteration count grows.
We fix that count and let $\varepsilon$ decrease. At the population
level, three updates per bandwidth suffice for the cubic density
and score correction (Section~\ref{extensions:sec:two-scale}), and
$p$ updates at each of $p$ bandwidths preserve the order-$p$
generator approximation (Proposition~\ref{computation:prop:finite-laplacian}).

On a finite sample, the row sums provide a practical stopping rule.
For the midpoint sampler, Proposition~\ref{main:row-tolerance}
bounds the $L^1$ error due to incomplete balancing. Once this bound
is small relative to the statistical error, further iterations
can do little to improve the estimate.
\section*{Disclosure on AI Use}
We used AI tools to assist with drafting and revising the manuscript.
In particular, OpenAI's GPT-6.1 Sol helped extend our original
inverse-function argument, which required a uniformly bounded score,
to establish the leading potential expansion under a bounded
log-density Hessian and finite second moment. The authors assume
responsibility for all content.

\clearpage\appendix
\renewcommand{\topfraction}{.93}
\renewcommand{\bottomfraction}{.88}
\renewcommand{\textfraction}{.07}
\renewcommand{\floatpagefraction}{.70}
\setlength{\textfloatsep}{12pt plus 2pt minus 2pt}
\section*{Appendix contents}
\pdfbookmark[0]{Appendices}{appendix-contents}
Appendices A--F develop the estimator comparisons, Gaussian update guarantees,
diffusion results and numerical evidence. Appendices G--I collect the shared marginal,
Gaussian and remainder estimates used in their proofs.

\par\bigskip\noindent{\large\bfseries Further development}\par\nobreak\smallskip
\noindent\textbf{\hyperref[development:comparisons]{A. Density and score comparisons}}\hfill\pageref{development:comparisons}\par
{\small Bias expansions, Gaussian scales and examples favoring either estimator.}\par\medskip
\noindent\textbf{\hyperref[app:comparison]{B. Gaussian mixtures and positive density corrections}}\hfill\pageref{app:comparison}\par
{\small Midpoint densities, root smoothing and cancellation across bandwidths.}\par\medskip
\noindent\textbf{\hyperref[app:uniform]{C. Gaussian updates and potential expansions}}\hfill\pageref{app:uniform}\par
{\small Finite-update accuracy, the error-cancellation mechanism and potential/cost coefficients.}\par\medskip
\noindent\textbf{\hyperref[app:computation]{D. Diffusion and the effects of incomplete balancing}}\hfill\pageref{app:computation}\par
{\small Invariant laws, residual stopping bounds, Langevin accuracy and higher-order Laplacians.}\par\medskip
\noindent\textbf{\hyperref[app:statistics]{E. Statistical error}}\hfill\pageref{app:statistics}\par
{\small Sampling risk, statistical bias and linearization at fixed bandwidth.}\par\medskip
\noindent\textbf{\hyperref[app:numerics]{F. Numerical comparisons}}\hfill\pageref{app:numerics}\par
{\small Population bias, finite-sample risks, diffusion and work--accuracy.}\par

\par\bigskip\noindent{\large\bfseries Technical estimates}\par\nobreak\smallskip
\noindent\textbf{\hyperref[app:core]{G. Marginal stability and Gaussian calculus}}\hfill\pageref{app:core}\par
{\small Kernel energy, logarithmic control, heat remainders and conditional derivatives.}\par\medskip
\noindent\textbf{\hyperref[tech:updates]{H. Bounds for Gaussian updates}}\hfill\pageref{tech:updates}\par
{\small Uniform inverse bounds, finite coefficient recursion and complete remainder arguments.}\par\medskip
\noindent\textbf{\hyperref[tech:diffusion]{I. Diffusion operator estimates}}\hfill\pageref{tech:diffusion}\par
{\small Generator calculations, transition coefficients and Langevin flow regularity.}\par

\clearpage\section{Density and score comparisons}\label{development:comparisons}
For a Gaussian population, as shown in Section~\ref{main:classical}, at matched scale, self-EOT has
half the leading bias of KDE for both density and score estimation. Here we examine how this
gain depends on the shape of the population density.

The advantage can reverse even in a simple example. On an interval
where $\rho$ is affine with nonzero slope, the leading density bias
of KDE vanishes, while that of self-EOT generally does not. The
distinction lies in what we smooth. KDE smooths $\rho$ directly.
To first order, self-EOT smooths $h=\sqrt\rho$, then squares and
normalizes the result (Proposition~\ref{main:density}). On the
very interval where $\rho$ is affine, $h$ is strictly concave.

In any dimension, we can relate the two curvatures through the
population score $\sigma=\nabla\log\rho$. Since
$\Delta(h^2)=2h\Delta h+2|\nabla h|^2$,
\[
 a:=\frac{\Delta h}{h},\qquad
 a_K:=\frac{\Delta\rho}{2\rho}
    =a+\frac14|\sigma|^2.
\]
The standard deviations of $a$ and $a_K$ under $\rho$ determine the
leading Hellinger errors of self-EOT and KDE, respectively. The gradients
of the same two functions determine the leading score biases.

\subsection{Density and Hellinger error}\label{app:core:s4}
Hellinger distance compares the square roots of the two densities.
For self-EOT, \eqref{main:q} gives
$\sqrt{\bar q_\varepsilon}=P_\varepsilon u_\varepsilon/\sqrt{m_\varepsilon}$.
To see why we need the normalizing factor, observe that the marginal
equation fixes the $L^2$ norm after half the smoothing time.
Since $P_\varepsilon=P_{\varepsilon/2}P_{\varepsilon/2}$ and Gaussian
averaging contracts the $L^2$ norm, we have
\[
 m_\varepsilon=\|P_\varepsilon u_\varepsilon\|_2^2
 \le\|P_{\varepsilon/2}u_\varepsilon\|_2^2
 =\int u_\varepsilon P_\varepsilon u_\varepsilon\,\dd x
 =\int\rho\,\dd x=1.
\]
Restoring unit norm removes the part of the first-order change
parallel to $h$. In particular, a change proportional to $ha$ becomes
proportional to
\[
 ha-\langle h,ha\rangle h=h(a-\E_\rho a).
\]

\begin{proof}[Proof of Proposition~\ref{main:hellinger}]
Under the \hyperref[main:regularity-base]{base assumption},
Lemma~\ref{core:lem:smoothed-factor} gives
$P_\varepsilon u_\varepsilon=h+\tfrac\varepsilon8 ha+o_{L^2}(\varepsilon)$.
Normalizing by Lemma~\ref{core:lem:normalize-roots} and applying
Lemma~\ref{core:lem:kde-root} to $k_\varepsilon=P_{\varepsilon/2}\rho$
give
\[
 \sqrt{\bar q_\varepsilon}-h
   =\tfrac\varepsilon8 h(a-\E_\rho a)+o_{L^2}(\varepsilon),
 \qquad
 \sqrt{k_\varepsilon}-h
   =\tfrac\varepsilon8 ha_K+o_{L^2}(\varepsilon).
\]
The function $a_K$ already has mean zero under $\rho$. Indeed, integration by
parts (Lemma~\ref{core:lem:score-moments}) gives
\[
 \E_\rho a=\langle h,\Delta h\rangle
 =-\|\nabla h\|_2^2=-\tfrac14 I(\rho),\qquad
 \E_\rho a_K=\E_\rho a+\tfrac14\E_\rho|\sigma|^2=0,
\]
where $I(\rho)=\E_\rho|\sigma|^2$ is the Fisher information.
As $\|hg\|_2^2=\E_\rho g^2$, taking norms proves
\eqref{main:hellinger-risks}. If $\operatorname{SD}_\rho(a_K)=0$,
then $a_K=0$ and $\rho$ is harmonic, which is impossible for a positive
integrable function on $\mathbb R^d$.

Subtracting the expansions leaves only the centered squared score,
\[
 \sqrt{k_\varepsilon}-\sqrt{\bar q_\varepsilon}
 =\tfrac\varepsilon8 h(a_K-a+\E_\rho a)+o_{L^2}(\varepsilon)
 =\tfrac\varepsilon{32}h\bigl(|\sigma|^2-I(\rho)\bigr)+o_{L^2}(\varepsilon).
\]
Taking the squared norm gives~\eqref{main:hellinger-gap}.
\end{proof}

\subsection{Score bias at matched widths}\label{app:potential-derivative-proof}
\label{app:score-comparison-proof}
Since $\nabla\log p=2\nabla\log\sqrt p$, the two square-root
expansions suggest score biases of
$\varepsilon\nabla a/4$ and $\varepsilon\nabla a_K/4$, respectively.
The constant $\E_\rho a$ drops out upon differentiation. However, the $L^2$ remainders above give no control of their derivatives.
Instead, we differentiate the marginal equation before expanding,
as in Lemma~\ref{main:score-correction-identity}.

\begin{proof}[Proof of Corollary~\ref{main:gradient-expansion} and Proposition~\ref{main:scores}]
Recall from \eqref{main:sketch-target} that $\phi_\varepsilon=\log(u_\varepsilon/h)$.
Since $P_\varepsilon u_\varepsilon=\rho/u_\varepsilon$,
we have $\bar q_\varepsilon\propto\rho e^{-2\phi_\varepsilon}$ and hence
$s_{E,\varepsilon}=\sigma-2\nabla\phi_\varepsilon$.
To find the leading bias, let
$T_\varepsilon g=P_\varepsilon(u_\varepsilon g)/P_\varepsilon u_\varepsilon$
denote conditional averaging under the self-EOT joint.
By~\eqref{main:score-response},
\[
 \frac{\nabla\phi_\varepsilon}{\varepsilon}
 =-\tfrac12(I+T_\varepsilon)^{-1}g_\varepsilon,\qquad
 g_\varepsilon:=\frac{T_\varepsilon\sigma-\sigma}{\varepsilon}.
\]
Under the \hyperref[main:regularity-score]{strong assumption}, the first
two derivatives of $\sigma$ are bounded. Applying
Corollary~\ref{core:lem:conditional-moments} componentwise gives
\[
 g_\varepsilon\longrightarrow
 g:=\tfrac14(\Delta\sigma+D\sigma\,\sigma)
   =\tfrac12\nabla a
 \quad\text{in }L^2(\rho).
\]
For the last equality, differentiate
$a=\tfrac12\Div\sigma+\tfrac14|\sigma|^2$ and use
$\nabla\Div\sigma=\Delta\sigma$ and $\nabla|\sigma|^2=2D\sigma\,\sigma$,
since $\sigma$ is a gradient.

The same corollary gives $(I+T_\varepsilon)^{-1}g\to g/2$ for the
fixed limit $g$. We can replace $g$ by $g_\varepsilon$ because the
inverse has norm at most one. Indeed, in $L^2(\rho)$,
\[
 \|(I+T_\varepsilon)^{-1}g_\varepsilon-g/2\|
 \le\|g_\varepsilon-g\|
 +\|(I+T_\varepsilon)^{-1}g-g/2\|\longrightarrow0.
\]
Thus $\nabla\phi_\varepsilon/\varepsilon\to-g/4=-\nabla a/8$,
which completes Corollary~\ref{main:gradient-expansion} and gives
$s_{E,\varepsilon}=\sigma+\tfrac\varepsilon4\nabla a+o_{L^2(\rho)}(\varepsilon)$.

For KDE, $\nabla\rho=\rho\sigma$ gives a second conditional average.
By Corollary~\ref{core:lem:kde-score} at $t=\varepsilon/2$,
\[
 s_{K,\varepsilon}
 =\frac{P_{\varepsilon/2}(\rho\sigma)}{P_{\varepsilon/2}\rho}
 =\sigma+\tfrac\varepsilon8(\Delta\sigma+2D\sigma\,\sigma)
       +o_{L^2(\rho)}(\varepsilon)
 =\sigma+\tfrac\varepsilon4\nabla a_K+o_{L^2(\rho)}(\varepsilon),
\]
where $2a_K=\Div\sigma+|\sigma|^2$. Subtracting gives
\[
 s_{K,\varepsilon}-s_{E,\varepsilon}
 =\tfrac\varepsilon4\nabla(a_K-a)+o_{L^2(\rho)}(\varepsilon)
 =\tfrac\varepsilon{16}\nabla|\sigma|^2+o_{L^2(\rho)}(\varepsilon).
\]
\end{proof}

\subsection{Examples favoring either estimator}\label{app:bias-examples}
For a Gaussian density, balancing halves the leading bias in both
the density and the score. We first compute the exact smoothing
scales in this case. We then construct densities for which KDE
has smaller bias on an interval, using an affine function for the
density comparison and a cosine for the score comparison.

\subsubsection{An exact Gaussian benchmark}\label{uniform:sec:gaussian}
We use the explicit Gaussian coupling derived in~\cite{Bunne23}.
At regularization $t>0$, let $\rho=N(m,\Sigma)$ with $\Sigma\succ0$,
write $y=x-m$, and put
\[
 S_t=(\Sigma^2+t^2I/16)^{1/2},\qquad
 C_t=S_t-tI/4,\qquad R_t=(\Sigma+S_t)/2.
\]
\begin{proposition}[Gaussian smoothing scales]\label{main:gaussian}
For $(X,Y)\sim\pi_t$, $C_t$ is the off-diagonal block
of the joint covariance,
\[
 \operatorname{Cov}\!\begin{pmatrix}X\\Y\end{pmatrix}
 =\begin{pmatrix}\Sigma&C_t\\C_t&\Sigma\end{pmatrix}.
\]
The midpoint,
potential and matched KDE densities are centered at $m$, with
\begin{equation}\label{main:gaussian-variances}
 \operatorname{Cov}(r_t)=R_t,\qquad
 \operatorname{Cov}(\bar q_t)=R_t+tI/8,\qquad
 \operatorname{Cov}(k_t)=\Sigma+tI/4.
\end{equation}
\end{proposition}
\begin{proof}
All matrices commute and $0\prec C_t\prec\Sigma$. The Gaussian joint
of mean $(m,m)$ with this block covariance has the required marginals. Its off-diagonal precision block is
\[
 -C_t(\Sigma^2-C_t^2)^{-1}=-2I/t,
 \qquad \Sigma^2-C_t^2=(t/2)C_t.
\]
Its log density therefore has cross term $2(X-m)^\top(Y-m)/t$,
as does $p_t(X-Y)$. The remaining terms separate between the endpoints,
giving the Gibbs form and hence the self-EOT optimizer.
The midpoint sampler adds independent covariance $tI/8$, so
\[
 \operatorname{Cov}(r_t)=(\Sigma+C_t)/2+tI/8=R_t.
\]
For a Gaussian law, smoothing the square root, then squaring and
normalizing, gives $N(m,R+sI/4)$ from $N(m,R)$: the normalized square root has covariance $2R$, and
$P_s=e^{s\Delta/4}$ adds $sI/2$. Squaring and normalizing gives
$(2R+sI/2)/2=R+sI/4$.
The identity
$\sqrt{\bar q_t}\propto P_{t/2}\sqrt{r_t}$ from
\eqref{comparison:eq:root}, at $s=t/2$, gives the covariance of $\bar q_t$.
The matched KDE $P_{t/2}\rho$ adds covariance $tI/4$.
\end{proof}
For the scores $s_{E,t}$ and $s_{K,t}$ in \eqref{main:score-conditionals},
the identity
$(\Sigma+S_t)^2-t^2I/16=2\Sigma(\Sigma+S_t)$ gives
\[
 s_{E,t}=-(R_t+tI/8)^{-1}y
      =\sigma+\tfrac t4\Sigma^{-1}(\Sigma+S_t)^{-1}y,
 \qquad \sigma=-\Sigma^{-1}y.
\]
The correction contains only odd powers because $S_t$ depends on $t^2$.
Expanding it and $s_{K,t}=-(\Sigma+tI/4)^{-1}y$ gives
\[
 \begin{gathered}
 s_{E,t}=\sigma+\frac t8\Sigma^{-2}y
                  -\frac{t^3}{512}\Sigma^{-4}y+O(t^5|y|),\\
 2s_{E,t}-s_{E,2t}=\sigma+\frac{3t^3}{256}\Sigma^{-4}y+O(t^5|y|),\qquad
 2s_{K,t}-s_{K,2t}=\sigma+\frac{t^2}{8}\Sigma^{-3}y+O(t^3|y|).
 \end{gathered}
\]
These are the scores of the normalized quotients
$\bar q_t^2/\bar q_{2t}$ and $k_t^2/k_{2t}$, which are integrable for small
$t$. Also $R_t-\Sigma=t^2\Sigma^{-1}/64+O(t^4)$, showing the midpoint's
second-order covariance bias.

\subsubsection{Examples favoring KDE on an interval}\label{app:computation:s5}

To see when KDE has the smaller bias, we construct smooth densities
that agree locally with a cosine or an affine function. Outside that
region, we add exponential tails. This lets us calculate the leading local bias
explicitly while satisfying the full-space assumptions.

The compared densities and scores are
\[
 k_\varepsilon=P_{\varepsilon/2}\rho,\qquad
 \bar q_\varepsilon=\frac{(P_\varepsilon u_\varepsilon)^2}
                          {\norm{P_\varepsilon u_\varepsilon}_2^2},
 \qquad s_K=\nabla\log k_\varepsilon,\quad
 s_E=\nabla\log\bar q_\varepsilon.
\]

Let $F$ be smooth and positive on an open interval $U$. Choose a smooth
cutoff $\chi$ supported inside $U$ and equal to one on a smaller
interval $U_0$. With $Z_F$ chosen so that $\int\rho=1$, set
\begin{equation}\label{computation:eq:completion}
 \rho(x)=Z_F^{-1}\exp\{\chi(x)\log F(x)
                       -(1-\chi(x))\sqrt{1+x^2}\}.
\end{equation}
The product $\chi\log F$ extends smoothly by zero outside $U$.
For $F(x)=\cos x$ on $U\Subset(-\pi/2,\pi/2)$ or
$F(x)=\alpha+\beta x>0$ on $U$, every positive-order log-density derivative is
bounded and the tails are exponential. Thus the construction satisfies
all fixed regularity levels used in the uniform theory, as well as the
basic Euclidean assumptions. On $U_0$, $\rho=F/Z_F$ exactly.

For these two globally defined functions $F$, the heat identity is
$P_{\varepsilon/2}F=e^{\lambda\varepsilon/8}F$, where
$\lambda=-1$ for cosine and $\lambda=0$ for an affine function.
Choose an evaluation interval $E$ compactly contained in $U_0$.
Gaussian localization gives
\begin{equation}\label{computation:eq:local-eigenfunction}
 k_\varepsilon(x)=Z_F^{-1}e^{\lambda\varepsilon/8}F(x)
                      +O_{C^j(E)}(e^{-c/\varepsilon})
 \quad\text{for every fixed }j.
\end{equation}
Indeed $\rho-F/Z_F$ vanishes on $U_0$, and each differentiated Gaussian
tail integral outside that interval is exponentially small at distance
$\operatorname{dist}(E,U_0^c)>0$. Polynomial factors in $\varepsilon^{-1}$
can be absorbed by reducing $c$.

For cosine, the multiplicative heat factor cancels from the KDE score.
On $E$,
\[
 \sigma=-\tan x,\qquad s_K-\sigma=O(e^{-c/\varepsilon}),\qquad
 s_E-\sigma=-\tfrac\varepsilon8\tan x\sec^2x+o(\varepsilon).
\]
The self-EOT coefficient follows from
$a=-1/2-\tan^2x/4$ and $s_E-\sigma=\varepsilon a'/4+o(\varepsilon)$.
For an affine interior, $k_\varepsilon-\rho$ is exponentially small,
whereas the normalized self-EOT density has
\[
 \bar q_\varepsilon-\rho
 =\tfrac{\varepsilon\rho}{16}
       \left\{I(\rho)-\frac{\beta^2}{(\alpha+\beta x)^2}\right\}+o(\varepsilon).
\]
For $\beta\ne0$ this coefficient is not identically zero on an interval.
The term $I(\rho)$ records normalization over the whole input density,
even though we evaluate the bias on an interior interval.

The Gaussian benchmark supplies the complementary case.
For $\rho=N(0,\tau_0^2)$, Proposition~\ref{main:gaussian} gives covariance
$\tau_0^2+\varepsilon/8+O(\varepsilon^2)$ for $\bar q_\varepsilon$ and
$\tau_0^2+\varepsilon/4$ for $k_\varepsilon$. Since
\[
 H^2(N(0,\tau_0^2),N(0,\tau_0^2+\delta))
                    =\delta^2/(8\tau_0^4)+o(\delta^2),
\]
the ratio of their squared Hellinger errors tends to $1/4$.
The score formulas in the same proposition give the same ratio for
squared $L^2(\rho)$ score bias.
The cosine and affine examples concern an interior evaluation region.
They do not claim a whole-space statistical risk ordering.
\par\Needspace{4\baselineskip}\section{Gaussian mixtures and positive density corrections}\label{app:comparison}

We now compare the potential density $\bar q_\varepsilon$ and the midpoint density
$r_\varepsilon$. Both are Gaussian mixtures for finite data, but they
use different pair weights and noise levels. Identifying those mixtures
will explain why the midpoint has smaller leading bias and how an extra
heat step recovers the potential density. We then use several bandwidths
to cancel bias while preserving positivity.

Retain the Gaussian kernel $p_t$ from \eqref{main:heat}.

\subsection{Finite-data Gaussian mixtures}\label{comparison:sec:finite-mixtures}

Squaring a Gaussian mixture changes its effective smoothing scale.
We identify its components to make the comparison with KDE precise.
For the observations $x_i$, probability weights $w_i$ and balancing factors
$\alpha_i$ in \eqref{main:finite}, the construction in
Section~\ref{main:density-section} gives the squared Gaussian mixture
\begin{equation}\label{main:weighted-kde}
 \bar q_{n,\varepsilon}(x)
  =\frac{g(x)^2}{\int g^2},\qquad
 g(x)=\sum_i\widetilde w_i p_\varepsilon(x-x_i),\qquad
 \widetilde w_i=\frac{w_i\alpha_i}{\sum_jw_j\alpha_j}.
\end{equation}
\begin{lemma}[Effective bandwidth of the squared KDE]\label{main:effective-bandwidth}
Let $g=\sum_i\widetilde w_i p_\varepsilon(\cdot-x_i)$, with
$\widetilde w_i\ge0$ and $\sum_i\widetilde w_i=1$. Then
\[
 \frac{g(x)^2}{\int g^2}
   =\sum_{i,j}\beta_{ij}\,
         p_{\varepsilon/2}\!\left(x-\frac{x_i+x_j}{2}\right),\qquad
 \beta_{ij}=
 \frac{\widetilde w_i\widetilde w_j
                  e^{-|x_i-x_j|^2/(2\varepsilon)}}
      {\sum_{k,l}\widetilde w_k\widetilde w_l
                  e^{-|x_k-x_l|^2/(2\varepsilon)}}.
\]
In particular, $\beta_{ij}\ge0$, $\sum_{ij}\beta_{ij}=1$, and every
component has covariance $\varepsilon I_d/4$.
\end{lemma}
\begin{proof}
Put $m_{ij}=(x_i+x_j)/2$. The squared-distance identity
$|z-x_i|^2+|z-x_j|^2=2|z-m_{ij}|^2+|x_i-x_j|^2/2$
gives, including the Gaussian constants,
\begin{equation}\label{main:intro-square}
 p_t(z-x_i)p_t(z-x_j)
                  =p_{2t}(x_i-x_j)p_{t/2}(z-m_{ij}).
\end{equation}
At $t=\varepsilon$, multiply by $\widetilde w_i\widetilde w_j$ and sum.
Each midpoint Gaussian integrates to one, so
\[
 \int g^2=\sum_{ij}\widetilde w_i\widetilde w_jp_{2\varepsilon}(x_i-x_j).
\]
In $g^2/\int g^2$, the common constant in
$p_{2\varepsilon}(x_i-x_j)=(2\pi\varepsilon)^{-d/2}
 e^{-|x_i-x_j|^2/(2\varepsilon)}$ cancels, giving the stated pair weights.
\end{proof}

\subsection{Sampling from the self-EOT coupling}\label{app:comparison:s2}

The pair weights $\beta_{ij}$ above differ from the EOT coupling weights.
For the sampler in \eqref{main:sampler}, write $\pi=\pi_\varepsilon$.
Draw a pair from this coupling and add independent Gaussian noise to
its midpoint,
\begin{equation}\label{comparison:eq:sampler}
 Z=(X+Y)/2+\sqrt{\varepsilon/8}\,G,
 \quad (X,Y)\sim\pi,\quad G\sim N(0,I_d)\ \text{independent}.
\end{equation}
For finite data its density is
$r_{n,\varepsilon}=\sum_{ij}\pi_{ij}p_{\varepsilon/4}(\cdot-m_{ij})$,
where $m_{ij}=(x_i+x_j)/2$. The pair weights are already available
from the EOT solve.

Write $\mu$ for the common endpoint law. It is either the empirical law
$\sum_iw_i\delta_{x_i}$ or a population law $\rho\dd x$ satisfying
the \hyperref[main:regularity-base]{base assumption}.
Both couplings can be written in the same Gaussian form
\[
 \pi(\dd x,\dd y)=p_\varepsilon(x-y)\nu(\dd x)\nu(\dd y),\qquad
 \nu=
 \begin{cases}
  u_\varepsilon\dd x,&\mu=\rho\dd x,\\
  (\pi\varepsilon)^{d/4}\sum_iw_i\alpha_i\delta_{x_i},
                       &\mu=\sum_iw_i\delta_{x_i}.
 \end{cases}
\]
Here $\nu$ incorporates the balancing factors and is not itself required
to be a probability law. With $s=\varepsilon/2$, Gaussian convolution
of this measure gives $w(z)=(P_s\nu)(z)=\int p_s(z-x)\nu(\dd x)$.
The Gaussian product identity will identify $w$ as the square root of
the midpoint density.

\begin{lemma}[The midpoint density]\label{comparison:lem:midpoint-density}
The sampler \eqref{comparison:eq:sampler} has probability density
$r=w^2$.
\end{lemma}
\begin{proof}
The sampler's joint law of $(X,Y,Z)$ is
$p_\varepsilon(x-y)p_{\varepsilon/4}(z-(x+y)/2)
\nu(\dd x)\nu(\dd y)\dd z$.
Apply \eqref{main:intro-square} with $t=s=\varepsilon/2$ to write it as
\[
 p_s(z-x)p_s(z-y)\nu(\dd x)\nu(\dd y)\dd z.
\]
Integrating the two endpoint variables gives
\[
 r(z)=\iint p_s(z-x)p_s(z-y)\nu(\dd x)\nu(\dd y)
     =\left[\int p_s(z-x)\nu(\dd x)\right]^2=w(z)^2.
\]
It integrates to one because it is the marginal density of the sampler.
\end{proof}

\subsubsection{Why the first-order midpoint bias vanishes}\label{app:midpoint-proof}
For a population density $\rho=h^2$, Lemma~\ref{comparison:lem:midpoint-density}
gives $\sqrt{r_\varepsilon}=P_{\varepsilon/2}u_\varepsilon$.
Compare this with the marginal equation
$u_\varepsilon P_\varepsilon u_\varepsilon=\rho$.
The scaling factor appears twice in the marginal and only once
in $\sqrt{r_\varepsilon}$. The smoothing time is also halved.
These two changes preserve the cancellation in~\eqref{main:trial-calculation}.

\begin{proof}[Proof of Proposition~\ref{main:midpoint}]
Replace $u_\varepsilon$ by the trial scaling
$\widetilde u=he^{\varepsilon v}$ from Section~\ref{main:population-expansion},
where $v\in C_c^\infty$. Since $P_t=e^{t\Delta/4}$, smoothing $h$
for time $\varepsilon/2$ adds $\varepsilon\Delta h/8$ to first order.
The change in the scaling contributes $\varepsilon hv$. Thus
\[
 P_{\varepsilon/2}\widetilde u-h
 =\varepsilon\left(\frac{\Delta h}{8}+hv\right)+o_{L^2}(\varepsilon)
 =\frac{\varepsilon h}{2}
   \left(\frac{\Delta h}{4h}+2v\right)+o_{L^2}(\varepsilon).
\]
The expression in parentheses on the right is the coefficient of
$\varepsilon$ in the relative marginal error~\eqref{core:eq:trial-residual}.
Thus $v_*=-\Delta h/(8h)$ cancels both first-order terms.

Since $v_*$ need not be bounded, Lemma~\ref{core:lem:smoothed-factor}
approximates it in $L^2(\rho)$ by smooth compactly supported functions
and uses~\eqref{main:root-stability} to pass to the exact scaling.
It follows that
\[
 H(r_\varepsilon,\rho)=\|P_{\varepsilon/2}u_\varepsilon-h\|_2
 =o(\varepsilon),\qquad
 \|r_\varepsilon-\rho\|_1\le 2H(r_\varepsilon,\rho)=o(\varepsilon).
\]
\end{proof}

The potential density uses a further Gaussian smoothing step.
For either empirical or population inputs, the semigroup property gives
\[
 P_\varepsilon\nu=P_{\varepsilon/2}(P_{\varepsilon/2}\nu)
                 =P_{\varepsilon/2}\sqrt{r_\varepsilon}.
\]
It follows that the two densities are related by
\begin{equation}\label{comparison:eq:root}
 \mathcal R_t(p)=\frac{(P_t\sqrt p)^2}{\|P_t\sqrt p\|_2^2},
 \qquad \bar q_\varepsilon=\mathcal R_{\varepsilon/2}(r_\varepsilon).
\end{equation}
For a population input, we have already proved
$H(r_\varepsilon,\rho)=o(\varepsilon)$. We show that replacing
$r_\varepsilon$ by $\rho$ inside $\mathcal R_{\varepsilon/2}$ changes
the output by only $o(\varepsilon)$ as well. This will isolate the
bias of the extra heat step. Put $h=\sqrt\rho$ and
$F=P_{\varepsilon/2}\sqrt{r_\varepsilon}$,
$G=P_{\varepsilon/2}h$. The Hellinger distance after normalization is
$\|F/\|F\|_2-G/\|G\|_2\|_2$. Splitting it at $F/\|G\|_2$ gives
\[
 \begin{aligned}
 \left\|\frac F{\|F\|_2}-\frac G{\|G\|_2}\right\|_2
 \le\frac{|\|G\|_2-\|F\|_2|+\|F-G\|_2}{\|G\|_2}\le\frac{2\|F-G\|_2}{\|G\|_2}.
 \end{aligned}
\]
The second inequality is the reverse triangle inequality. Heat
contraction and the midpoint root estimate now give
\[
 \begin{aligned}
 H(\bar q_\varepsilon,\mathcal R_{\varepsilon/2}(\rho))
 &\le\frac{2\|P_{\varepsilon/2}(\sqrt{r_\varepsilon}-h)\|_2}
               {\|P_{\varepsilon/2}h\|_2}\le\frac{2H(r_\varepsilon,\rho)}{\|P_{\varepsilon/2}h\|_2}
 =o(\varepsilon).
 \end{aligned}
\]
The denominator tends to one. Since $\|p-q\|_1\le2H(p,q)$ for
probability densities, the density bias splits as
\[
 \bar q_\varepsilon-\rho
 =\underbrace{\bar q_\varepsilon-\mathcal R_{\varepsilon/2}(\rho)}_{o_{L^1}(\varepsilon)}
  +\bigl(\mathcal R_{\varepsilon/2}(\rho)-\rho\bigr).
\]
Only the second term contributes at first order. The heat expansion gives
\[
 P_{\varepsilon/2}h=h+\tfrac\varepsilon8\Delta h+o_{L^2}(\varepsilon),
 \qquad
 \|P_{\varepsilon/2}h\|_2^2
 =1+\tfrac\varepsilon4\langle h,\Delta h\rangle+o(\varepsilon).
\]
Squaring and normalizing therefore yields
\[
 \mathcal R_{\varepsilon/2}(\rho)-\rho
 =\tfrac\varepsilon4\bigl(h\Delta h-\rho\langle h,\Delta h\rangle\bigr)
  +o_{L^1}(\varepsilon).
\]
The midpoint has $r_\varepsilon-\rho=o_{L^1}(\varepsilon)$, whereas the
entire first-order bias of the potential density comes from smoothing the square root.
\subsection{Combining bandwidths}\label{uniform:sec:bandwidths}
The bias expansions suggest combining estimates at different bandwidths.
We choose weights that retain the constant term and cancel successive
powers of the bandwidth. This is classical Richardson extrapolation
\cite{RG}. The same rule will act on log densities here and on diffusion
generators in Appendix~\ref{app:computation}.
\begin{lemma}[Cancellation at several bandwidths]\label{uniform:lem:bandwidths}
For distinct positive $r_0,\ldots,r_{p-1}$ let
$\omega_j=\prod_{\ell\ne j}r_\ell/(r_\ell-r_j)$.
Then
\begin{equation}\label{computation:eq:richardson-moments}
 \sum_j\omega_j=1,\qquad
 \sum_j\omega_jr_j^k=0\quad(1\le k<p).
\end{equation}
If $A(t)=A_0+\sum_{k=1}^{p-1}t^kA_k+R_t$ in a normed space and
$\|R_t\|\le Ct^p$, then
$\|\sum_j\omega_jA(r_jt)-A_0\|\le
 Ct^p\sum_j|\omega_j|r_j^p$.
\end{lemma}
\begin{proof}
The Lagrange polynomial
$\ell_j(z)=\prod_{\ell\ne j}(z-r_\ell)/(r_j-r_\ell)$
has $\ell_j(0)=\omega_j$.
Interpolating $1,z,\ldots,z^{p-1}$ at zero gives
\eqref{computation:eq:richardson-moments}.
Substitute the finite expansion of $A(r_jt)$ and use these identities.
The remaining sum is $\sum_j\omega_jR_{r_jt}$, giving the bound.
\end{proof}

The density construction below applies this rule to logarithms.
Section~\ref{app:high-order-laplacian} applies the same cancellation
to the transition differences $(T_t-I)/t$.
\subsection{Positive density and score corrections}\label{app:extensions}

We apply bandwidth cancellation to log densities, then exponentiate and
normalize. This preserves positivity. The first bound below shows how
the remaining log error controls the density error, and why normalization
does not alter the score correction.

\begin{lemma}[Normalized exponential corrections]\label{extensions:lem:normalization}
For a probability density $p$ and bounded measurable $F,G$, put
$p_F=pe^F/\int pe^F$. Then
\[
 \|\log(p_F/p)\|_\infty\le2\|F\|_\infty,\qquad
 \|p_F/p-1\|_\infty\le e^{2\|F\|_\infty}-1,\qquad
 \|\log(p_G/p_F)\|_\infty\le2\|G-F\|_\infty.
\]
Ratios are taken on the support of $p$. If $p>0$ is $C^1$ and
$F\in C_b^1$, then $\nabla\log p_F-\nabla\log p=\nabla F$.
\end{lemma}
\begin{proof}
Use $e^{-\|F\|_\infty}\le\int pe^F\le e^{\|F\|_\infty}$ for
the first two bounds. For the last, write
$p_G=p_F e^{G-F}/\int p_F e^{G-F}$ and apply the first bound.
Differentiating the log density gives the gradient identity.
\end{proof}

\subsubsection{Bias cancellation while preserving positivity}\label{extensions:sec:general-extrapolation}

After the bandwidth weights cancel the explicit bias terms, only a
small log remainder remains. Exponentiation turns this into the target
density times a small multiplicative correction. We now verify that
normalizing it gives the density and score guarantees stated in
Section~\ref{main:higher-order}.

\begin{proof}[Proof of Proposition~\ref{extensions:prop:general-extrapolation}]
Lemma~\ref{uniform:lem:bandwidths} gives $\sum_j\ell_j=1$ and
$\sum_j\ell_jc_j^r=0$ for $1\le r<p$.
Set $B_\varepsilon=\sum_j\ell_jR_{c_j\varepsilon}=O_{C_b^1}(\varepsilon^p)$.
Combining the log expansions gives
\[
 \begin{gathered}
 \sum_j\ell_j\log(q_{c_j\varepsilon}/\rho)
       -\sum_j\ell_j\gamma(c_j\varepsilon)\\
 =\sum_{r=1}^{p-1}\varepsilon^ra_r
                 \underbrace{\sum_j\ell_jc_j^r}_{=0}+B_\varepsilon
 =B_\varepsilon.
 \end{gathered}
\]
Since $\sum_j\ell_j=1$, exponentiating gives
\[
 \prod_j q_{c_j\varepsilon}^{\ell_j}
 =\exp\!\left(\sum_j\ell_j\gamma(c_j\varepsilon)\right)
                          \rho e^{B_\varepsilon}.
\]
This is positive and integrable because $\rho$ has mass one and
$B_\varepsilon$ is bounded.
The constant disappears on normalization, giving
\[
 \rho_\varepsilon^{[p]}=
       \frac{\rho e^{B_\varepsilon}}{\int\rho e^{B_\varepsilon}},
 \qquad
 \nabla\log\rho_\varepsilon^{[p]}-\nabla\log\rho
       =\nabla B_\varepsilon.
\]
Lemma~\ref{extensions:lem:normalization} gives
$\|\rho_\varepsilon^{[p]}/\rho-1\|_\infty
\le e^{2\|B_\varepsilon\|_\infty}-1=O(\varepsilon^p)$,
while the score error is $\|\nabla B_\varepsilon\|_\infty=O(\varepsilon^p)$. 
\end{proof}

Bias cancellation can amplify estimation error. Suppose positive fitted
functions satisfy
$\|\log(\widehat q_j/q_{c_j\varepsilon})\|_\infty\le\delta_j$, let
$E=\sum_j|\ell_j|\delta_j$. Then their normalized extrapolation satisfies
\[
 \|\log(\widehat\rho^{[p]}/\rho_\varepsilon^{[p]})\|_\infty\le2E.
\]
Apply Lemma~\ref{extensions:lem:normalization} to the bounded exponent
$B=\sum_j\ell_j\log(\widehat q_j/q_{c_j\varepsilon})$,
whose norm is at most $E$.

\subsubsection{Third-order accuracy from two bandwidths}\label{app:extensions:s4}
\label{extensions:sec:two-scale}

Recall $h=\sqrt\rho$ and $u_\varepsilon=he^{\phi_\varepsilon}$.
The quotient in Section~\ref{main:higher-order} cancels the linear
bias in the log density. Cubic accuracy also requires the quadratic coefficient
to vanish, with a $C^1$ remainder to control the score. The common
correction estimate supplies both under
\begin{equation}\label{extensions:eq:U6}
 \sigma=\nabla\log\rho\in C_{\rm ub}^6(\mathbb R^d),\qquad
                         \int|x|^2\rho\dd x<\infty,
 \qquad a=\Delta h/h.
\end{equation}
These assumptions include smooth heavy-tailed densities with bounded score.

Proposition~\ref{uniform:prop:potential-series} applies with $m=3$ and
$s=1$, since $b=\sigma/2\in C_{\rm ub}^6$ and
$a=\Div b+|b|^2\in C_{\rm ub}^5$.
Its potential remainder is $R_{\varepsilon,3}=O_{C_{\rm ub}^1}(\varepsilon^4)$.
Dividing by $\varepsilon$ and using $c_2=0$ gives
\begin{equation}\label{extensions:eq:odd-to-third}
 \phi_\varepsilon=-\varepsilon a/8+R_{\varepsilon,3}/\varepsilon
 =-\varepsilon a/8+O_{C_{\rm ub}^1}(\varepsilon^3).
\end{equation}

The marginal equation gives $P_\varepsilon u_\varepsilon=he^{-\phi_\varepsilon}$.
Thus the normalized potential density and its score are
\[
 \bar q_\varepsilon=\frac{\rho e^{-2\phi_\varepsilon}}
                         {\int\rho e^{-2\phi_\varepsilon}},\qquad
 s_{E,\varepsilon}=\nabla\log\bar q_\varepsilon.
\]

\begin{proof}[Proof of Corollary~\ref{main:positive-cubic}]
With scales $(1,2)$ and weights $(2,-1)$, \eqref{extensions:eq:odd-to-third}
gives the combined log-error exponent
\[
 -4\phi_\varepsilon+2\phi_{2\varepsilon}
 =\frac{\varepsilon a}{2}-\frac{\varepsilon a}{2}
                         +O_{C_{\rm ub}^1}(\varepsilon^3).
\]
The normalization step in the general proof, applied to this exponent,
gives the stated cubic relative-density and score errors.
\end{proof}

The midpoint cancels the leading bias without combining bandwidths. To identify
its first remaining term, we carry the half-time Gaussian calculation
one order further.

\begin{proposition}[Second-order midpoint bias]\label{extensions:prop:midpoint-second}
Under \eqref{extensions:eq:U6},
\begin{equation}\label{extensions:eq:midpoint-second}
 \frac{r_\varepsilon}{\rho}
 =1-\frac{\varepsilon^2}{64}\frac{\Div(\rho\nabla a)}{\rho}
                                          +O_\infty(\varepsilon^3).
\end{equation}
Consequently $H(r_\varepsilon,\rho)=O(\varepsilon^2)$ and
$r_\varepsilon=\rho-\varepsilon^2\Div(\rho\nabla a)/64
+O_{L^1}(\varepsilon^3)$.
\end{proposition}
\begin{proof}
For the midpoint, recall $r_\varepsilon=(P_{\varepsilon/2}u_\varepsilon)^2$.
To expand its square root relative to $h$, write
\[
 P_t^h g=\frac{P_t(hg)}{h},\qquad L_hg=\frac{\Delta(hg)}{h}.
\]
Then $\sqrt{r_\varepsilon}/h=P_{\varepsilon/2}^h(e^{\phi_\varepsilon})$.
Expanding the exponential in \eqref{extensions:eq:odd-to-third} gives
\[
 e^{\phi_\varepsilon}
 =1-\frac\varepsilon8a+\frac{\varepsilon^2}{128}a^2
                                      +O_\infty(\varepsilon^3).
\]
Here $b\in C_{\rm ub}^6$ and $a\in C_{\rm ub}^5$. At time
$\varepsilon/2$, the final bound of Lemma~\ref{uniform:lem:calculus}
with $s=0$, $r=2,1,0$ and $v=1,a,a^2$ gives
\[
 \begin{aligned}
 P_{\varepsilon/2}^h1
     &=1+\tfrac\varepsilon8a+\tfrac{\varepsilon^2}{128}L_ha
                                      +O_\infty(\varepsilon^3),\\
 P_{\varepsilon/2}^ha&=a+\tfrac\varepsilon8L_ha+O_\infty(\varepsilon^2),\\
 P_{\varepsilon/2}^h(a^2)&=a^2+O_\infty(\varepsilon).
 \end{aligned}
\]
By Lemma~\ref{uniform:lem:uniform-operators}, the remainder in
$e^{\phi_\varepsilon}$ is still $O_\infty(\varepsilon^3)$ after averaging.
When we combine the three expansions, the terms $\varepsilon a/8$ and
$-\varepsilon a/8$ cancel. The coefficient of $\varepsilon^2$ is
\[
 \frac{L_ha}{128}-\frac{L_ha}{64}+\frac{a^2}{128}
 =-\frac{\mathcal Da}{128},
 \qquad \mathcal D=\Delta+\sigma\cdot\nabla,
\]
since $L_ha=\mathcal Da+a^2$. Thus
\[
 \frac{P_{\varepsilon/2}u_\varepsilon}{h}
   =1-\frac{\varepsilon^2}{128}\mathcal Da+O_\infty(\varepsilon^3),
 \qquad
 r_\varepsilon=\rho-\frac{\varepsilon^2}{64}\rho\mathcal Da
                                      +\rho O_\infty(\varepsilon^3).
\]
Since $2b=\nabla\log\rho$, the product rule reads
$\rho\mathcal Da=\rho\Delta a+\nabla\rho\cdot\nabla a
=\Div(\rho\nabla a)$.
This proves the relative expansion \eqref{extensions:eq:midpoint-second}.
Since $\mathcal Da$ is bounded and $\rho$ has mass one,
\[
 H(r_\varepsilon,\rho)
 =\|\sqrt{r_\varepsilon/\rho}-1\|_{L^2(\rho)}
 \le\|r_\varepsilon/\rho-1\|_\infty=O(\varepsilon^2).
\]
Integrating the relative remainder against $\rho$ gives the $L^1$ bound.
\end{proof}

Multiplicative correction is classical in density estimation
\cite{JLN}. Two-scale cancellation has also been analyzed for the
Sinkhorn divergence \cite[Section 4]{CRLVP20}. Here the missing quadratic
coefficient in the self-EOT log scaling gives cubic density and score
error for a positive density. Applying the same two-scale construction to
the matched KDE generally leaves an $O(\varepsilon^2)$ error.
Theorem~\ref{uniform:thm:iterations} also permits replacing each exact
$\bar q$ in $\rho_\varepsilon^R$ by its normalized third symmetric
iterate without changing the $O(\varepsilon^3)$ order under
\eqref{extensions:eq:U6}. 

The exact Gaussian scores in Section~\ref{uniform:sec:gaussian}
make the cubic-versus-quadratic comparison explicit.
\subsection{Comparison with a fourth-order Gaussian kernel}\label{app:boundary}\label{app:boundary:s3}

Higher-order kernel and local-polynomial methods already remove leading
bias \cite{WS90,Loader,CJM}. For independent observations $X_1,\ldots,X_n$ from $\rho$ on the line,
we use the fourth-order Gaussian kernel of Wand and Schucany
\cite[Section 2]{WS90}. With $\varphi$ the standard Gaussian density
and bandwidth $\lambda=\sqrt\varepsilon/2$, the estimator is
\[
 L(u)=\tfrac12(3-u^2)\varphi(u),\qquad
 \widehat\rho_{\rm LP}(x)
       =\frac1{n\lambda}\sum_{i=1}^n L((x-X_i)/\lambda).
\]
For the population mean
$\rho_{{\rm LP},\varepsilon}=\E\widehat\rho_{\rm LP}$ and its score
$s_{{\rm LP},\varepsilon}=\nabla\log\rho_{{\rm LP},\varepsilon}$,
standard higher-order kernel expansions give
$\rho_{{\rm LP},\varepsilon}-\rho=O_E(\varepsilon^2)$ and
$s_{{\rm LP},\varepsilon}-\sigma=O_E(\varepsilon^2)$ on a compact
interior region $E$ where $\rho>0$, for a positive $C_{\rm ub}^5$ input.
The score is taken only where the population fit is positive.
This improves on the order-$\varepsilon$ bias of ordinary KDE and self-EOT. The
quotient in Corollary~\ref{main:positive-cubic} reduces the relative density bias
and the score bias to cubic order under stronger bounded-score assumptions
while preserving positivity. The signed polynomial estimator enters the numerical
density-ISE comparison only.
\par\Needspace{4\baselineskip}\section{Gaussian updates and potential expansions}\label{app:uniform}
At the population level, a fixed number of Gaussian convolutions
can approximate the balanced self-EOT density. We first state the error bounds, then explain why an
update removes a leading error term. The resulting coefficient expansion
also determines the potential and transport cost.

Write $t$ for the bandwidth $\varepsilon$ in \eqref{uniform:eq:iteration}.
With $P_t$ as in \eqref{main:heat}, the iteration and its target are
\[
 q_{t,0}=1,\qquad q_{t,j+1}=\sqrt{q_{t,j}}\,P_t(\rho/\sqrt{q_{t,j}}),
 \qquad q_t=(P_tu_t)^2,\qquad u_tP_tu_t=\rho.
\]
For $j\ge1$, normalize $q_{t,j}$ and $q_t$ to densities
$\bar q_{t,j}=q_{t,j}/\int q_{t,j}$ and $\bar q_t=q_t/\int q_t$.
Theorem~\ref{main:fixed-updates} gives
$H(\bar q_{t,m},\bar q_t)=O(t^m)$ if $\rho=e^{-V}$ has finite second
moment, $V\in C^{2m}$ and bounded derivatives of orders $2,\ldots,2m$.
The score $\sigma=\nabla\log\rho$ itself may be unbounded.
For the uniform estimates, we retain $h$, $b$ and $a$ and abbreviate
the function space by $X_s$,
\[
 h=\sqrt\rho,\qquad b=\nabla\log h,\qquad a=\Delta h/h,
 \qquad X_s=C_{\rm ub}^s.
\]
Functions in $X_s$ have bounded, uniformly continuous derivatives through order $s$.

\subsection{Uniform accuracy of finite updates}\label{development:updates:rates}
A small Hellinger error can hide a large relative error in a region
of low probability. To compare walks starting at any point in space,
we need a bound that holds there too. We therefore control the ratio
$q_{t,m}/q_t$ before normalization, uniformly in $x$ and together with
its derivatives through order $s$.

\begin{theorem}[Uniform error bounds after \(m\) updates]\label{uniform:thm:iterations}
Fix integers $m\ge1$ and $s\ge0$, and put $r=s+2m-2$.
Assume $b=\nabla\log h$ and $a=\Delta h/h$ belong to $X_r$, and that
$\rho=h^2$ has finite second moment.
For the exact unnormalized density $q_t$ and the iterates above,
\begin{equation}\label{uniform:eq:iteration-rate}
 \norm{\log(q_{t,m}/q_t)}_{X_s}
  +\norm{q_{t,m}/q_t-1}_{X_s}
                                            \le C_{m,s}t^m.
\end{equation}
Consequently, defining
$f_{t,m}=-(t/2)\log((\pi t)^{d/2}q_{t,m})$,
\[
 \norm{f_{t,m}-f_t}_{X_s}
                            \le C_{m,s}t^{m+1}.
\]
For $s\ge1$ the score error is $O(t^m)$ in $X_{s-1}$.
The constants may depend on the fixed iteration count $m$.
\end{theorem}

The full proof of these bounds and the integral-norm bounds in
Theorem~\ref{main:fixed-updates} is in Section~\ref{app:fixed-update-proof}.
It combines the update's marginal error with the same marginal stability
principle used in the main text.

\subsection{How a symmetric update reduces the error}\label{updates:sec:mechanism}
We first explain the gain in noise order by looking at the self-EOT density estimator.
For $\widetilde u_j=\rho/\sqrt{q_{\varepsilon,j}}$, the marginal ratio is
\begin{equation}\label{main:iterate-marginal}
 \eta_j=\frac{\widetilde u_jP_\varepsilon\widetilde u_j}{\rho}
       =\frac{q_{\varepsilon,j+1}}{q_{\varepsilon,j}}.
\end{equation}
The gain comes from averaging a local difference of the current error.
Put $e_j=\tfrac12\log(q_{\varepsilon,j}/q_\varepsilon)$.
Then $\widetilde u_j=u_\varepsilon e^{-e_j}$ and
$\sqrt{q_{\varepsilon,j}}=\sqrt{q_\varepsilon}e^{e_j}$. By the definition of
$T_\varepsilon$ and $P_\varepsilon u_\varepsilon=\sqrt{q_\varepsilon}$,
\[
 P_\varepsilon\widetilde u_j
 =P_\varepsilon(u_\varepsilon e^{-e_j})
 =(P_\varepsilon u_\varepsilon)
       \frac{P_\varepsilon(u_\varepsilon e^{-e_j})}{P_\varepsilon u_\varepsilon}
 =\sqrt{q_\varepsilon}\,T_\varepsilon(e^{-e_j}).
\]
Substituting these two factors into the update gives
\begin{equation}\label{main:iterate-error}
 \begin{gathered}
 \frac{q_{\varepsilon,j+1}}{q_\varepsilon}
     =e^{e_j}T_\varepsilon(e^{-e_j}),\\
 e_{j+1}(x)
 =\tfrac12\log\!\left[e^{e_j(x)}T_\varepsilon(e^{-e_j})(x)\right]
 =\tfrac12\log\E\!\left[
             e^{e_j(x)-e_j(Y)}\,\middle|\,X=x\right],
 \qquad (X,Y)\sim\pi_\varepsilon.
 \end{gathered}
\end{equation}
The linear term is $(e_j-T_\varepsilon e_j)/2$. Write $D=Y-X$. Conditional on $X=x$, we have
\[
 (T_\varepsilon-I)e_j(x)
 =\E[e_j(x+D)-e_j(x)\mid X=x].
\]
Taylor's formula first gives the difference before averaging:
\[
 e_j(x+D)-e_j(x)
 =\nabla e_j(x)\cdot D
  +\int_0^1(1-s)D^\top D^2e_j(x+sD)D\dd s.
\]
Taking its conditional expectation therefore yields
\[
 \begin{aligned}
 (T_\varepsilon-I)e_j(x)
 &=\nabla e_j(x)\cdot\E[D\mid X=x]\\
 &\quad+\E\!\left[\int_0^1(1-s)
       D^\top D^2e_j(x+sD)D\dd s\,\middle|\,X=x\right].
 \end{aligned}
\]
With $\delta_{ik}=\mathbf 1_{\{i=k\}}$, the conditional moments satisfy
\[
 \E[D\mid X]=\tfrac\varepsilon4\sigma(X)+o_{L^2(\rho)}(\varepsilon),
 \qquad
 \E[D_iD_k\mid X]=\tfrac\varepsilon2\delta_{ik}
                       +o_{L^2(\rho)}(\varepsilon),
\]
as proved in \eqref{core:eq:conditional-moments} and
Corollary~\ref{core:lem:conditional-moments}.
Thus averaging the difference gains a noise power while using two
spatial derivatives of the error. Expanding the exponential in \eqref{main:iterate-error} also produces
$[e_j(x)-e_j(Y)]^2$, estimated using displacement moments.
Sections~\ref{app:weighted-updates}--\ref{app:fixed-update-proof}
control the remainders in the required norms and transfer \eqref{main:iterate-marginal} to density
and potential errors. The
Hellinger estimate uses \eqref{main:root-stability}; the potential estimate
uses Lemma~\ref{core:lem:heat-energy}, which controls the negative
log marginal ratio when a uniform floor is unavailable.

Returning to $t=\varepsilon$, we express the scaling relative to $h$.
With the weighted average from Proposition~\ref{extensions:prop:midpoint-second},
the quantities we need are
\[
 v_j=\rho/\sqrt{q_{t,j}}=he^{z_j},\qquad
 z_j=\tfrac12\log(\rho/q_{t,j}),\qquad
 \phi_t=\log(u_t/h),\qquad P_t^hg=h^{-1}P_t(hg).
\]
With this notation the density error above is the same quantity
$e_j=\phi_t-z_j$. Taking logarithms of the iteration gives
\begin{equation}\label{uniform:eq:logfactor-update}
 z_1=-\tfrac12\log(P_t\rho/\rho),\qquad
 z_{j+1}=U_t(z_j),\qquad
 U_t(z)=\tfrac12\{z-\log P_t^h(e^z)\}.
\end{equation}

\begin{lemma}[Exact update error]\label{updates:ex:cancellation}
If $e_j=\phi_t-z_j$ is bounded, then
\begin{equation}\label{updates:eq:error-cancellation}
 e_{j+1}=\tfrac12\int_0^1\left[e_j-
      \frac{P_t(u_te^{-re_j}e_j)}{P_t(u_te^{-re_j})}\right]\dd r.
\end{equation}
\end{lemma}
\begin{proof}
The marginal equation gives $P_t^h(e^{\phi_t})=e^{-\phi_t}$, hence
$U_t(\phi_t)=\phi_t$. Subtracting the two updates yields
\[
 e_{j+1}=\tfrac12\left[e_j+\log\frac{P_t(u_te^{-e_j})}{P_tu_t}\right].
\]
For $0\le r\le1$, boundedness of $e_j$ permits differentiation under
the Gaussian integral:
\[
 \frac{\dd}{\dd r}\log P_t(u_te^{-re_j})
 =-\frac{P_t(u_te^{-re_j}e_j)}{P_t(u_te^{-re_j})}.
\]
Integrating from $r=0$ to $1$ proves the identity.
\end{proof}
The fraction is the conditional average of $e_j$ under a tilted
Gaussian law. Section~\ref{app:weighted-updates} controls the finite
updates and their remainders when the score and error can be unbounded.

\subsection{Computing the potential and cost expansions}\label{development:updates:coefficients}
The update coefficients also approximate the exact log factor $\phi_t$.
They are selected to cancel successive coefficients
of its marginal error. Equation~\eqref{uniform:eq:coefficient-recursion}
gives their finite recursion, whose first term is $c_1=-a/8$.
The coefficients describe the approximation and its cost. They need not
be evaluated to perform the Gaussian updates. The regularized self-EOT
value is $\mathcal C_t=2\E_\rho f_t$, so integrating
the potential coefficients also gives its expansion.

\begin{proposition}[Potential and cost expansions at arbitrary finite order]
\label{uniform:prop:potential-series}\label{uniform:prop:quartic-potential}
Fix $m\ge2$. Suppose either the assumptions of
Theorem~\ref{main:fixed-updates} hold at this $m$, or
$\sigma=\nabla\log\rho\in X_{2m-1}$ and $\rho$ has finite second moment.
Let $c_n$ be the coefficients in
\eqref{uniform:eq:coefficient-recursion}. All even-indexed coefficients vanish. The potential satisfies
\begin{equation}\label{uniform:eq:potential-series}
 f_t=-\frac{dt}{4}\log(\pi t)
      -\frac{t}{2}\log\rho
      +\sum_{n=1}^{m-1}t^{n+1}c_n+R_{t,m}.
\end{equation}
In the integral case,
$\|R_{t,m}\|_{L^2(\rho)}=O(t^{m+1})$.
For the bounded-score inputs,
$\|R_{t,m}\|_\infty=O(t^{m+1})$.
More generally, for any integer $s\ge0$, if
$a,b\in X_{s+2m-2}$ and $\rho$ has finite second moment, then
\begin{equation}\label{uniform:eq:differentiated-series-remainder}
 \|R_{t,m}\|_{X_s}=O(t^{m+1}).
\end{equation}
The corresponding cost expansion is
\begin{equation}\label{uniform:eq:cost-series}
 \mathcal C_t=-\frac{dt}{2}\log(\pi t)
       -t\int\rho\log\rho
       +2\sum_{n=1}^{m-1}t^{n+1}\E_\rho c_n
       +O(t^{m+1}).
\end{equation}
\end{proposition}

The complete transfer from marginal error to these expansions is proved
in Section~\ref{app:fixed-update-proof}. Since $c_{2k}=0$, the correction terms in the potential and cost
contain only even powers $t^2,t^4,\ldots$. The first nontrivial higher correction is explicit.

\begin{example}[The quadratic and quartic corrections]\label{uniform:ex:quartic-potential}
Under Proposition~\ref{uniform:prop:potential-series} at $m=4$,
write $\mathcal D=\Delta+\sigma\cdot\nabla$. The first coefficients are
\[
 c_1=-a/8,\qquad c_2=0,\qquad
 c_3=\frac{\mathcal D^2a-|\nabla a|^2}{1536}.
\]
Consequently
\begin{equation}\label{uniform:eq:quartic-potential}
 f_t=-\frac{dt}{4}\log(\pi t)
       -\frac{t}{2}\log\rho-\frac{t^2a}{8}
       +\frac{t^4}{1536}
            (\mathcal D^2a-|\nabla a|^2)+O(t^5),
\end{equation}
in the respective norms above. Since
$\rho\mathcal Dg=\Div(\rho\nabla g)$, cutoff integration gives
$\E_\rho\mathcal D^2a=0$. Therefore
$2\E_\rho c_3=-\E_\rho|\nabla a|^2/768$, and the cost expansion is
\begin{equation}\label{uniform:eq:quartic-cost}
 \mathcal C_t=-\frac{dt}{2}\log(\pi t)
   -t\int\rho\log\rho+\frac{t^2}{16}I(\rho)
   -\frac{t^4}{768}\E_\rho|\nabla a|^2+O(t^5).
\end{equation}
This scalar consequence agrees with the entropic-cost expansion framework
\cite{CT}.
\end{example}

The coefficient calculation is given in Section~\ref{tech:coefficient-readouts}.
\par\Needspace{4\baselineskip}\section{Diffusion and the effects of incomplete balancing}\label{app:computation}

Normalizing a Gaussian kernel gives a random walk, but different
normalizations can preserve different probability laws. We first
identify these laws and bound the effect of incomplete balancing.
We then compare the limiting diffusions and improve their generator
approximations by combining bandwidths.

\subsection{Stationary weights after row normalization}\label{app:computation:s1}

Row normalization makes a transition matrix, but does not force its
stationary weights to equal the data weights. Symmetry lets us identify
those stationary weights exactly.

First consider finite Euclidean data $x_1,\ldots,x_n$, with positive
probability weights $w_i$. Let $K_{ij}=e^{-|x_i-x_j|^2/\varepsilon}$.
The arguments also allow a positive constant multiple of this kernel.
Let $\alpha$ be the exact scaling in \eqref{main:finite}, and denote
its joint by $\pi^*$.
For any positive trial scaling $a$, define
\begin{equation}\label{computation:eq:trial}
 H_{ij}=a_iK_{ij}a_j,\qquad d_i=(Hw)_i,\qquad Z=\sum_iw_id_i,
 \qquad \pi^a_{ij}=w_iw_jH_{ij}/Z.
\end{equation}
The residual $d-1$ is the trial's marginal error before normalization.
The row-normalized transition matrix is
\begin{equation}\label{computation:eq:row}
 D_a(i,j)=H_{ij}w_j/d_i.
\end{equation}
Its invariant probability weights are known exactly:
\begin{equation}\label{computation:eq:invariant}
 \boxed{\qquad\nu_i=w_id_i/Z.\qquad}
\end{equation}
Indeed $\nu_iD_a(i,j)=w_iw_jH_{ij}/Z=\nu_jD_a(j,i)$.
The chain is reversible under $\nu$, which need not equal the original
weights $w$. At the self-EOT solution $d=1$, so $\nu=w$ exactly.

The usual diffusion-map normalization appears after one scaling update.
For $(\mathsf K v)_i=\sum_jK_{ij}w_jv_j$, the damped symmetric iteration is
\begin{equation}\label{computation:eq:iteration}
 q_0=1,\qquad q_{j+1}=\sqrt{q_j}\,\mathsf K(q_j^{-1/2}).
\end{equation}
With scaling $a_j=q_j^{-1/2}$, the marginal ratio and invariant
weight at observation $i$ after $j$ updates are
\begin{equation}\label{computation:eq:iterate-residual}
 d_{j,i}=q_{j+1,i}/q_{j,i},\qquad
 \nu_{j,i}=\frac{w_i(q_{j+1,i}/q_{j,i})}
                   {\sum_kw_k(q_{j+1,k}/q_{j,k})}.
\end{equation}
Starting from $q_0=1$, we obtain $q_1=\mathsf K1$, the vector of
weighted degrees. The first scaling $a_1=q_1^{-1/2}$ thus divides
each kernel entry by the geometric mean of the two endpoint degrees,
\[
 H_{ik}=\frac{K_{ik}}{\sqrt{q_{1,i}q_{1,k}}}.
\]
Write $D_j=D_{a_j}$ for the walk after $j$ updates.
Row normalization in \eqref{computation:eq:row} thus gives the
diffusion-map walk $D_1$ after one update.
Each further symmetric update changes the ratio $q_{j+1}/q_j$ that
appears in the invariant weights.

\subsection{Controlling approximation error through the marginals}\label{app:computation:s2}

To decide when to stop balancing, we need an error bound computable from
the current scaling. Its marginal error needs only one kernel product.
We use that error to control the potential, stationary law and midpoint
density together.

Use $\norm{v}_w^2=\sum_iw_iv_i^2$ and put
$\delta=\log(\alpha/a)$, $e=\|d-1\|_w$ and $c=\min(1,\min_i d_i)>0$.
The weighted kernel $\mathsf K$ in \eqref{computation:eq:iteration}
is positive semidefinite in $L^2(w)$ since, with $(wv)_i=w_iv_i$,
$\langle v,\mathsf K v\rangle_w=(wv)^\top K(wv)\ge0$.
Thus $\alpha(\mathsf K\alpha)=1$ and $a(\mathsf K a)=d$ give the
two marginals with reference measure $w$ and target density $1$.
Lemma~\ref{main:residual} therefore gives
\begin{equation}\label{computation:eq:inverse}
 \|\delta\|_w\le e/c.
\end{equation}

\begin{proposition}[Error bounds for incomplete balancing]\label{computation:prop:certificate}
Let $f_a=\varepsilon\log a$ and $f_*=\varepsilon\log\alpha$.
For laws $P,Q$ with densities $p,q$ relative to a common measure
$\xi$, write $\SKL(P,Q)=\KL(P\Vert Q)+\KL(Q\Vert P)$ and
$\|P-Q\|_1=\int |p-q|\dd\xi$.
For a probability matrix $\gamma$, let
\[
 R_\gamma(x)=\sum_{ij}\gamma_{ij}
     p_{\varepsilon/4}(x-(x_i+x_j)/2).
\]
Then the same residual gives
\begin{align}
 \norm{f_a-f_*}_w&\le\varepsilon e/c,\label{computation:eq:potential-cert}\\
 \norm{\nu/w-1}_w
   &=\norm{d-Z}_w/Z\le e/Z,\label{computation:eq:stationary-cert}\\
 \SKL(R_{\pi^a},R_{\pi^*})&\le\frac{2e^2}{Zc},\qquad
 \norm{R_{\pi^a}-R_{\pi^*}}_1\le\sqrt{\frac2{Zc}}\,e.
 \label{computation:eq:midpoint-cert}
\end{align}
The trial need not have the target marginals. Independently
of the minimum ratio $c$, its midpoint also satisfies
\begin{equation}\label{computation:eq:midpoint-hellinger}
 H^2(R_{\pi^a},R_{\pi^*})
 \le\sum_iw_i\left(\sqrt{d_i/Z}-1\right)^2=H^2(\nu,w).
\end{equation}
\end{proposition}
\begin{proof}
The first bound follows from $f_a-f_*=-\varepsilon\delta$ and
\eqref{computation:eq:inverse}. For the second,
$\nu_i/w_i-1=(d_i-Z)/Z$ and $Z=\sum_iw_id_i$, so
\[
 \|\nu/w-1\|_w=\|d-Z\|_w/Z\le\|d-1\|_w/Z=e/Z.
\]

For the midpoint bound, use the joint argument of
Proposition~\ref{main:joint-stability}, replacing integrals by sums
with reference weights $w$,
kernel $K$, target density $1$, and factors $\alpha,a$, as above. The marginal ratio and mass are $d$ and $Z$, so
\eqref{main:joint-kl} gives the scale-invariant comparison
\[
 \SKL(\pi^*,\pi^a)
 \le\frac{2\operatorname{Var}_w(d)}{Z\min_i d_i}
 \le\frac{2e^2}{Zc}.
\]
The common Gaussian midpoint conditional contracts each KL direction
by the log-sum inequality. Pinsker's inequality in both directions
then gives the $L^1$ bound in \eqref{computation:eq:midpoint-cert}.

For \eqref{computation:eq:midpoint-hellinger}, observe that $\pi^a$
is exact self-EOT for its own marginal $\nu_i=w_id_i/Z$.
Indeed its scaling relative to $\nu$ is $\beta_i=\sqrt Z\,a_i/d_i$:
\[
 \beta_i\sum_jK_{ij}\nu_j\beta_j=1,\qquad
 \nu_i\nu_j\beta_iK_{ij}\beta_j=\pi^a_{ij}.
\]
Write $r_{\lambda,\varepsilon}$ for the density of the sampler
\eqref{main:sampler} with input law $\lambda$, identifying a weight
vector with the law it assigns to the observations.
By \eqref{main:factorization}, $R_{\pi^a}=r_{\nu,\varepsilon}$ and
$R_{\pi^*}=r_{w,\varepsilon}$. Proposition~\ref{computation:prop:sinkhorn-density},
applied to the input laws $w$ and $\nu$, gives
$H^2(R_{\pi^a},R_{\pi^*})\le H^2(\nu,w)$.
\end{proof}

All certificates use the trial scaling and one kernel product, with
$d=q_{j+1}/q_j$ for an iterate. The inverse estimate also holds for
integrals when $d\in L^2(\mu)$ and $\inf d>0$.

We can first normalize the trial joint to have mass one. Replacing
$a$ by $a/\sqrt Z$ leaves $D_a$, $\pi^a$ and its midpoint density
unchanged, but sets $Z=1$ and replaces $d$ by $d/Z$.
Then $e=\norm{\nu/w-1}_w$ is exactly the invariant-law error, and
the bounds simplify to $\varepsilon e/c$ and $2e^2/c$.
In particular, correct stationarity characterizes the exact self-EOT
transition within this symmetric Gaussian scaling family: $e=0$ forces
$a=\alpha$ after mass normalization by \eqref{computation:eq:inverse}.

For empirical weights $w$ representing $\mu_n$, the exact midpoint
is $R_{\pi^*}=r_{\mu_n,\varepsilon}$. Let $\mu=\rho\dd x$ be the
population law and $\mathcal S_\varepsilon$ the Sinkhorn divergence
defined in Section~\ref{app:statistical-bridge}. Then
\[
 H(R_{\pi^a},\rho)\le
 \underbrace{H(\nu,w)}_{\text{computed marginal error}}
 +\underbrace{\sqrt{2\mathcal S_\varepsilon(\mu_n,\mu)/\varepsilon}}
                  _{\text{sampling comparison}}
 +\underbrace{H(r_{\mu,\varepsilon},\rho)}_{\text{population Hellinger error}}.
\]
Use \eqref{computation:eq:midpoint-hellinger},
Proposition~\ref{computation:prop:sinkhorn-density} and the triangle
inequality.
It concerns the midpoint of the normalized trial joint. The raw density
iterate $q_j$ is a different density estimate.

\subsection{Limiting diffusions of normalized kernels}\label{app:computation:s3}

An invariant law is preserved by each transition. To identify
the limiting diffusion, we also need the mean and covariance of
a small step. We compare these quantities for the different
kernel normalizations below.

For the population iterates $q_j=q_{\varepsilon,j}$ in
\eqref{uniform:eq:iteration}, the analogue of the discrete walk $D_j$ is
\[
 D_jf=\frac{P_\varepsilon(\rho q_j^{-1/2}f)}
                   {P_\varepsilon(\rho q_j^{-1/2})}.
\]
The exact invariant density is
$\rho_j\propto\rho q_{j+1}/q_j$.

A different walk repeatedly denoises a Gaussian observation using the
KDE posterior. Its averaging operator is the Nadaraya--Watson formula,
\[
 Q_\varepsilon f=
 \frac{P_{\varepsilon/2}(\rho f)}{P_{\varepsilon/2}\rho}.
\]
Its invariant density is proportional to
$\rho P_{\varepsilon/2}\rho$, which tends to $\rho^2/\int\rho^2$ when
$\rho\in L^2$.
The invariant-law formula is \eqref{computation:eq:invariant} with trial scaling one
and kernel time $\varepsilon/2$, with sums replaced by integrals.

For the population comparisons, recall $\sigma=\nabla\log\rho$,
$b=\sigma/2$, $a=\Delta\sqrt\rho/\sqrt\rho$ and
$\mathcal L=(\Delta+\sigma\cdot\nabla)/4$.
The spaces $X_j=C_{\rm ub}^j$ are as in Appendix~\ref{app:uniform}.
\begin{proposition}[Diffusion limits]\label{main:diffusion-limit}
Assume $a,b\in X_1$ and finite second moment. The invariant densities in
the table are exact. For each fixed $g\in X_2$, the last column gives
the uniform limit of $(Dg-g)/\varepsilon$ for the indicated transition $D$.
\begin{center}
\begin{tabular}{@{}lll@{}}\toprule
Transition & Exact invariant density, up to normalization
 & Limit of $(D-I)/\varepsilon$\\\midrule
KDE posterior $Q_\varepsilon$ & $\rho P_{\varepsilon/2}\rho$
 & $(\Delta+2\sigma\cdot\nabla)/8$\\
Diffusion map $D_1$ & $\rho q_2/q_1$
 & $\mathcal L$\\
Self-EOT $T_\varepsilon$ & $\rho$
 & $\mathcal L$\\\bottomrule
\end{tabular}
\end{center}
\end{proposition}
The KDE posterior and self-EOT have the same drift $\sigma/4$,
but the coefficient of $\Delta$ is $1/8$ for the KDE posterior and
$1/4$ for self-EOT. With half as much diffusion, the limiting KDE walk
concentrates more heavily in regions of high density. Its invariant
density is proportional to $\rho^2$. One symmetric update already gives
the same limiting generator as self-EOT. Exact balancing preserves
$\rho$ at every bandwidth.

The generator calculations are proved in Section~\ref{app:diffusion-limit-proof}.

Proposition~\ref{computation:prop:dm-bias} identifies the finite-bandwidth
change in both the invariant density and the drift of $D_1$.

For the positive graph Laplacian the sign is
\begin{equation}\label{computation:eq:sign}
 \frac{I-T_\varepsilon}{\varepsilon}\longrightarrow
 -\mathcal L,\qquad
 \mathcal L=\tfrac14(\Delta+\sigma\cdot\nabla),\qquad
 \langle f,-\mathcal Lf\rangle_\rho
                 =\tfrac14\int|\nabla f|^2\rho\dd x.
\end{equation}
The sign is also visible in the exact Markov energy identity
\[
 \langle f,(I-T_\varepsilon)f\rangle_\rho
      =\tfrac12\E_{\pi_\varepsilon}(f(X)-f(Y))^2\ge0.
\]

\subsection{Approximating the balanced walk}\label{main:approximate-walks}

A finite number of updates only approximates the balanced walk. We also need
to control both its stationary law and what one step does to a test
function. The same log-factor error will control both.

For the walk $D_m$ above, put $H_m=\rho/\sqrt{q_m}$, with
$q_m=q_{\varepsilon,m}$. It samples $Y$ conditionally on $X=x$ from
\[
 p_m(y\mid x)=\frac{p_\varepsilon(x-y)H_m(y)}{P_\varepsilon H_m(x)},
 \qquad D_mg(x)=\E[g(Y)\mid X=x].
\]
Replacing $H_m$ by $u_\varepsilon$ recovers $T_\varepsilon$. We bound
their difference at the same bandwidth.

\begin{proposition}[Accuracy of an incompletely balanced walk]\label{main:walk-accuracy}
Fix $m\ge1$. Assume $b=\nabla\log h,\ a=\Delta h/h\in X_{2m-1}$
and finite second moment. Then $D_m$ preserves the probability density
\[
 \rho_m=\frac{\rho q_{m+1}/q_m}{\int\rho q_{m+1}/q_m},\qquad
 \|\rho_m/\rho-1\|_\infty=O(\varepsilon^m).
\]
For every Lipschitz function $g$ with Lipschitz constant $\Lip(g)$,
\begin{equation}\label{main:operator-error}
 \|D_mg-T_\varepsilon g\|_\infty
       \le C_m\varepsilon^{m+1}\operatorname{Lip}(g).
\end{equation}
\end{proposition}
Multiplying $H_m$ by a constant leaves $D_m$ unchanged. What matters is
the change in its log-factor error over a Gaussian step. The test function
varies by $O(\sqrt\varepsilon)$, and the log-factor error varies by
$O(\varepsilon^m\sqrt\varepsilon)$. The covariance calculation below
makes this extra power precise.
Preparing $D_m$ takes $m+1$ Gaussian convolutions and each application to
$g$ takes one more.

\begin{proof}[Proof of Proposition~\ref{main:walk-accuracy}]
The update gives
\[
 P_\varepsilon H_m=q_{m+1}/\sqrt{q_m},\qquad
 H_mP_\varepsilon H_m=\rho q_{m+1}/q_m.
\]
This is the marginal of the symmetric measure
$H_m(x)p_\varepsilon(x-y)H_m(y)$, so normalization gives the invariant density.
Let $q_\varepsilon=(P_\varepsilon u_\varepsilon)^2$ and
$v_j=\log(q_j/q_\varepsilon)$. Then
\[
 H_j=\frac{\rho}{\sqrt{q_j}}
     =u_\varepsilon\sqrt{q_\varepsilon/q_j}
     =u_\varepsilon e^{-v_j/2}.
\]
Theorem~\ref{uniform:thm:iterations} with $s=1$ gives
$\|v_m\|_{X_1}=O(\varepsilon^m)$ under the stated assumptions.
For a positive weight $H$, let $K_{t,H}$ denote the conditional law
with density $p_t(x-y)H(y)/P_tH(x)$ at starting point $x$.
Interpolate between the weights of $T_\varepsilon$ and $D_m$ by
$H^{(r)}=u_\varepsilon e^{-rv_m/2}$, $0\le r\le1$. Then
\[
 \nabla\log H^{(r)}
       =b+\nabla\phi_\varepsilon-\tfrac r2\nabla v_m.
\]
Theorem~\ref{uniform:thm:generator} gives
$\phi_\varepsilon=O_{X_1}(\varepsilon)$, so these gradients are uniformly
bounded. Applying \eqref{computation:eq:tilt} to the same test function
$g$ as in \eqref{main:operator-error} gives
\[
 D_mg-T_\varepsilon g
 =-\tfrac12\int_0^1\operatorname{Cov}_{K_{\varepsilon,H^{(r)}}}(g,v_m)\dd r.
\]
By Lemma~\ref{core:lem:uniform-gaussian}, its integrand is bounded by
$C\varepsilon\Lip(g)\Lip(v_m)$. Since
$\Lip(v_m)\le\|v_m\|_{X_1}=O(\varepsilon^m)$, integration yields
\begin{equation}\label{computation:eq:transition-rate}
 \norm{D_mg-T_\varepsilon g}_\infty
       \le C_m\varepsilon^{m+1}\Lip(g).
\end{equation}
For the invariant-law bound, set $e_m=v_m/2$ in
\eqref{main:iterate-error}. Since
$|e_m(x)-e_m(Y)|\le2\|e_m\|_\infty$, that identity gives
$\|v_{m+1}\|_\infty\le\|v_m\|_\infty=O(\varepsilon^m)$. Hence
$\log(q_{m+1}/q_m)=v_{m+1}-v_m=O_\infty(\varepsilon^m)$.
Exponentiation and normalization give the invariant-law bound.
\end{proof}

\begin{proposition}[Leading bias in diffusion maps]\label{computation:prop:dm-bias}
Assume $a,b\in X_1$ and finite second moment. Put
\begin{equation}\label{computation:eq:gamma}
 \gamma=a/4+|b|^2/2
        =\tfrac18\Div\sigma+\tfrac3{16}|\sigma|^2,\qquad
 \E_\rho\gamma=I(\rho)/16.
\end{equation}
The same coefficient governs the invariant-law and transition errors:
\begin{equation}\label{computation:eq:dm-bias}
 \rho_1/\rho=1-\varepsilon(\gamma-\E_\rho\gamma)
                         +o_{X_1}(\varepsilon).
\end{equation}
For every fixed $f\in X_1$,
\begin{equation}\label{computation:eq:dm-transition-bias}
 D_1f-T_\varepsilon f
 =\tfrac\varepsilon4\nabla\log(\rho_1/\rho)\cdot\nabla f
                            +o_\infty(\varepsilon^2)
 =-\tfrac{\varepsilon^2}{4}\nabla\gamma\cdot\nabla f
                            +o_\infty(\varepsilon^2).
\end{equation}
\end{proposition}
The coefficient $\gamma$ describes both the stationary-law error and
the induced drift. Its proof, using the same Gaussian covariance
response, is in Section~\ref{tech:diffusion-map-bias}.

\subsection{Repeated steps approximate Langevin diffusion}\label{development:sec:langevin}
At one bandwidth, the balanced walk approximates the Langevin semigroup
$S_t=e^{t\mathcal L}$, where $\mathcal L=(\Delta+\sigma\cdot\nabla)/4$.
Its first two transition coefficients agree with those of $S_t$.
This gives a second-order approximation over any fixed time interval,
already after two scaling updates.

\begin{proposition}[Fixed-time Langevin accuracy]\label{development:prop:langevin}
Assume
\begin{equation}\label{computation:eq:strong}
 b\in X_6,\qquad \int|x|^2\rho\dd x<\infty,\qquad f\in X_6.
\end{equation}
For $R_\varepsilon=T_\varepsilon$ or $R_\varepsilon=D_2$ and fixed $t_0$,
\[
 \sup_{N\varepsilon\le t_0}
 \|R_\varepsilon^Nf-S_{N\varepsilon}f\|_\infty
 \le C_{t_0}\varepsilon^2\|f\|_{X_6}.
\]
\end{proposition}
\begin{proof}
Lemma~\ref{computation:lem:operator-series} at $p=2$ gives
\begin{equation}\label{computation:eq:strang}
 T_\varepsilon f
 =f+\varepsilon\mathcal Lf+\tfrac{\varepsilon^2}{2}\mathcal L^2f
                                    +O_\infty(\varepsilon^3).
\end{equation}
Let $\mathsf T(t)=I+t\mathcal L+t^2B_2+\cdots$ denote the formal
expansion of $T_t$, with $B_2$ its quadratic coefficient.
By \eqref{uniform:eq:formal-symmetry}, the quadratic term in
$\mathsf T(-t)\mathsf T(t)$ vanishes. Thus
\[
 2B_2-\mathcal L^2=0,\qquad B_2=\tfrac12\mathcal L^2.
\]
This is the same cancellation that occurs in symmetric splitting
\cite{Strang}.
Iterating Dynkin's identity gives the same terms for Langevin:
\[
 S_\varepsilon f
 =f+\varepsilon\mathcal Lf+\tfrac{\varepsilon^2}{2}\mathcal L^2f
   +\tfrac12\int_0^\varepsilon(\varepsilon-s)^2
                                  S_s\mathcal L^3f\dd s.
\]
Markov contraction bounds the remainder by
$\varepsilon^3\|\mathcal L^3f\|_\infty/6$.
For $D_2$, Proposition~\ref{main:walk-accuracy} adds an error of the same
order. Thus, for either $R_\varepsilon$,
\begin{equation}\label{computation:eq:local-second-order}
 \|(R_\varepsilon-S_\varepsilon)g\|_\infty
 \le C\varepsilon^3\|g\|_{X_6}.
\end{equation}
To repeat this bound, Lemma~\ref{tech:lem:langevin-regularity} supplies
$\sup_{s\le t_0}\|S_sf\|_{X_6}\le C_{t_0}\|f\|_{X_6}$.
The telescoping identity now gives
\[
 R_\varepsilon^Nf-S_{N\varepsilon}f
 =\sum_{j=0}^{N-1}R_\varepsilon^{N-1-j}
        (R_\varepsilon-S_\varepsilon)S_{j\varepsilon}f.
\]
Each term is at most $C_{t_0}\varepsilon^3\|f\|_{X_6}$ by Markov
contraction. Summing $N\le t_0/\varepsilon$ terms proves the claim.
\end{proof}
Wormell--Reich establish second-order Sinkhorn diffusion accuracy on a
hypertorus \cite[Theorem 3.5 and Remarks 7.1--7.2]{WR}.
The full-space expansion also gives the two-update realization above.
At a single bandwidth, further scaling updates refine $T_\varepsilon$.

\subsection{Higher-order Laplacian approximation}\label{app:high-order-laplacian}\label{main:laplacian-section}

To approximate $\mathcal L$ more accurately, combine the estimates
$(T_t-I)/t$ at several bandwidths. The cancellation rule in
Lemma~\ref{uniform:lem:bandwidths} removes their leading bias terms.
The transition expansion that justifies this operation is proved in
Lemma~\ref{computation:lem:operator-series}.
Smooth full-space densities such as
$\rho(x)\propto e^{-\sqrt{1+|x|^2}}$ satisfy the assumptions below
at every fixed order.

\begin{theorem}[Higher-order Laplacian approximation]\label{main:laplacian-extrapolation}
Fix $p\ge2$, assume $b=\nabla\log\sqrt\rho\in X_{2p+1}$ and finite
second moment, and choose distinct fixed $r_0,\ldots,r_{p-1}>0$. Put
\[
 \omega_j=\prod_{\ell\ne j}\frac{r_\ell}{r_\ell-r_j},\qquad
 \mathcal A_\varepsilon^{[p]}
     =\sum_j\omega_j\frac{T_{r_j\varepsilon}-I}{r_j\varepsilon}.
\]
Then, for $g\in X_{2p+2}$,
\[
 \|\mathcal A_\varepsilon^{[p]}g-\mathcal Lg\|_\infty
       \le C_p\varepsilon^p\|g\|_{X_{2p+2}}.
\]
\end{theorem}

\begin{proposition}[Finite-update Laplacian approximation]\label{computation:prop:finite-laplacian}
Write $D_{p,t}$ for the walk $D_p$ in Section~\ref{main:approximate-walks}
at bandwidth $t$. Under the conditions of
Theorem~\ref{main:laplacian-extrapolation}, replacing each
$T_{r_j\varepsilon}$ by $D_{p,r_j\varepsilon}$ gives
\begin{equation}\label{main:eq:high-order-laplacian}
 \widetilde{\mathcal A}_\varepsilon^{[p]}
    =\sum_j\omega_j\frac{D_{p,r_j\varepsilon}-I}{r_j\varepsilon},
 \qquad
 \|\widetilde{\mathcal A}_\varepsilon^{[p]}g-\mathcal Lg\|_\infty
    \le C_p\varepsilon^p\|g\|_{X_{2p+2}}.
\end{equation}
\end{proposition}

\begin{proof}[Proof of Theorem~\ref{main:laplacian-extrapolation} and Proposition~\ref{computation:prop:finite-laplacian}]
Dividing \eqref{computation:eq:operator-series} by the bandwidth isolates
$\mathcal Lg$ as the constant term:
\[
 \frac{T_t-I}{t}g
  =\mathcal Lg+\sum_{k=1}^{p-1}t^kB_{k+1}g
                      +O_{X_0}(t^p)\|g\|_{X_{2p+2}}.
\]
Lemma~\ref{uniform:lem:bandwidths}, applied in $X_0$ to this
generator expansion, cancels $B_2g,\ldots,B_pg$ and leaves error at most
$C_p\varepsilon^p(\sum_j|\omega_j|r_j^p)\|g\|_{X_{2p+2}}$.
This proves the exact-walk conclusion.

For the finite-update version, $b\in X_{2p+1}$ implies
$a\in X_{2p}$, so Proposition~\ref{main:walk-accuracy} applies with
$m=p$. In particular
\[
 \left\|\frac{D_{p,t}-T_t}{t}g\right\|_\infty
       \le C_p t^p\Lip(g).
\]
Summing this bound at $t=r_j\varepsilon$ proves the other conclusion.
Each $D_{p,t}$ uses only the explicit Gaussian updates and row
normalization. The coefficient functions $c_n$ establish the error
expansion but need not be evaluated to form the extrapolated operator.
\end{proof}

\paragraph{Explicit extrapolation formulas}
For dyadic scales $r_j=2^{-j}$, the first two corrected generators are
\[
 \mathcal A_\varepsilon^{[2]}
   =2\frac{T_{\varepsilon/2}-I}{\varepsilon/2}
                    -\frac{T_\varepsilon-I}{\varepsilon},\qquad \mathcal A_\varepsilon^{[3]}
   =\tfrac83\frac{T_{\varepsilon/4}-I}{\varepsilon/4}
       -2\frac{T_{\varepsilon/2}-I}{\varepsilon/2}
       +\tfrac13\frac{T_\varepsilon-I}{\varepsilon}.
\]
They have errors $O(\varepsilon^2)$ and $O(\varepsilon^3)$ from $X_6$
and $X_8$, respectively, under $b\in X_5$ and $b\in X_7$.
The corresponding finite-update versions use two and three updates per
bandwidth. Preparing all $p$ walks separately uses $p(p+1)$ Gaussian
convolutions, and applying the combined operator uses $p$ more.

Each exact $T_t$ is self-adjoint on $L^2(\rho)$, satisfies $T_t1=1$ and
preserves $\rho$. Hence
\[
 (\mathcal A_\varepsilon^{[p]})^*=\mathcal A_\varepsilon^{[p]},
 \qquad \mathcal A_\varepsilon^{[p]}1=0,\qquad
 \int\mathcal A_\varepsilon^{[p]}g\,\rho\dd x=0.
\]
The finite-update version also annihilates constants. Its constituent
walks generally preserve different laws, so the same exact invariance
and self-adjointness conclusions do not follow for their combination.

Even the second-order exact combination need not be a Markov generator.
The extrapolation is
a higher-order differential-operator approximation, rather than a
higher-order positive sampling rule. 
\par\Needspace{4\baselineskip}\section{Statistical error}\label{app:statistics}\label{app:sampling-transfer}\label{main:statistics}

We first control how much the two self-EOT densities change when we
replace the input law by an empirical distribution. This gives a risk
bound and, in Section~\ref{app:bias}, a comparison between the bias
in Section~\ref{main:intro-population} and the usual statistical bias.

\subsection{Two bounds for a change in the input law}\label{app:statistical-bridge}

A bound in terms of the Hellinger distance between the input laws is
useful when these laws are close in that metric. For a continuous
population law $\mu$, however, the set of sample points has probability
one under $\mu_n$ and zero under $\mu$. Thus $H^2(\mu_n,\mu)=2$ for
every $n$. To obtain a bound that improves with sample size, we also
compare the smoothed densities through the Sinkhorn divergence between
the input laws.

The Sinkhorn divergence in Section~\ref{app:computation:s2} subtracts
the two self-transport contributions from the cost of coupling $\mu$
and $\nu$ \cite{FS}. For laws with finite second moments, let
$\Pi(\mu,\nu)$ denote their couplings. In the normalization of
\eqref{main:eot},
\[
 \begin{aligned}
 \mathcal T_\varepsilon(\mu,\nu)
 &=\inf_{\pi\in\Pi(\mu,\nu)}
   \left\{\int|x-y|^2\dd\pi+\varepsilon\KL(\pi\Vert\mu\otimes\nu)\right\},\\
 \mathcal S_\varepsilon(\mu,\nu)
 &=\mathcal T_\varepsilon(\mu,\nu)
  -\tfrac12\mathcal T_\varepsilon(\mu,\mu)
  -\tfrac12\mathcal T_\varepsilon(\nu,\nu).
 \end{aligned}
\]
Retain the kernel $K_\varepsilon(x,y)=e^{-|x-y|^2/\varepsilon}$.
For an input law $\lambda$, let $f_{\lambda,\varepsilon}$ be its symmetric
self-EOT potential. Define its scaling and smoothed factor by
\[
 a_\lambda=e^{f_{\lambda,\varepsilon}/\varepsilon},\qquad
 v_\lambda(z)=(\pi\varepsilon)^{d/4}
       \int p_{\varepsilon/2}(z-x)a_\lambda(x)\dd\lambda(x).
\]
Here $\|\cdot\|_2$ and $\langle\cdot,\cdot\rangle$ refer to Lebesgue $L^2(\dd x)$.
The same Gaussian factorization as in \eqref{main:factorization} gives
\begin{equation}\label{computation:eq:statistical-roots}
 \sqrt{r_{\lambda,\varepsilon}}=v_\lambda,\quad
 \|v_\lambda\|_2=1,\qquad
 \sqrt{\bar q_{\lambda,\varepsilon}}
   =\frac{P_{\varepsilon/2}v_\lambda}{\sqrt{m_{\lambda,\varepsilon}}},
 \quad m_{\lambda,\varepsilon}=\|P_{\varepsilon/2}v_\lambda\|_2^2.
\end{equation}
As in Section~\ref{app:computation:s2}, the first subscript specifies
the input law. The formulas for the midpoint and potential densities
apply to both a population law and a finite sample.

\begin{proposition}[Hellinger stability and the Sinkhorn divergence]
\label{computation:prop:sinkhorn-density}
For probability measures $\mu,\nu$ with finite second moments,
\begin{equation}\label{computation:eq:sinkhorn-density}
 \begin{gathered}
 H^2(r_{\nu,\varepsilon},r_{\mu,\varepsilon})
 \le\min\left\{H^2(\nu,\mu),\frac{2\mathcal S_\varepsilon(\mu,\nu)}{\varepsilon}\right\},\\
 H^2(\bar q_{\nu,\varepsilon},\bar q_{\mu,\varepsilon})
 \le\frac4{m_{\mu,\varepsilon}}
 \min\left\{H^2(\nu,\mu),\frac{2\mathcal S_\varepsilon(\mu,\nu)}{\varepsilon}\right\}.
 \end{gathered}
\end{equation}
\end{proposition}
The midpoint construction therefore contracts Hellinger distance between
input laws. The Sinkhorn comparison bounds the squared Hellinger distance
between the outputs of two noisy-midpoint samplers using the transport
costs of their input laws. It gives a concrete sampling interpretation
of the divergence and yields the rate below.
\begin{proof}
Each input law $\lambda$ has its own self-EOT scaling $a_\lambda$.
Smoothing that scaling as in \eqref{computation:eq:statistical-roots}
gives $v_\lambda=\sqrt{r_{\lambda,\varepsilon}}$, the square root of
its noisy-midpoint density. Since both roots have unit $L^2$ norm, their
inner product $A=\langle v_\mu,v_\nu\rangle$ determines the squared
Hellinger distance. We bound $1-A$ in two ways. First we apply
Lemma~\ref{core:lem:kernel-energy} to the two self-EOT couplings
written relative to a common measure. For the second bound we insert
the two self-EOT potentials into the dual problem between $\mu$ and
$\nu$. The two self-costs then cancel, leaving $\varepsilon(1-A)$
as a lower bound on the Sinkhorn divergence.

Suppress the fixed $\varepsilon$ in the subscripts.
Using $(\pi\varepsilon)^{d/2}p_\varepsilon=K_\varepsilon$,
the Gaussian semigroup gives the cross-input root overlap
\[
 A:=\langle v_\mu,v_\nu\rangle
 =\iint a_\mu(x)K_\varepsilon(x,y)a_\nu(y)\dd\mu(x)\dd\nu(y),
 \qquad H^2(r_\mu,r_\nu)=2-2A.
\]
For the direct input comparison, use $\tau=\mu+\nu$ as a common
reference measure. Each original self-EOT joint keeps its own marginal,
$\mu$ or $\nu$, when we write its endpoint factors relative to $\tau$:
\[
 u_\mu=(\pi\varepsilon)^{d/4}a_\mu\frac{\dd\mu}{\dd\tau},\qquad
 u_\nu=(\pi\varepsilon)^{d/4}a_\nu\frac{\dd\nu}{\dd\tau}.
\]
Multiplying the factor by the reference measure recovers
$u_\mu\dd\tau=(\pi\varepsilon)^{d/4}a_\mu\dd\mu$. Consequently
\[
 \begin{aligned}
 P_{\varepsilon/2}(u_\mu\tau)(z)
 &=\int p_{\varepsilon/2}(z-x)u_\mu(x)\dd\tau(x)\\
 &=(\pi\varepsilon)^{d/4}
       \int p_{\varepsilon/2}(z-x)a_\mu(x)\dd\mu(x)=v_\mu(z).
 \end{aligned}
\]
The marginal equation for $a_\mu$ is
$a_\mu(x)\int K_\varepsilon(x,y)a_\mu(y)\dd\mu(y)=1$.
Thus the marginal produced by $u_\mu$ relative to $\tau$ is
\[
 u_\mu(x)\int p_\varepsilon(x-y)u_\mu(y)\dd\tau(y)
 =\frac{\dd\mu}{\dd\tau}(x)\,
   a_\mu(x)\int K_\varepsilon(x,y)a_\mu(y)\dd\mu(y)
 =\frac{\dd\mu}{\dd\tau}(x).
\]
The same identities hold for $\nu$. We can now apply
Lemma~\ref{core:lem:kernel-energy} to these two factors and their
marginals, obtaining
\[
 H^2(r_\mu,r_\nu)=\|v_\mu-v_\nu\|_2^2
 \le\int\left(\sqrt{\frac{\dd\mu}{\dd\tau}}
                 -\sqrt{\frac{\dd\nu}{\dd\tau}}\right)^2\dd\tau
 =H^2(\mu,\nu).
\]
This allows vanishing factors, as needed for unequal supports.

To bound $\mathcal S_\varepsilon(\mu,\nu)$, we seek a lower bound for
$\mathcal T_\varepsilon(\mu,\nu)$ from which the two self-costs can be
subtracted. Entropic duality \cite[Theorem 4.7]{Nutz} gives, for any
$\varphi\in L^1(\mu)$ and $\psi\in L^1(\nu)$,
\[
 \begin{aligned}
 \mathcal T_\varepsilon(\mu,\nu)
 &\ge\int\varphi\dd\mu+\int\psi\dd\nu\\
 &\quad-\varepsilon\left(
 \iint e^{(\varphi(x)+\psi(y)-|x-y|^2)/\varepsilon}
       \dd\mu(x)\dd\nu(y)-1\right).
 \end{aligned}
\]
The self-potentials $f_\mu,f_\nu$ are integrable
\cite[Theorem 4.2]{Nutz}, and their self-costs satisfy
\[
 \mathcal T_\varepsilon(\mu,\mu)=2\int f_\mu\dd\mu,\qquad
 \mathcal T_\varepsilon(\nu,\nu)=2\int f_\nu\dd\nu.
\]
Choose $\varphi=f_\mu$ and $\psi=f_\nu$. Since
$a_\lambda=e^{f_\lambda/\varepsilon}$ and
$K_\varepsilon(x,y)=e^{-|x-y|^2/\varepsilon}$, the remaining integral is
\[
 \iint e^{(f_\mu(x)+f_\nu(y)-|x-y|^2)/\varepsilon}\dd\mu(x)\dd\nu(y)
 =\iint a_\mu(x)K_\varepsilon(x,y)a_\nu(y)\dd\mu(x)\dd\nu(y)=A.
\]
Writing the two half self-costs in terms of these potentials gives
\begin{equation}\label{statistics:eq:cross-reference}
 \begin{aligned}
 \mathcal S_\varepsilon(\mu,\nu)
 &=\mathcal T_\varepsilon(\mu,\nu)
   -\tfrac12\mathcal T_\varepsilon(\mu,\mu)
   -\tfrac12\mathcal T_\varepsilon(\nu,\nu)\\
 &\ge\left[\int f_\mu\dd\mu+\int f_\nu\dd\nu-\varepsilon(A-1)\right]
   -\int f_\mu\dd\mu-\int f_\nu\dd\nu\\
 &=\varepsilon(1-A)
 =\tfrac\varepsilon2\|v_\mu-v_\nu\|_2^2
 =\tfrac\varepsilon2H^2(r_\mu,r_\nu).
 \end{aligned}
\end{equation}

For the potential densities,
Lemma~\ref{core:lem:normalize-roots}, anchored at the $\mu$ root,
and heat contraction give
\[
 H^2(\bar q_\nu,\bar q_\mu)
 \le\frac4{m_{\mu,\varepsilon}}
        \|P_{\varepsilon/2}(v_\nu-v_\mu)\|_2^2
 \le\frac4{m_{\mu,\varepsilon}}H^2(r_\nu,r_\mu).
\]
\end{proof}

\subsection{Sampling rate}\label{app:sampling-proof}
The preceding Sinkhorn comparison reduces sampling error to an empirical EOT cost bound.

\begin{corollary}[A full-space sampling rate]
\label{main:sampling-rate}\label{computation:cor:sampling-rate}
Let $X_1,\ldots,X_n$ be i.i.d. with law $\mu=\rho\dd x$ satisfying
the \hyperref[main:regularity-base]{base assumption}.
Suppose additionally that, for some $\tau>0$,
\[
 \int e^{|x|^2/(2d\tau^2)}\dd\mu(x)\le2,
 \qquad \mu_n=\frac1n\sum_{i=1}^n\delta_{X_i},\qquad
 \kappa_d=\lceil5d/4\rceil+3.
\]
Let $\bar q_{n,\varepsilon}$ and $r_{n,\varepsilon}$ be the exactly balanced
empirical densities constructed from $\mu_n$ in
Sections~\ref{main:density-section} and~\ref{main:midpoint-section}.
For all sufficiently small $\varepsilon>0$,
\begin{equation}\label{computation:eq:sampling-rate}
 \E H^2(\bar q_{n,\varepsilon},\rho)
   +\E H^2(r_{n,\varepsilon},\rho)
 \le C\left(\varepsilon^2+
                    \frac{\varepsilon^{-\kappa_d}}{\sqrt n}\right).
\end{equation}
In particular, $\varepsilon_n=n^{-1/[2(\kappa_d+2)]}$ gives a bound
$Cn^{-1/(\kappa_d+2)}$ on this sum of squared Hellinger risks.
The constant depends on the input law and dimension, not on $n$ or $\varepsilon$.
\end{corollary}

\begin{proof}
Use the EOT cost bound of Mena--Niles-Weed.
Their cost is $|x-y|^2/2$, so our cost is twice theirs at regularization
$\varepsilon/2$. This changes only the constant.
Let $\mathcal G_\varepsilon$ be their common, possibly random, class of
rescaled potentials for $\mu$ and $\mu_n$, and put
\[
 E_{n,\varepsilon}
   =\sup_{g\in\mathcal G_\varepsilon}
          \left|\int g\dd(\mu_n-\mu)\right|.
\]
We apply \cite[Proposition 2, Corollaries 1 and 2, and proof of Theorem 2]{MNW}
to obtain
\[
 \begin{aligned}
 & |\mathcal T_\varepsilon(\mu,\mu_n)-\mathcal T_\varepsilon(\mu,\mu)|
       \le2E_{n,\varepsilon},\qquad |\mathcal T_\varepsilon(\mu_n,\mu_n)-\mathcal T_\varepsilon(\mu,\mu)|
       \le4E_{n,\varepsilon},\\
 & \E E_{n,\varepsilon}
       \le C_{d,\tau}\varepsilon^{1-\kappa_d}n^{-1/2},
 \qquad 0<\varepsilon\le1.
 \end{aligned}
\]
Both marginal changes use the same empirical error $E_{n,\varepsilon}$.
The cited expectation argument uses Cauchy--Schwarz, so independence
between those changes is unnecessary. By the definition of the Sinkhorn
divergence and the triangle inequality,
\[
 \E\mathcal S_\varepsilon(\mu,\mu_n)
 \le\E|\mathcal T_\varepsilon(\mu,\mu_n)-\mathcal T_\varepsilon(\mu,\mu)| +\tfrac12\E|\mathcal T_\varepsilon(\mu_n,\mu_n)
                         -\mathcal T_\varepsilon(\mu,\mu)| \le C_{d,\tau}\varepsilon^{1-\kappa_d}n^{-1/2}.
\]
Apply Proposition~\ref{computation:prop:sinkhorn-density} with $\nu=\mu_n$
and the population law as $\mu$. The denominator $m_{\mu,\varepsilon}$
in \eqref{computation:eq:sinkhorn-density} is deterministic and tends
to one by Proposition~\ref{main:density}, so it is at least $1/2$
for small $\varepsilon$. Proposition~\ref{main:hellinger} gives
$H(\bar q_{\mu,\varepsilon},\rho)=O(\varepsilon)$, while
Proposition~\ref{main:midpoint} gives
$H(r_{\mu,\varepsilon},\rho)=o(\varepsilon)$.
For $g=\bar q$ or $g=r$, the triangle inequality gives
\[
 \E H^2(g_{n,\varepsilon},\rho)\le
   2\E H^2(g_{n,\varepsilon},g_\varepsilon)+2H^2(g_\varepsilon,\rho).
\]
Summing yields \eqref{computation:eq:sampling-rate}. Balancing the
two terms in that bound gives the stated bandwidth.
\end{proof}

\Needspace{8\baselineskip}
\subsection{From population bias to statistical bias}\label{app:bias}

Let $\psi(\mu)$ denote a population quantity of interest. This may be the
density $\rho$, its score, or the limiting generator of the chosen
walk applied to a fixed test function (Proposition~\ref{main:diffusion-limit}).
Write $\psi_\varepsilon(\lambda)$ for the corresponding estimate
computed from an input law $\lambda$. For example, when the target is
$\rho$, this can be the matched KDE, the density obtained from the
self-EOT potential, or the midpoint density. Given the empirical law
$\mu_n$, the plug-in estimator is $\psi_\varepsilon(\mu_n)$.
Its statistical bias differs from the population bias by the mean
sampling error,
\[
 \E\psi_\varepsilon(\mu_n)-\psi(\mu)
 =\underbrace{\psi_\varepsilon(\mu)-\psi(\mu)}_{\text{population bias}}
  +\E\big[\psi_\varepsilon(\mu_n)-\psi_\varepsilon(\mu)\big].
\]
For KDE the second term vanishes because convolution is linear.
However, even the score of a KDE behaves differently. Its numerator and
denominator are sample averages, but the mean of their ratio need
not equal the ratio of their means.

The empirical midpoint density need not be unbiased for
$r_\varepsilon$ either. With one observation, both endpoints in
\eqref{main:sampler} equal $X_1$. Averaging over $X_1$ gives
\[
 \E r_{1,\varepsilon}=P_{\varepsilon/4}\rho
 =\rho+\tfrac{\varepsilon}{16}\Delta\rho+o_{L^1}(\varepsilon),
 \qquad r_\varepsilon=\rho+o_{L^1}(\varepsilon).
\]
The first expansion follows from the KDE expansion in
\eqref{main:intro-density-result} at half the noise level and the
second from Proposition~\ref{main:midpoint}, both under
the \hyperref[main:regularity-base]{base assumption}. For a Gaussian input, for
example, $\Delta\rho$ is nonzero. The population cancellation is
therefore lost at $n=1$.

\paragraph{First-order agreement}
Write $\lambda g:=\int g\dd\lambda$. At fixed $\varepsilon$, the two
biases agree to first order in $n^{-1/2}$ if the sampling error admits
the expansion
\begin{equation}\label{app:linear-form}
 \psi_\varepsilon(\mu_n)-\psi_\varepsilon(\mu)
 =(\mu_n-\mu)\ell_\varepsilon+R_{n,\varepsilon},
 \qquad \E\|R_{n,\varepsilon}\|=o(n^{-1/2}).
\end{equation}
Here $\ell_\varepsilon$ is square integrable under $\mu$.
The first term averages the centered contributions
$\ell_\varepsilon(X_i)-\E\ell_\varepsilon(X_i)$, so the two biases
differ by $\E R_{n,\varepsilon}=o(n^{-1/2})$. The bound in mean
in \eqref{app:linear-form} justifies taking expectations here.
A remainder bound in probability alone would not suffice.
Section~\ref{app:linearizations} proves \eqref{app:linear-form}
for the densities in $L^1$ and for the scores and generator estimates
at a fixed point. For self-EOT the proof requires a second moment of
the scaling, which we verify for Gaussian inputs.

\paragraph{Statistical bias at decreasing bandwidths}
As $\varepsilon$ decreases with $n$, the constants in the preceding
expansion can grow. To show that the midpoint still cancels the
order-$\varepsilon$ term, we bound the mean sampling error directly.
Under the assumptions of
Corollary~\ref{main:sampling-rate}, take
$(g_{n,\varepsilon},g_\varepsilon)$ to be either
$(\bar q_{n,\varepsilon},\bar q_\varepsilon)$ or
$(r_{n,\varepsilon},r_\varepsilon)$. The Sinkhorn comparison
\eqref{computation:eq:sinkhorn-density} and the cost bound in the proof
of the corollary give
$\E H^2(g_{n,\varepsilon},g_\varepsilon)\le C\varepsilon^{-\kappa_d}/\sqrt n$.
By Jensen's inequality and $\|p-q\|_1\le 2H(p,q)$,
\begin{equation}\label{app:mean-bias-gap}
 \|\E g_{n,\varepsilon}-g_\varepsilon\|_1
 \le 2\big(\E H^2(g_{n,\varepsilon},g_\varepsilon)\big)^{1/2}
 \le C(n\varepsilon^{2\kappa_d})^{-1/4}.
\end{equation}
In particular, if $\varepsilon\downarrow0$ and
$n\varepsilon^{2\kappa_d+4}\to\infty$, this bound is $o(\varepsilon)$.
Combining \eqref{main:intro-density-result} and Proposition~\ref{main:midpoint}
with \eqref{app:mean-bias-gap} yields
\[
 \E\bar q_{n,\varepsilon}-\rho
 =\tfrac{\varepsilon}{4}\rho(a-\E_\rho a)+o_{L^1}(\varepsilon),
 \qquad
 \E r_{n,\varepsilon}-\rho=o_{L^1}(\varepsilon),
 \qquad a=\Delta\sqrt\rho/\sqrt\rho.
\]
Thus the midpoint cancels the order-$\varepsilon$ term even after
averaging over samples. At the bandwidth used to balance the risk bound
in Corollary~\ref{main:sampling-rate}, \eqref{app:mean-bias-gap} gives
only $O(\varepsilon)$, so it cannot establish this cancellation there.

\subsection{Linearization at fixed bandwidth}\label{app:linearizations}

For the matched KDE the sampling error at $z$ is exactly
$(\mu_n-\mu)p_{\varepsilon/2}(z-\cdot)$. Each observation contributes
one Gaussian kernel. For self-EOT, adding an observation also changes
the weights of the other kernels. We first compute this adjustment for
the two densities, then use it to linearize the scores and diffusion
estimates.
Throughout this section $\varepsilon>0$ is fixed, and $X_1,\ldots,X_n$
are independent with common law $\mu$ of finite second moment.

\subsubsection{How balancing changes the contribution of one observation}

We first linearize the square root $v=v_\mu$ of
the midpoint density in \eqref{computation:eq:statistical-roots}.
To express the marginal constraint in terms of this root, factor the
Gaussian kernel as an inner product in $L^2(\dd z)$,
\[
 \Phi_x(z)=(\pi\varepsilon)^{d/4}p_{\varepsilon/2}(z-x),
 \qquad \langle\Phi_x,\Phi_y\rangle=K_\varepsilon(x,y).
\]
The inner product identity follows by Gaussian convolution and gives
$\|\Phi_x\|_2=1$. Thus $\langle\Phi_x,v_\lambda\rangle$ is the
integral of $K_\varepsilon(x,\cdot)a_\lambda$ against $\lambda$.
As in Section~\ref{main:density-section}, we extend the scaling off
the support of $\lambda$ by its marginal equation. Together with
\eqref{computation:eq:statistical-roots} this gives
\[
 a_\lambda(x)=\frac1{\langle\Phi_x,v_\lambda\rangle},
 \qquad v_\lambda=\int a_\lambda(x)\Phi_x\dd\lambda(x).
\]
Keeping the population weights fixed would give a change of
$(\mu_n-\mu)Z$ in the root, where $Z_x:=a_\mu(x)\Phi_x$.
Changing the root by $u$ in turn divides each weight by
$1+\langle Z_x,u\rangle$. To first order, rebalancing therefore
subtracts $Bu$ from the change in the average, where
\[
 Bu=\int Z_x\langle Z_x,u\rangle\dd\mu(x).
\]
Solving $u=(\mu_n-\mu)Z-Bu$ gives the linear term in the next result.

\begin{proposition}[Linearization of the balanced densities]\label{app:lin-root}
Suppose
\begin{equation}\label{app:scaling-moment}
 \int a_\mu(x)^2\dd\mu(x)<\infty.
\end{equation}
Then $B$ is bounded and positive semidefinite. With $v_n=v_{\mu_n}$,
\[
 v_n-v=L_n+R_n,\qquad
 L_n=(I+B)^{-1}(\mu_n-\mu)Z,\qquad
 \E\|R_n\|_2=o(n^{-1/2}).
\]
The midpoint and potential densities satisfy \eqref{app:linear-form}
in $L^1(\dd z)$. Their respective linear terms, with
$P=P_{\varepsilon/2}$, $w=Pv$ and $M=\|w\|_2^2$, are
\[
 2v L_n,\qquad
 \frac{2}{M}\big(w P L_n-\bar q_\varepsilon\langle w,P L_n\rangle\big).
\]
\end{proposition}

Since $\|Z_X\|_2=a_\mu(X)$, condition~\eqref{app:scaling-moment} is a second moment assumption on the contribution of one observation. It holds on compact supports because
$\langle\Phi_x,v\rangle$ is continuous and strictly positive.

For a nonsingular Gaussian input $\mu=N(m,\Sigma)$, we can evaluate
the moment exactly. The conditional density of $Y$ given $X=x$ under
the self-EOT coupling is
\[
 p(y\mid x)=a_\mu(x)K_\varepsilon(x,y)a_\mu(y)\rho(y).
\]
Since $K_\varepsilon(x,x)=1$, setting $y=x$ gives
$p(x\mid x)=a_\mu(x)^2\rho(x)$. Thus it suffices to integrate the
conditional density along the diagonal.

By Proposition~\ref{main:gaussian}, the conditional mean is
$m+C_\varepsilon\Sigma^{-1}(x-m)$ and the conditional covariance
does not depend on $x$. At $y=x$, the displacement from this mean is
$A(x-m)$, where $A=I-C_\varepsilon\Sigma^{-1}$. Hence
$p(x\mid x)=g(A(x-m))$ for the centered Gaussian density $g$ with
that covariance. Since $0\prec C_\varepsilon\prec\Sigma$, the change
of variables $z=A(x-m)$ gives
\[
 \int a_\mu^2\dd\mu
 =\int p(x\mid x)\dd x
 =\frac{1}{\det A}\int g(z)\dd z
 =\frac{1}{\det(I-C_\varepsilon\Sigma^{-1})}.
\]
This quantity diverges as $\varepsilon\downarrow0$, illustrating
why a fixed-bandwidth calculation alone does not settle the comparison
in Section~\ref{app:bias}.

\begin{proof}
The operator $B$ averages positive rank-one operators of norm
$\|Z_x\|_2^2$, so \eqref{app:scaling-moment} makes it bounded and
positive semidefinite. Put $u=v_n-v$, $s_x=\langle Z_x,u\rangle$ and
$\xi_n=(\mu_n-\mu)Z$. The empirical weights satisfy
$a_{\mu_n}(x)=a_\mu(x)/(1+s_x)$, with positive denominator.
Subtracting the two root equations gives the exact identity
\begin{equation}\label{app:lin-identity}
 u+\int Z_x\frac{s_x}{1+s_x}\dd\mu_n(x)=\xi_n.
\end{equation}
The key point is that the weight adjustment can only reduce the
size of the perturbation. Taking the inner product with $u$ gives
\[
 \|u\|_2^2+\int\frac{s_x^2}{1+s_x}\dd\mu_n(x)
 =\langle u,\xi_n\rangle.
\]
Consequently $\|u\|_2\le\|\xi_n\|_2$, the integral is at most
$\|\xi_n\|_2^2$, and
$\E\|\xi_n\|_2^2=n^{-1}\E\|Z_X-v\|_2^2$.

We next replace the integral in \eqref{app:lin-identity} by $Bu$.
First, all the denominators are close to one with high probability,
since
\[
 \max_{i\le n}|s_{X_i}|\le
 \|u\|_2\max_{i\le n}\|Z_{X_i}\|_2=o_{\mathbb P}(1),
\]
where the last step uses $\|u\|_2=O_{\mathbb P}(n^{-1/2})$ and the
union bound with $t^2\Pr(\|Z_X\|_2>t)\to0$.
Replacing $1/(1+s_x)$ by one therefore costs at most
\[
 \max_{i\le n}\left|\frac{s_{X_i}}{1+s_{X_i}}\right|
 \left(\int\|Z_x\|_2^2\dd\mu_n(x)\right)\|u\|_2
 =o_{\mathbb P}(n^{-1/2}).
\]
The remaining integral is $B_n u$, with $B_n$ defined as $B$ using
$\mu_n$ in place of $\mu$ and keeping $Z$ fixed. Its kernel is the
sample average of $Z_X(z)Z_X(z')$. Each such product has
$L^2(\dd z\,\dd z')$ norm $\|Z_X\|_2^2$, integrable by
\eqref{app:scaling-moment}. The law of large numbers in this space
gives convergence of the kernels in probability, hence also convergence
in operator norm by Cauchy--Schwarz. In particular,
$\|(B_n-B)u\|_2=o_{\mathbb P}(n^{-1/2})$.

We have proved $(I+B)u=\xi_n+o_{\mathbb P}(n^{-1/2})$.
Positivity of $B$ gives $\|(I+B)^{-1}\|\le1$, so
$\|u-L_n\|_2\le2\|\xi_n\|_2$. After multiplication by $\sqrt n$
the right side has uniformly bounded second moment. Hence
$\sqrt n\|u-L_n\|_2$ is uniformly integrable and its mean tends to zero.

Finally, $r_{n,\varepsilon}-r_\varepsilon=2vu+u^2$, with
$\E\|u^2\|_1=O(n^{-1})$. For the potential density, expand
$(w+Pu)^2/\|w+Pu\|_2^2$. The numerator and denominator have linear
terms $2wPu$ and $2\langle w,Pu\rangle$. Their quadratic remainders
are bounded by $\|u\|_2^2$ in $L^1$ and absolute value, respectively.
On $\|u\|_2\le\sqrt M/2$ the denominator is at least $M/4$, so the
quotient remainder is $O(\|u\|_2^2)$ in $L^1$. The same bound holds
outside this event since both densities have unit mass and the linear
term is bounded by a constant times $\|u\|_2$. Replacing $u$ by $L_n$
in both linear terms proves the claim.
\end{proof}

\subsubsection{Scores and diffusion estimates}

Both walks in Section~\ref{main:diffusion-section} estimate a conditional
mean. For the score, we need the mean displacement in each coordinate. Averaging
a test function instead gives one step of the walk.
Fix the starting point $x$ and write $A$ for either walk. Let $W(y)$ be its weight before
row normalization,
\[
 \begin{array}{c|c|c}
 A & W(y) & \text{empirical weight } W_n(y) \\
 \hline
 Q_\varepsilon & p_{\varepsilon/2}(x-y) & W(y) \\
 T_\varepsilon & K_\varepsilon(x,y)a_\mu(y) & W(y)/(1+s_y)
 \end{array}
\]
Here $s_y=\langle Z_y,v_n-v\rangle$ as in
\eqref{app:lin-identity}. Denote by $A_n$ the corresponding empirical
walk. For a test function $g$, put
\[
 D=\mu W,\quad D_n=\mu_n W_n,\quad
 c=Ag(x)=\frac{\mu(Wg)}D,\qquad h(y)=W(y)(g(y)-c).
\]
Then $A_ng(x)=\mu_n(W_n g)/D_n$. Centering $g$ at $c$ gives
$D_n(A_ng(x)-c)=\mu_n[W_n(g-c)]$. For the Gaussian walk this numerator
is already linear in the empirical law. For self-EOT we must also
account for the change in the weights.

\begin{proposition}[Linearization of conditional averages]\label{app:lin-walks}
Let $g$ be bounded or a coordinate function. For self-EOT assume
\eqref{app:scaling-moment} and that $W$ and $h$ are bounded.
Then
\[
 A_ng(x)-Ag(x)=
 \frac{(\mu_n-\mu)h-J_n}{D}+R_n(x),\qquad
 J_n=\begin{cases}
 0,& A=Q_\varepsilon,\\
 \langle\mu(hZ),L_n\rangle,& A=T_\varepsilon.
 \end{cases}
\]
For $Q_\varepsilon$ we have $\E|R_n(x)|=O(n^{-1})$. For $T_\varepsilon$,
$\E|R_n(x)|=o(n^{-1/2})$.
\end{proposition}

The extra boundedness assumption for self-EOT holds whenever
$\mu$ has a continuous positive density on $\mathbb R^d$.
Indeed, $a_\mu\ge1$ by Cauchy--Schwarz. For $y\ne x$, restrict the integral
$1/a_\mu(y)=\int K_\varepsilon(y,z)a_\mu(z)\dd\mu(z)$ to the ball of radius $1/2$
centered at $x+(y-x)/|y-x|$. Its mass is bounded below uniformly
in the direction, and on this ball
$|y-z|^2\le |y-x|^2-|y-x|+9/4$.
Thus $W(y)\le C_{x,\varepsilon}e^{-|y-x|/\varepsilon}$.

\begin{proof}
For $Q_\varepsilon$, $W$ and $h$ are bounded by Gaussian decay and
the centered numerator equals $(\mu_n-\mu)h$ exactly.
For $T_\varepsilon$ the reciprocal identity
$1/(1+s)=1-s+s^2/(1+s)$ gives, with $u=v_n-v$,
\[
 D_n(A_ng(x)-c)
 =(\mu_n-\mu)h-\langle\mu_n(hZ),u\rangle
    +\int h(y)\frac{s_y^2}{1+s_y}\dd\mu_n(y).
\]
With $\xi_n=(\mu_n-\mu)Z$, the last term has expected absolute value at most
$\|h\|_\infty\E\|\xi_n\|_2^2=O(n^{-1})$ by
\eqref{app:lin-identity} and its inner product with $u$.
Replacing $\mu_n(hZ)$ by $\mu(hZ)$ costs $O(n^{-1})$ in mean by
Cauchy--Schwarz, since both $(\mu_n-\mu)(hZ)$ and $u$ have second
moments bounded by $C/n$. Proposition~\ref{app:lin-root} then
allows us to replace $u$ by $L_n$ at cost $o(n^{-1/2})$ in mean.

In both cases $\E|D_n-D|^2=O(n^{-1})$, by the sample mean formula
for $Q_\varepsilon$ and by $D_n-D=\langle\Phi_x,u\rangle$ for
$T_\varepsilon$. Also $D_n$ exceeds a positive constant except on an
event of exponentially small probability. For the Gaussian walk apply
Hoeffding's inequality to $\mu_n W$. For self-EOT use
$a_{\mu_n}\ge1$ and apply it to $\mu_n K_\varepsilon(x,\cdot)$.
On the good event, replacing $1/D_n$ by $1/D$ in the linear term
costs $O(n^{-1})$ in mean by Cauchy--Schwarz, since the linear
numerator has second moment $O(n^{-1})$. On the exceptional event
use $|A_ng(x)|\le\max_i|g(X_i)|$. Its second moment is at most
$n\E|g(X)|^2$, so Cauchy--Schwarz makes this contribution exponentially
small as well.
\end{proof}

For example, let $s_{E,n,\varepsilon}$ denote the empirical self-EOT
score. Take $g(y)=y_j$ and $A=T_\varepsilon$ in
Proposition~\ref{app:lin-walks}. By \eqref{main:score-conditionals},
\[
 s_{E,n,\varepsilon,j}(x)-s_{E,\varepsilon,j}(x)
 =\frac{4}{\varepsilon D}\left[(\mu_n-\mu)h-
   \langle\mu(hZ),L_n\rangle\right]+\frac4\varepsilon R_n(x).
\]
Both terms in brackets have mean zero. The first is the change we
would see with the population weights held fixed. The second accounts
for estimating those weights. For the KDE score the same calculation
uses $A=Q_\varepsilon$ and only the first term remains in brackets.
For a bounded test function, dividing the sampling error by
$\varepsilon$ gives the linearization of the generator estimate
$(A_ng-g)/\varepsilon$. These statements are pointwise in $x$.
The constants can depend on $\varepsilon$, which is why we used a
separate bound in \eqref{app:mean-bias-gap} for decreasing bandwidths.
\par\Needspace{4\baselineskip}%
\makeatletter
\setlength{\@fptop}{0pt}
\setlength{\@fpsep}{12pt plus 2pt}
\makeatother
\section{Numerical comparisons}\label{app:numerics}

The experiments separate population bias, finite-sample estimation error
and numerical error in approximating the EOT solution. The first two
compare estimates with the input law. The last compares Gaussian updates
with full balancing at the same bandwidth.

\subsection{Population bias}\label{app:numerics:design}\label{app:numerics:orders}

We evaluate each estimator on the population law to isolate its bias.
Figure~\ref{emp:positive-orders} compares population Hellinger error on
a Gaussian input and the bounded-score input
$\rho(x)\propto e^{-\sqrt{1+x^2}}$.
Figure~\ref{emp:bias-comparisons} tests the cancellations in
Example~\ref{main:kde-bias-example}: smooth full-space densities agree
with $2+x$ or $\cos x$ on $[-0.8,0.8]$, and errors are evaluated on
$[-0.5,0.5]$. Section~\ref{app:computation:s5} constructs their
exponential-tail completions. KDE and self-EOT use matched component
covariance $\varepsilon/4$. The Gaussian polynomial comparator is the
fourth-order kernel in Section~\ref{app:boundary}.

We use zero-extended Gaussian quadrature truncated at ten standard
deviations, with coarse/fine meshes and enlarged integration windows.
Open markers and whiskers show mesh sensitivity above $5\%$.

\subsection{Estimation after bandwidth selection}\label{app:numerics:selection}\label{main:selected-risk}

Lower population bias need not mean lower finite-sample risk. We
therefore let each method choose its own bandwidth on validation data,
then evaluate its risk under the known input law.

We use $N(0,1)$ and the centered, variance-one mixture
$X=(Z+0.35)/\sqrt{1.57}$, where
$Z\sim0.75N(-1,0.55^2)+0.25N(1.6,0.55^2)$.
The two-dimensional laws are $N(0,I_2)$ and the mixture with weights
$(0.65,0.25,0.10)$, means $(-1.5,0),(1.2,0.1),(0.2,1.7)$ and common
covariance $0.25I_2$.

Each method fits the training observations and selects
$\varepsilon=2^j$, $j=-5,\ldots,2$, on an equally large independent
validation sample, without refitting. The quotient in
Corollary~\ref{main:positive-cubic} uses $(\varepsilon,2\varepsilon)$.
Let $\widehat\rho_\varepsilon$ be the fitted density and
$\widehat\sigma_\varepsilon=\nabla\log\widehat\rho_\varepsilon$ its score.
For validation points $V_j$, the criteria are
\begin{equation}\label{main:validation-criteria}
 C_{\rm den}=\int\widehat\rho_\varepsilon^2\dd x
       -\frac2{n_v}\sum_j\widehat\rho_\varepsilon(V_j),\qquad
 C_{\rm sc}=\frac1{n_v}\sum_j
       (|\widehat\sigma_\varepsilon(V_j)|^2
                     +2\Div\widehat\sigma_\varepsilon(V_j)).
\end{equation}
Conditional on training, their expectations are density integrated
squared error (ISE) and input-weighted squared score error, respectively,
up to constants independent of $\varepsilon$ \cite{Hyvarinen}.
The known input law enters only the final risk evaluation.

\begin{figure}[!htbp]
 \centering
 \includegraphics[width=.8\linewidth]{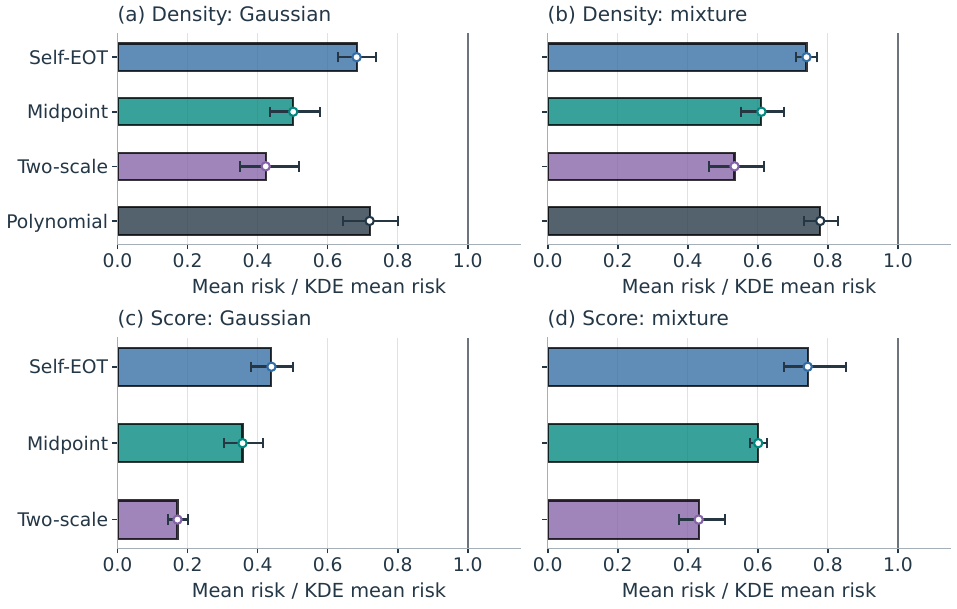}
 \caption{Estimation after independent held-out bandwidth selection.
Top: one-dimensional density ISE (64 datasets per law).
Bottom: two-dimensional input-weighted score risk (32 per law).
Methods share training observations and use equally large independent
validation samples, without refitting. Ratios compare mean risks with
separately tuned KDE. Whiskers are pointwise $95\%$ paired
percentile-bootstrap intervals. The signed polynomial benchmark enters
density ISE only. Unlike the population comparisons in
Figure~\ref{emp:positive-orders}, these risks include sampling error
and data-dependent bandwidth selection.}
 \label{emp:confirmation}
\end{figure}

Figure~\ref{emp:confirmation} compares each method's mean risk with
that of separately tuned KDE. A ratio of $0.5$ means that the method
has half the mean risk of KDE on the same datasets. For each
one-dimensional law we used 64 independent datasets with 2048 training
and 2048 validation points each. For each two-dimensional law we used
32 datasets with 1024 points in each sample. We computed paired
percentile-bootstrap intervals from 20,000 resamples of the datasets.

In one dimension the positive quotient's density ISE ratios are
$0.42\,[0.35,0.52]$ for the Gaussian and $0.53\,[0.46,0.62]$ for the mixture.
Its two-dimensional score ratios are $0.17\,[0.14,0.20]$ and
$0.43\,[0.38,0.51]$. The one-dimensional Gaussian score result is less
stable: $0.60\,[0.15,1.10]$ does not establish a clear ordering.
An earlier cohort at the same training size gave a ratio of $1.27$
for that score task.

One-dimensional risks use 4097-point quadrature checked against 8193
points. Two-dimensional importance integration uses two independently
scrambled 8192-point Sobol rules, refined to 32768 points per scramble.
Refinement changes the primary selected score risks by at most $0.23\%$
and leaves selection unchanged. All 1728 balanced factors meet the
log-marginal tolerance $2\times10^{-12}$.

\subsection{Diffusion}\label{app:numerics:diffusion}
We examine which law the walk preserves, how accurately it approximates
the diffusion operator, and how this affects the resulting embeddings.

\begin{figure}[!htbp]
 \centering
 \includegraphics[width=.8\linewidth]{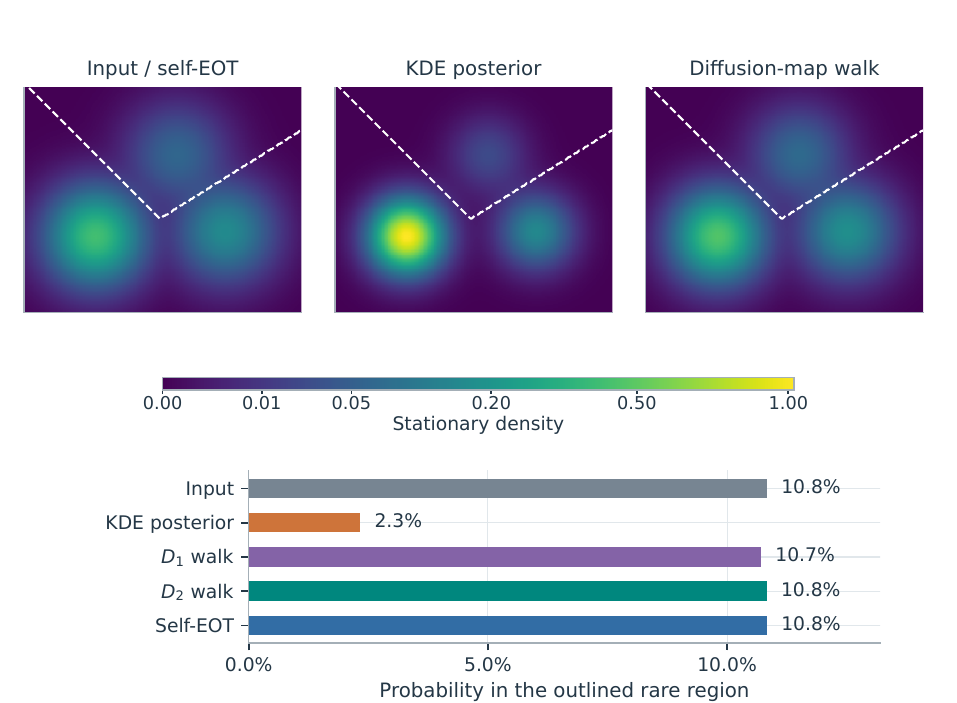}
 \caption{Stationary densities at $\varepsilon=0.12$. The dashed white
boundaries enclose the points closest to the mean of the rare component.
The maps share a power color scale ($\gamma=0.4$) with ticks in density
units. The bars give the probability that a stationary walk lies in
this region. For self-EOT this probability equals the input mass,
$0.1083$. For the KDE posterior it is $0.0233$.
Mesh refinement changes these probabilities by at most
$3.7\times10^{-4}$.}
 \label{app:numerics:rare-mass}
\end{figure}

\paragraph{Invariant laws}
Figure~\ref{app:numerics:rare-mass} compares the stationary laws on the
unequal two-dimensional mixture. The rare region consists of points
nearest to the lowest-weight component's mean. The KDE-posterior walk
from Section~\ref{app:computation:s3} suppresses its stationary mass,
whereas balancing preserves the input mass.

\begin{figure}[!htbp]
 \centering
 \includegraphics[width=.8\linewidth]{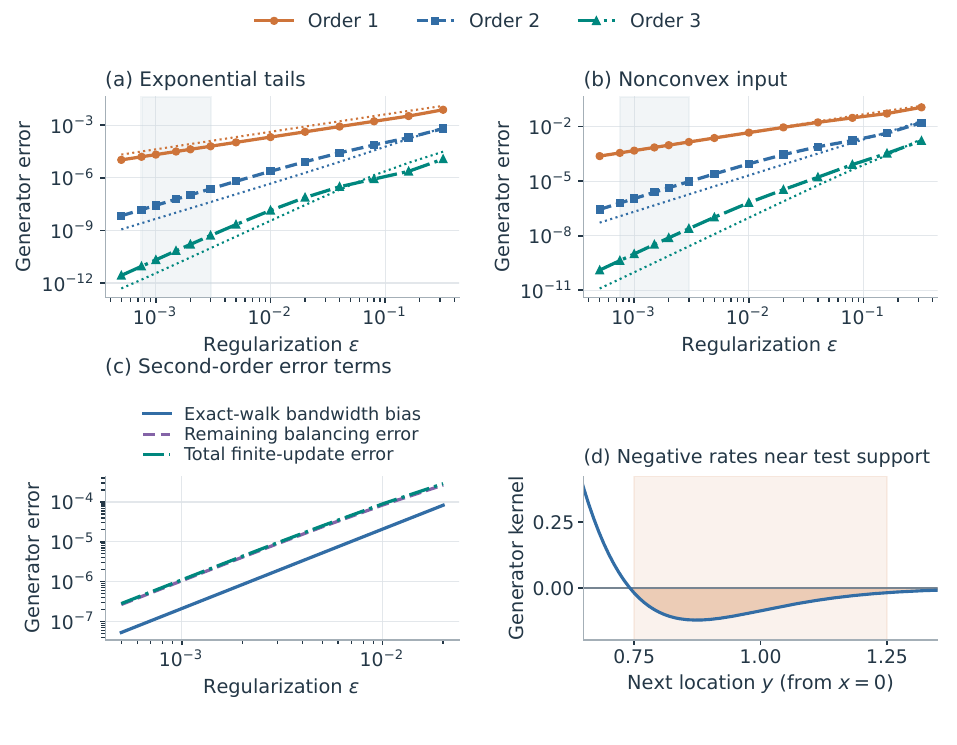}
 \caption{Weighted-Laplacian evaluation on bounded-score inputs.
Panels (a,b) compare finite updates (colored) with converged balancing
(dotted) for the sine test. Shading marks the slope window.
Panel (c) separates generator bias from balancing error at order two.
Panel (d) shows negative off-diagonal rates at $\varepsilon=0.32$.
A nonnegative test supported on $[0.75,1.25]$ has a negative generator
value near zero, so the signed operator does not define a Markov sampling rule.}
 \label{emp:laplacian}
\end{figure}

\paragraph{Laplacian evaluation}
We evaluate $\mathcal Lg$ on
$\rho_0\propto e^{-\sqrt{1+x^2}}$ and
$\rho_1\propto e^{-\sqrt{1+x^2}-1.5\cos(2x)}$, using
$g(x)=\sin(0.7x)$ and $g(x)=e^{-x^2/2}$.
Analytic derivatives provide the target in Figure~\ref{emp:laplacian}.
Errors are grid maxima on $[-6,6]$. If the error decays as
$\varepsilon^p$, its slope on logarithmic axes is $p$. We estimate
this slope on $[0.00075,0.003]$, fixed in advance. To avoid fitting
numerical noise, we retain only errors larger than both $10^{-12}$
and ten times the change under mesh refinement. Across the four
combinations of input and test function, the fitted slopes range from
$0.996$ to $1.000$ for the first-order approximation, $1.962$ to
$1.997$ for the second and $2.919$ to $2.973$ for the third.

\paragraph{Recovery of population eigenspaces}\label{app:numerics:spectral}
A graph embedding can separate labels without recovering the population
operator. We therefore compare the sample eigenspaces with a numerical
reference computed from the known generating density. Each of 16
independent datasets has 256 points from each arc
$m_1(\theta)=(\cos\theta,\sin\theta)$ and
$m_2(\theta)=(1-\cos\theta,0.5-\sin\theta)$, with independent uniform
$\theta\in[0,\pi]$ and coordinate noise $N(0,0.06^2)$.
Writing $\varphi_\Sigma$ for the density of $N(0,\Sigma)$, we obtain
the generating density and its positive weighted Laplacian,
\[
 \rho(x)=\frac1{2\pi}\sum_{c=1}^2\int_0^\pi
       \varphi_{0.06^2I_2}(x-m_c(\theta))\dd\theta,
 \qquad A_\rho=-\mathcal L=-\frac1{4\rho}\Div(\rho\nabla).
\]
We compare the KDE-posterior graph, the balanced graph and signed
bandwidth combinations of orders two and three from
Theorem~\ref{main:laplacian-extrapolation}, at base $\varepsilon=0.16$
and scales $1,1/2,1/4$ as needed. The fine empirical
graph at $0.01$ is a competitor, not the population reference.
After removing the constant mode, we take the $k$ smallest algebraic
eigenvalues, including negative modes of the signed operators. Both graph
eigenvectors and evaluated population eigenfunctions are centered and
orthonormalized by thin QR in the Euclidean inner product, giving $Q$
and $Q_{\rm ref}$. With $\|\cdot\|_F$ the Frobenius norm, their
subspace error is
\[
 d(Q,Q_{\rm ref})=\sqrt{1-\|Q_{\rm ref}^{\mathsf T}Q\|_F^2/k}.
\]
This depends only on the spans. The second and third nonconstant
population eigenvalues, $0.252086$ and $0.252092$, are nearly tied.
Showing both $k=2$ and $k=3$ avoids judging the method solely by a cut
through this pair.

\begin{figure}[!htbp]
 \centering
 \includegraphics[width=.8\linewidth]{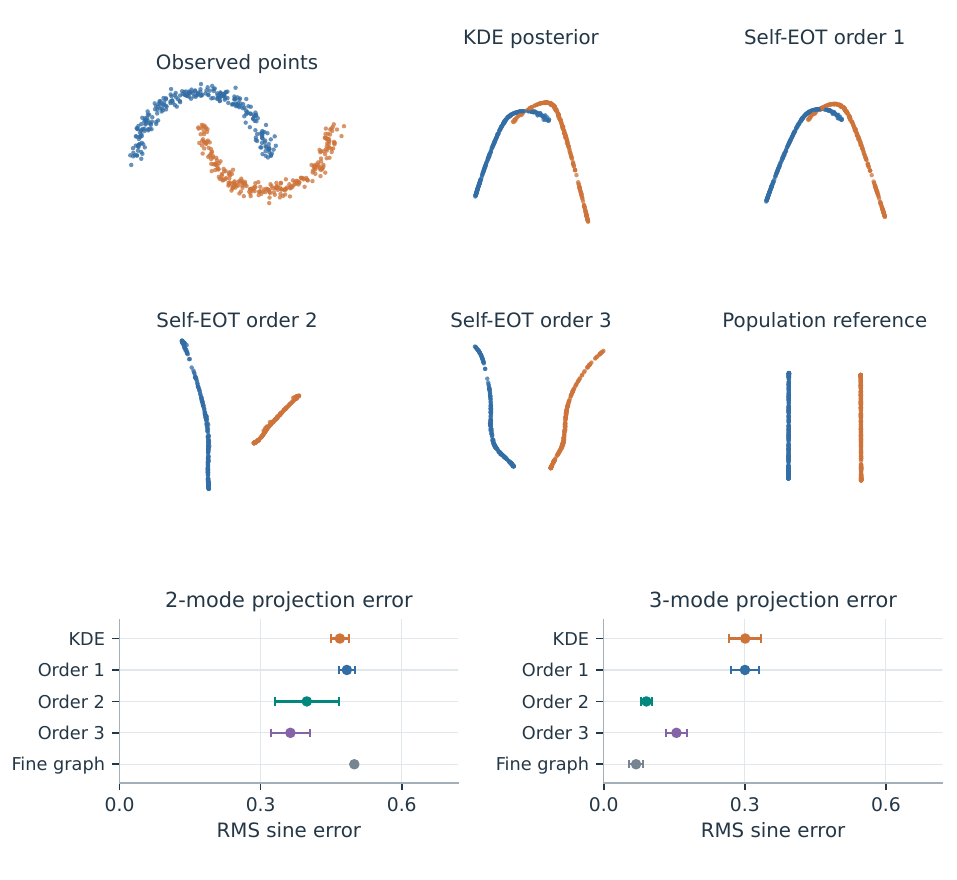}
 \caption{Embeddings and population-projection errors for noisy two moons.
Top: the first fixed 512-point dataset and two-mode embeddings aligned
to the numerical population reference. Labels enter only through coloring.
Bottom: two- and three-mode errors over 16 datasets, with pointwise
$95\%$ $t$ intervals. Lower is better. The base bandwidth is $0.16$.
Orders two and three also use $0.08$ and $0.04$. The fine graph at $0.01$
is an empirical competitor. Both dimensions are shown because the second
and third population modes are nearly tied.}
 \label{emp:moons}
\end{figure}

The mean three-mode errors in Figure~\ref{emp:moons} are $0.300$, $0.091$ and $0.155$ for self-EOT
orders one, two and three. The KDE posterior gives $0.301$ and the fine
graph $0.069$. Thus second order improves the population projection,
while increasing the order further is not uniformly helpful. The reference uses symmetric finite volumes with geometric-mean face
conductances and reflecting boundaries on $[-1.5,2.5]\times[-1,1.5]$,
with bilinear interpolation at observations. Refining mesh $0.025$ to
$0.0125$ and angular quadrature 256 to 512 nodes changes every error
by less than $0.0006$. The displayed dataset and bandwidth were fixed
before outcomes. No spectral learning rate is asserted.

\subsection{Approximating the EOT solution}\label{app:numerics:work}

Here the target is the fully balanced solution at a fixed noise level.
This isolates the error from stopping the Gaussian updates early. We
first check their accuracy, then test whether the marginal certificate
can reduce the work needed for a prescribed error.

Figure~\ref{emp:updates} checks the fixed-update density and potential
errors against converged population balancing. The mixture's finer
noise sweep is $[0.0005,0.02]$, with slope window $[0.0007,0.003]$
fixed before refinement. For one and two updates the fitted slopes of
the Hellinger error are $1.00$ and $1.99$, close to the predicted
orders of one and two. For three and four updates the curves still
bend over this range, and the fitted slopes of $2.88$ and $3.69$
fall below the corresponding orders.

Figures~\ref{emp:work-accuracy} and~\ref{main:joint-calibration} use
the first Gaussian and mixture samples, with $n=2048$ and
$\varepsilon=0.25$. Starting from $a_i=1$, each update and the final
residual test use one kernel product. A $10^{-3}$ midpoint
$L^1$ target is certified after five or six products, versus 35 or 36
for log-marginal error $2\times10^{-12}$. Counts exclude common kernel
construction and density evaluation.

The calibration plot uses the first thirteen scalings. Joint errors
are entrywise $L^1$ sums of normalized coupling differences, including
the balanced-reference allowance. Reference midpoint certificates are
below $1.2\times10^{-13}$ and enter measured errors, not the stopping
rule. Refining quadrature from 4097 to 8193 points changes errors above
$10^{-8}$ by less than $0.004\%$ relatively.

\FloatBarrier
\par\Needspace{5\baselineskip}\section{Marginal stability and Gaussian calculus}\label{app:core}
\label{app:core:s1}

The Gaussian ansatz is useful only if its small marginal error gives a
small error in the estimator. We first establish that transfer. We then
estimate how the proposed factors change under Gaussian averaging.
Finally, we treat derivatives through conditional means, providing the
score and diffusion comparisons developed earlier.
Throughout, $P_t=e^{t\Delta/4}$ has kernel
$p_t(z)=(\pi t)^{-d/2}e^{-|z|^2/t}$, with covariance $tI/2$. Retain $h=\sqrt\rho$, $\sigma=\nabla\log\rho$,
$a=\Delta h/h$, $L=\|D^2V\|_\infty$ and $I(\rho)=\E_\rho|\sigma|^2$. The exact factor satisfies
$u_\varepsilon P_\varepsilon u_\varepsilon=\rho$, and
$\phi_\varepsilon=\log(u_\varepsilon/h)$. The conditional generator is
$\mathcal L=(\Delta+\sigma\cdot\nabla)/4$.

\subsection{Marginal comparisons}\label{app:marginal-integrability}

For midpoint densities we need to compare the smoothed factors that
form their square roots. The Gaussian semigroup turns the squared
distance between those factors into a positive kernel energy. The next
lemma bounds that energy using only the two marginals.

\begin{lemma}[Kernel energy and square-root marginals]\label{core:lem:kernel-energy}
Let $P$ have a positive symmetric kernel $K$ on $(X,\lambda)$ and be
positive semidefinite, with $(Pf)(x)=\int K(x,y)f(y)\dd\lambda(y)$.
For $u,v\ge0$, suppose
\[
 \rho_u=uPu,\qquad \rho_v=vPv,\qquad
 M=\int\rho_u\dd\lambda<\infty,\quad N=\int\rho_v\dd\lambda<\infty.
\]
Then $A=\int uPv=\int vPu$ is finite, $A^2\le MN$, and
\begin{equation}\label{core:eq:affinity-energy}
 0\le Q:=\int(u-v)P(u-v)
       =M+N-2A
       \le\int(\sqrt{\rho_u}-\sqrt{\rho_v})^2\dd\lambda.
\end{equation}
For $K(x,y)=p_t(x-y)$, put
$w_u(z)=\int p_{t/2}(z-x)u(x)\dd\lambda(x)$, and similarly for $v$.
Then
\begin{equation}\label{core:eq:root-energy}
 \|w_u\|_2^2=M,\qquad \|w_v\|_2^2=N,\qquad
 Q=\|w_u-w_v\|_2^2,
\end{equation}
where these norms use Lebesgue measure. Zero values of $u$ or $v$ are allowed.
\end{lemma}
\begin{proof}
The bound comes from applying the arithmetic--geometric mean inequality
to $uPv$ and $vPu$. Their product is $\rho_u\rho_v$, and kernel symmetry
makes their integrals equal. We first justify those cross integrals for
possibly unbounded factors. If both vanish, there is nothing to prove.
Otherwise set
\[
 E_n=\{\rho_u+\rho_v\ge1/n\},\qquad
 u_n=(u\wedge n)\mathbf1_{E_n},\quad v_n=(v\wedge n)\mathbf1_{E_n}.
\]
Markov's inequality gives
\[
 \frac{\lambda(E_n)}n\le\int_{E_n}(\rho_u+\rho_v)\dd\lambda\le M+N.
\] Thus $u_n,v_n$ are bounded $L^2(\lambda)$
functions. If $u$ is nonzero modulo null sets, $K>0$ gives $Pu>0$. The same
statement holds for $v$. Consequently $\rho_u+\rho_v>0$ on
$\{u+v>0\}$ up to null sets. Since $E_n\subseteq E_{n+1}$,
\[
 u_n\uparrow u,\qquad v_n\uparrow v\quad\lambda\text{-almost everywhere}.
\]
For each truncation, positive semidefiniteness gives
\[
 \left(\int u_nPv_n\right)^2
 \le\left(\int u_nPu_n\right)\left(\int v_nPv_n\right).
\]
Monotone convergence on all three nonnegative integrals yields
$A^2\le MN$. In particular the cross term is finite. Moreover,
\[
 \iint|(u-v)(x)K(x,y)(u-v)(y)|\dd\lambda(x)\dd\lambda(y)
 \le M+N+2A<\infty.
\]
We can therefore expand the signed integral to get
$Q=M+N-2A\ge(\sqrt M-\sqrt N)^2\ge0$.

For the upper bound, the pointwise product is
\[
 [u(x)(Pv)(x)]\,[v(x)(Pu)(x)]
 =[u(x)(Pu)(x)]\,[v(x)(Pv)(x)]
 =\rho_u(x)\rho_v(x).
\]
The arithmetic--geometric mean inequality and kernel symmetry give
$2A=\int(uPv+vPu)\ge2\int\sqrt{\rho_u\rho_v}$. Consequently
\[
 Q\le\int(\rho_u+\rho_v-2\sqrt{\rho_u\rho_v})\dd\lambda
   =\|\sqrt{\rho_u}-\sqrt{\rho_v}\|_{L^2(\lambda)}^2.
\]
This is \eqref{core:eq:affinity-energy}.

For the Gaussian kernel, the semigroup identity is
\[
 \int p_{t/2}(z-x)p_{t/2}(z-y)\dd z=p_t(x-y).
\]
Tonelli therefore gives
\[
 \begin{gathered}
 \langle w_u,w_v\rangle_{L^2(\dd z)}
 =\iint u(x)p_t(x-y)v(y)\dd\lambda(x)\dd\lambda(y)=A,\\
 \|w_u\|_2^2=M,\qquad \|w_v\|_2^2=N.
 \end{gathered}
\]
Expanding $\|w_u-w_v\|_2^2=M+N-2A$ proves
\eqref{core:eq:root-energy}.
\end{proof}

The preceding comparison controls midpoint Hellinger error. Potentials
and joint KL instead involve the logarithm of the factor ratio. Before
estimating that ratio, we justify the exponential and logarithmic
integrals used in the marginal argument.

\begin{lemma}[Integrability of the marginal comparison]\label{core:lem:residual-integrability}
Use the kernel setting of Lemma~\ref{core:lem:kernel-energy}.
Suppose $u,\widetilde u>0$ satisfy $\rho(x)=u(x)(Pu)(x)$,
$\int\rho\dd\lambda=1$, and
\[
 \eta=\frac{\widetilde uP\widetilde u}{\rho},
 \qquad \eta-1\in L^2(\mu),\qquad \dd\mu=\rho\dd\lambda.
\]
Put $\delta=\log(u/\widetilde u)$ and $Z=\E_\mu\eta$.
Then $Z<\infty$ and
\[
 A:=\int\widetilde uPu\dd\lambda
   =\E_\mu e^{-\delta}=\E_\mu[\eta e^\delta]\le\sqrt Z.
\]
If also $\eta\ge c>0$, then
$\delta\in L^2(\mu)$, $\eta\delta\in L^1(\mu)$, and both exponential
remainders $\eta(e^\delta-1-\delta)$ and $e^{-\delta}-1+\delta$
are integrable.
\end{lemma}
\begin{proof}
Since $\mu$ is a probability measure,
$Z=\E_\mu\eta=1+\E_\mu(\eta-1)<\infty$.
The exact and approximate factors have kernel energies
$\int uPu=\int\rho=1$ and
$\int\widetilde uP\widetilde u=\int\rho\eta=Z$.
The kernel Cauchy--Schwarz bound in Lemma~\ref{core:lem:kernel-energy} is therefore
\[
 \left(\int\widetilde uPu\dd\lambda\right)^2
 \le\left(\int uPu\dd\lambda\right)
      \left(\int\widetilde uP\widetilde u\dd\lambda\right)=Z.
\]
Thus $A\le\sqrt Z$ and all cross integrals are finite.

The marginal identities and kernel symmetry give
\[
 \begin{aligned}
 \E_\mu e^{-\delta}
  &=\int\rho\frac{\widetilde u}{u}\dd\lambda
    =\int\widetilde uPu\dd\lambda=A,\\
 \E_\mu[\eta e^\delta]
  &=\int(\widetilde uP\widetilde u)\frac{u}{\widetilde u}\dd\lambda
    =\int uP\widetilde u\dd\lambda=A.
 \end{aligned}
\]
If $\eta\ge c>0$, we further obtain
$\E_\mu e^\delta\le c^{-1}\E_\mu[\eta e^\delta]=A/c$
and $\E_\mu e^{-\delta}=A$.
The inequality $t^2\le e^t+e^{-t}-2$ yields
\[
 \E_\mu\delta^2\le\E_\mu(e^\delta+e^{-\delta}-2)
                 \le A/c+A<\infty.
\]
Finally $\eta\in L^2(\mu)$, and Cauchy--Schwarz gives
\[
 \E_\mu|\delta|\le\|\delta\|_{L^2(\mu)},\qquad
 \E_\mu|\eta\delta|
       \le\|\eta\|_{L^2(\mu)}\|\delta\|_{L^2(\mu)}<\infty.
\]
The exponential, constant and linear terms of both remainders are
therefore separately integrable.
\end{proof}

An approximate marginal can be close to $\rho$ on average and still be
very small in a tail region. A uniform lower bound on its ratio $\eta$
may therefore be unavailable. The next result controls the log-factor
error using both $\eta-1$ and the negative part of $\log\eta$, measured
in $L^2(\rho)$.

\begin{lemma}[Logarithmic marginal control]\label{core:lem:heat-energy}
Use the setting of Lemma~\ref{core:lem:residual-integrability}.
Expectations and weighted norms use $\rho\dd\lambda$.
Write $v=\widetilde u$, $\delta=\log(u/v)$ and
\[
 e=\|\eta-1\|_{L^2(\rho)},\qquad
 \ell=\|(-\log\eta)_+\|_{L^2(\rho)}.
\]
If $e,\ell<\infty$, then
\begin{equation}\label{core:eq:no-floor}
 \|\delta\|_{L^2(\rho)}\le2(e+\ell).
\end{equation}
\end{lemma}
\begin{proof}
The proof of Lemma~\ref{main:residual} controls the log error by two
exponential remainders. When $\eta$ can be small, its negative logarithm
accounts for the part of a positive error that those remainders may miss.
Put $r=(-\log\eta)_+$, so $r\ge0$ and $\eta\ge e^{-r}$.
For $\delta\ge r$, Taylor's integral formula gives
\[
 \eta(e^\delta-1-\delta)
 =\int_0^\delta(\delta-s)\eta e^s\dd s
 \ge\int_r^\delta(\delta-s)\dd s
 =\tfrac12(\delta-r)^2.
\]
The inequality discards the nonnegative integral over $[0,r]$ and uses
$\eta e^s\ge e^{s-r}\ge1$ for $s\ge r$.
For $\delta\le0$, the other exponential gives
\[
 e^{-\delta}-1+\delta
 =\int_0^{-\delta}(-\delta-s)e^s\dd s\ge\tfrac12\delta^2.
\]
For $0<\delta<r$, simply use $|\delta|\le r$. These three cases imply
\begin{equation}\label{core:eq:pointwise-log-control}
 |\delta|\le r+
 \sqrt{2\{\eta(e^\delta-1-\delta)+(e^{-\delta}-1+\delta)\}}.
\end{equation}

Before integrating these remainders, we check that they are integrable.
The floor-free part of Lemma~\ref{core:lem:residual-integrability} gives
\[
 \E_\rho e^{-\delta}=\E_\rho[\eta e^\delta]
                           \le\sqrt{\E_\rho\eta}<\infty.
\]
In the first case, $1+\delta\ge0$ gives $e^\delta-1-\delta\le e^\delta$.
In the second, $1-\delta\ge0$ gives $e^{-\delta}-1+\delta\le e^{-\delta}$. The same case estimates give
$|\delta|\le r+\sqrt{2(e^{-\delta}+\eta e^\delta)}$.
Using $(a+b)^2\le2a^2+2b^2$ and then integrating,
\[
 \delta^2\le2r^2+4(e^{-\delta}+\eta e^\delta),\qquad
 \E_\rho\delta^2\le2\ell^2+8(\E_\rho\eta)^{1/2}<\infty.
\]
Since $\eta\in L^2(\rho)$, Cauchy--Schwarz also gives
$\eta\delta\in L^1(\rho)$. The constant, linear and exponential terms
of both remainders are now integrable. Lemma~\ref{core:lem:kernel-energy}
also makes $\int(u-v)P(u-v)$ finite, since the two marginal masses are
$1$ and $\E_\rho\eta$.

Let $B$ denote their combined expectation,
\[
 B=\E_\rho\{\eta(e^\delta-1-\delta)+(e^{-\delta}-1+\delta)\}.
\]
The grouped identity from Lemma~\ref{main:residual} remains valid:
\begin{equation}\label{core:eq:retained-energy}
 \underbrace{\int(u-v)P(u-v)}_{\ge0}+B
 =\E_\rho[(1-\eta)\delta]
 \le e\|\delta\|_{L^2(\rho)}.
\end{equation}
Apply the norm triangle inequality to \eqref{core:eq:pointwise-log-control}:
\[
 \begin{aligned}
 \|\delta\|_{L^2(\rho)}
 &\le\|r\|_{L^2(\rho)}+
 \left(\int\left[\sqrt{2\{\eta(e^\delta-1-\delta)
             +(e^{-\delta}-1+\delta)\}}\right]^2\rho\dd\lambda\right)^{1/2}\\
 &=\ell+\sqrt{2B}
 \le\ell+\sqrt{2e\|\delta\|_{L^2(\rho)}}
 \le\ell+e+\tfrac12\|\delta\|_{L^2(\rho)}.
 \end{aligned}
\]
The bound on $B$ is \eqref{core:eq:retained-energy}.
The last step is Young's inequality. Rearranging proves
\eqref{core:eq:no-floor}.
\end{proof}

\subsection{Proofs of the main stability bounds}\label{app:main-stability-proofs}

Lemma~\ref{main:residual} controls the potential through its log scaling.
The two results below transfer marginal accuracy to the smoothed density
factor and to the normalized joint, respectively.

\begin{proof}[Proof of Lemma~\ref{main:root-result}]
Apply Lemma~\ref{core:lem:kernel-energy} with $\dd\lambda=\dd x$,
$t=\varepsilon$, $u=u_\varepsilon$ and $v=\widetilde u$.
The two marginals are $\rho_u=\rho$ and $\rho_v=\widetilde\rho$,
and the smoothed factors satisfy
$w_u-w_v=P_{\varepsilon/2}(u_\varepsilon-\widetilde u)$. Hence
\[
 \|P_{\varepsilon/2}(u_\varepsilon-\widetilde u)\|_2^2
 =Q\le\|\sqrt\rho-\sqrt{\widetilde\rho}\|_2^2.
\]
Finally,
$P_\varepsilon=P_{\varepsilon/2}P_{\varepsilon/2}$ and heat contraction give
\[
 \|P_\varepsilon(u_\varepsilon-\widetilde u)\|_2
 \le\|P_{\varepsilon/2}(u_\varepsilon-\widetilde u)\|_2.
\]
All norms in this proof use Lebesgue measure.
\end{proof}

\begin{proof}[Proof of Proposition~\ref{main:joint-stability}]
Dividing the factor by $\sqrt Z$ divides its joint and marginal by $Z$.
Thus, for $\widehat u=\widetilde u/\sqrt Z$,
\[
 \widehat uP_\varepsilon\widehat u=\widetilde\rho/Z,
 \qquad \widehat\eta=\eta/Z,\qquad \E_\rho\widehat\eta=1.
\]
Since $c=\inf\eta\le\E_\rho\eta=Z$, the normalized floor is $c/Z\le1$.
Apply Lemma~\ref{main:residual} to $\widehat u$ and put
$\widehat\delta=\log(u_\varepsilon/\widehat u)$:
\[
 \|\widehat\delta\|_{L^2(\rho)}
 \le\frac{\|\widehat\eta-1\|_{L^2(\rho)}}{c/Z}
 =\frac{Z^{-1}\|\eta-Z\|_{L^2(\rho)}}{c/Z}
 =\frac{\|\eta-Z\|_{L^2(\rho)}}c.
\]
The common Gaussian kernel cancels in the log ratio:
\[
 \log\frac{\pi_\varepsilon(x,y)}{\widehat\pi(x,y)}
 =\log\frac{u_\varepsilon(x)p_\varepsilon(x-y)u_\varepsilon(y)}
               {\widehat u(x)p_\varepsilon(x-y)\widehat u(y)}
 =\widehat\delta(x)+\widehat\delta(y).
\]
Lemma~\ref{core:lem:residual-integrability} applies to the normalized
factors. Integrating this log ratio under the two joints uses their
marginals $\rho$ and $\rho\eta/Z$:
\[
 \begin{aligned}
 \KL(\pi_\varepsilon\Vert\widehat\pi)
 &=\iint\pi_\varepsilon(x,y)
       [\widehat\delta(x)+\widehat\delta(y)]\dd x\dd y
   =2\E_\rho\widehat\delta,\\
 \KL(\widehat\pi\Vert\pi_\varepsilon)
 &=-\iint\widehat\pi(x,y)
       [\widehat\delta(x)+\widehat\delta(y)]\dd x\dd y
   =-\frac2Z\E_\rho[\eta\widehat\delta].
 \end{aligned}
\]
Adding the two expressions leaves a product of the centered marginal
ratio and the log-factor error. Cauchy--Schwarz gives
\[
 \begin{aligned}
 \KL(\pi_\varepsilon\Vert\widehat\pi)
 +\KL(\widehat\pi\Vert\pi_\varepsilon)
 &=\frac2Z\E_\rho[(Z-\eta)\widehat\delta]\\
 &\le\frac2Z\bigl(\E_\rho|Z-\eta|^2\bigr)^{1/2}
                 \bigl(\E_\rho|\widehat\delta|^2\bigr)^{1/2}\\
 &\le\frac{2\operatorname{Var}_\rho(\eta)}{Zc}.
 \end{aligned}
\]
The last step uses the normalized log-factor bound above.
Since $\operatorname{Var}_\rho(\eta)\le e^2$ and $c\ge c_0$, this
proves \eqref{main:joint-kl}. Averaging Pinsker's bounds gives
\[
 \|\widehat\pi-\pi_\varepsilon\|_1^2
 \le\KL(\pi_\varepsilon\Vert\widehat\pi)
      +\KL(\widehat\pi\Vert\pi_\varepsilon),
\]
which proves \eqref{main:joint-error}.
\end{proof}

\subsection{Curvature bounds and heat residuals}\label{app:core-heat}

To apply marginal stability, we must estimate the marginal of a proposed
Gaussian factor. This depends on how much the density changes over a
Gaussian step. Bounded curvature of $\log\rho$ bounds that change by an
exponential of a linear and a quadratic term. Their Gaussian integrals
can be calculated explicitly.

\begin{lemma}[Gaussian relative averages]\label{core:lem:gaussian-ratio}
Put $L=\|D^2V\|_\infty$. For $\alpha\in\{1/2,1\}$ and
$\lambda_\pm=1\pm\alpha Lt/2$,
\begin{equation}\label{core:eq:gaussian-ratio}
 \lambda_+^{-d/2}e^{\alpha^2t|\sigma|^2/(4\lambda_+)}
 \le\frac{P_t(\rho^\alpha)}{\rho^\alpha}
 \le\lambda_-^{-d/2}e^{\alpha^2t|\sigma|^2/(4\lambda_-)}.
\end{equation}
The lower bound holds for every $t>0$. The upper bound requires
$\lambda_->0$. In particular $P_th/h\ge(1+Lt/4)^{-d/2}$ and
$P_t\rho/\rho\ge(1+Lt/2)^{-d/2}$, with both lower bounds tending to one.
\end{lemma}
\begin{proof}
Since $\log\rho=-V$, the log ratio below is
$-\alpha[V(x+z)-V(x)]$. Taylor's formula along the segment from $x$ to
$x+z$ gives
\[
 V(x+z)-V(x)=\nabla V(x)\cdot z
       +\int_0^1(1-r)z^\top D^2V(x+rz)z\dd r.
\]
Substitute $\nabla V=-\sigma$ to obtain
\[
 \log\frac{\rho^\alpha(x+z)}{\rho^\alpha(x)}
 =\alpha\sigma(x)\cdot z
 -\alpha\int_0^1(1-r)z^\top D^2V(x+rz)z\dd r.
\]
The last term has absolute value at most $\alpha L|z|^2/2$.
Exponentiate and average against $p_t$. For either positive $\lambda$,
complete the square using
\[
 -\lambda|z|^2/t+c\cdot z
 =-\lambda|z-tc/(2\lambda)|^2/t+t|c|^2/(4\lambda).
\]
Consequently
\begin{equation}\label{core:eq:gaussian-integral}
 \int p_t(z)e^{c\cdot z-(\lambda-1)|z|^2/t}\dd z
       =\lambda^{-d/2}e^{t|c|^2/(4\lambda)}.
\end{equation}
Apply this with $c=\alpha\sigma(x)$ and $\lambda=\lambda_\pm$.
\end{proof}

To turn the Gaussian bounds into derivative estimates, we will integrate
divergences over $\mathbb R^d$. The following cutoff argument states when
that operation is valid.

\begin{lemma}[Integration by parts on $\mathbb R^d$]\label{core:lem:cutoff}
If $F\in C^1(\mathbb R^d;\mathbb R^d)$ and
$|F|,|\Div F|\in L^1(\dd x)$, then $\int\Div F\dd x=0$.
Choose a smooth $0\le\chi\le1$ equal to one on $B_1$ and zero outside
$B_2$, and put $\chi_R(x)=\chi(x/R)$. Then
\begin{equation}\label{core:eq:cutoff}
 \int\chi_R\Div F\dd x=-\int\nabla\chi_R\cdot F\dd x,\qquad
 \left|\int\nabla\chi_R\cdot F\dd x\right|
       \le\frac{\|\nabla\chi\|_\infty}{R}\int|F|\dd x.
\end{equation}
\end{lemma}
\begin{proof}
The compactly supported product $\chi_RF$ has zero integral divergence.
Expand its divergence and use
$\nabla\chi_R(x)=R^{-1}\nabla\chi(x/R)$ to get the two formulas.
The boundary term tends to zero, while dominated convergence gives
$\int\chi_R\Div F\to\int\Div F$.
\end{proof}

Even a Gaussian density has an unbounded score. To control its moments,
we use the fact that $\E_\rho[P_t\rho/\rho]=\int P_t\rho\dd x=1$.
Lemma~\ref{core:lem:gaussian-ratio} bounds the ratio $P_t\rho/\rho$
from below by an exponential in $|\sigma|^2$. Taking expectations will
therefore give us all the polynomial score moments needed in the Taylor
expansions below.

\begin{lemma}[Score moments]\label{core:lem:score-moments}\label{app:core-moment-proof}
Under the \hyperref[main:regularity-base]{base assumption}, put
$L=\|D^2V\|_\infty$. Then
\[
 \E e^{\theta|\sigma|^2}\le(1-2L\theta)^{-d/2}\quad(0\le2L\theta<1).
\]
In particular, all polynomial score moments are finite,
$h\in H^2(\dd x)$ and $\E a=-I(\rho)/4$.
\end{lemma}
\begin{proof}
Integrate the lower bound \eqref{core:eq:gaussian-ratio} with $\alpha=1$.
Gaussian convolution preserves mass, so
\[
 1=\int P_t\rho\dd x
 \ge(1+Lt/2)^{-d/2}\E_\rho
       \exp\!\left\{\frac{t|\sigma|^2}{4(1+Lt/2)}\right\}.
\]
For a prescribed exponent $\theta>0$ with $2L\theta<1$, solve
\[
 \frac{t}{4(1+Lt/2)}=\theta
 \quad\Longleftrightarrow\quad
 t=\frac{4\theta}{1-2L\theta},\qquad
 1+Lt/2=(1-2L\theta)^{-1}.
\]
Substitution and rearrangement give
$\E_\rho e^{\theta|\sigma|^2}\le(1-2L\theta)^{-d/2}$.
All polynomial score moments are therefore finite.

Finally, differentiating $h=\sqrt\rho$ gives
\[
 \nabla h=\tfrac12h\sigma,\qquad
 D^2h=h\left(\tfrac12D\sigma+\tfrac14\sigma\sigma^\top\right).
\]
Their squared integrals are finite by the second and fourth score
moments and bounded $D\sigma$. Thus $h\in H^2$ directly, and
$a=\Div\sigma/2+|\sigma|^2/4\in L^2(\rho)$.
For the $C^1$ field $F=h\nabla h$, both $F$ and $\Div F$ are integrable by
Cauchy--Schwarz. Lemma~\ref{core:lem:cutoff} yields
\[
 0=\int\Div(h\nabla h)\dd x
  =\int|\nabla h|^2\dd x+\int h\Delta h\dd x,\qquad
 \E_\rho a=-\int|\nabla h|^2\dd x=-I(\rho)/4.
\]
\end{proof}

The ansatz marginal ratio is $P_\varepsilon h/h$. We expand it by
converting its weighted error into the ordinary heat error of $h$.

\begin{lemma}[Relative heat expansion]\label{core:lem:relative-heat}
Under the \hyperref[main:regularity-base]{base assumption},
\[
 \frac{P_\varepsilon h/h-1}{\varepsilon}\longrightarrow\frac a4
       \quad\text{in }L^2(\rho).
\]
\end{lemma}
\begin{proof}
Lemma~\ref{core:lem:score-moments} gives $h\in H^2(\dd x)$.
Using $ha=\Delta h$ and $\rho/h^2=1$,
\[
 \begin{aligned}
 \left\|\frac{P_\varepsilon h/h-1}{\varepsilon}-\frac a4\right\|_{L^2(\rho)}^2
 &=\int\left|\frac{P_\varepsilon h-h}{\varepsilon}
                         -\frac{\Delta h}4\right|^2\frac{\rho}{h^2}\dd x\\
 &=\left\|\frac{P_\varepsilon h-h}{\varepsilon}
                         -\frac{\Delta h}4\right\|_{L^2(\dd x)}^2.
 \end{aligned}
\]
The heat identity gives the remainder explicitly:
\[
 \frac{P_\varepsilon h-h}{\varepsilon}-\frac{\Delta h}4
 =\frac1{4\varepsilon}\int_0^\varepsilon(P_t\Delta h-\Delta h)\dd t
       \longrightarrow0\quad\text{in }L^2(\dd x).
\]
Here we used strong continuity of $P_t$ on the fixed function $\Delta h\in L^2$.
\end{proof}

For the corrected factor $he^{\varepsilon v}$, the first-order marginal
change comes from both endpoints. The next calculation gives the
coefficient $a/4+2v$ and checks the lower marginal bound needed for
stability.

\begin{proof}[Proof of Proposition~\ref{main:trial-expansion}]
Let $v_\varepsilon=(e^{\varepsilon v}-1)/\varepsilon$.
Bounded $v$ gives $v_\varepsilon\to v$ uniformly. Heat contraction gives
\[
 \begin{aligned}
 \left\|\frac{P_\varepsilon(hv_\varepsilon)}h-v\right\|_{L^2(\rho)}
 &=\|P_\varepsilon(hv_\varepsilon)-hv\|_{L^2(\dd x)}\\
 &\le\|P_\varepsilon(h(v_\varepsilon-v))\|_{L^2(\dd x)}
                  +\|P_\varepsilon(hv)-hv\|_{L^2(\dd x)}\\
 &\le\|v_\varepsilon-v\|_{L^2(\rho)}
                  +\|P_\varepsilon(hv)-hv\|_{L^2(\dd x)}\longrightarrow0.
 \end{aligned}
\]
Now the exact identity
\[
 \frac{\eta_{\varepsilon,v}-1}{\varepsilon}
 =e^{\varepsilon v}\frac{P_\varepsilon h/h-1}{\varepsilon}
       +v_\varepsilon
       +e^{\varepsilon v}\frac{P_\varepsilon(hv_\varepsilon)}h
\]
has respective $L^2(\rho)$ limits $a/4$, $v$ and $v$ by
Lemma~\ref{core:lem:relative-heat}. Finally positivity gives
\[
 \eta_{\varepsilon,v}
 \ge e^{-2\varepsilon\|v\|_\infty}\frac{P_\varepsilon h}h
 \ge e^{-2\varepsilon\|v\|_\infty}(1+L\varepsilon/4)^{-d/2}.
\]
This lower bound tends to one.
\end{proof}

\subsection{Smoothed factors and normalization}\label{tech:roots}

We now convert marginal accuracy into the Gaussian factors defining our
density estimates. Half-time averaging gives the midpoint root, whose
leading bias cancels. One extra heat step gives the potential-density
root. Its normalization will determine the density bias calculated in
Appendix~\ref{development:comparisons}.

\begin{lemma}[First-order expansion of the smoothed scaling function]\label{core:lem:smoothed-factor}
Under the \hyperref[main:regularity-base]{base assumption},
\[
 P_{\varepsilon/2}u_\varepsilon=h+o_{L^2(\dd x)}(\varepsilon),\qquad
 P_\varepsilon u_\varepsilon
 =h+\tfrac\varepsilon8\Delta h+o_{L^2(\dd x)}(\varepsilon).
\]
\end{lemma}
\begin{proof}
We approximate $-a/8$ by smooth compactly supported corrections,
then compare their smoothed factors with the exact one. This avoids
exponentiating the possibly unbounded coefficient itself.
Take $v_t=he^{t\psi}$ with $\psi\in C_c^\infty$ and put
\[
 \psi_*=-a/8,\qquad \eta_t=v_tP_tv_t/\rho.
\]
Proposition~\ref{main:trial-expansion} gives
$\|\eta_t-1\|_{L^2(\rho)}/t\to2\|\psi-\psi_*\|_{L^2(\rho)}$.
The two marginals are $\rho$ and $\rho\eta_t$, so their square-root
difference is $h(\sqrt{\eta_t}-1)$. Its Lebesgue $L^2$ norm is
$\|\sqrt{\eta_t}-1\|_{L^2(\rho)}$.
Lemma~\ref{core:lem:kernel-energy} therefore gives
\[
 \|P_{t/2}(u_t-v_t)\|_2
 \le\|\sqrt{\eta_t}-1\|_{L^2(\rho)}
 \le\|\eta_t-1\|_{L^2(\rho)}.
\]
Thus the limsup of this distance divided by $t$ is at most
$2\|\psi-\psi_*\|_{L^2(\rho)}$.
Since $e^{t\psi}=1+t\psi+O_\infty(t^2)$, heat contraction gives
\[
 P_{t/2}v_t=P_{t/2}h+tP_{t/2}(h\psi)+O_{L^2}(t^2).
\]
Now $P_{t/2}h=h+t\Delta h/8+o_{L^2}(t)$ and
$P_{t/2}(h\psi)\to h\psi$ in $L^2$. Hence
\[
 P_{t/2}v_t=h+t(h\psi+\Delta h/8)+o_{L^2}(t)
           =h+th(\psi-\psi_*)+o_{L^2}(t).
\]
Consequently the limsup of $\|P_{t/2}u_t-h\|_2/t$ is at most
$3\|\psi-\psi_*\|_{L^2(\rho)}$. Taking the infimum over
$C_c^\infty$, dense in $L^2(\rho)$, proves the half-time claim.
For the full-time claim, the semigroup identity and heat contraction give
\[
 \|P_tu_t-P_{t/2}h\|_2
 =\|P_{t/2}(P_{t/2}u_t-h)\|_2
 \le\|P_{t/2}u_t-h\|_2=o(t).
\]
Since $h\in H^2$, the heat expansion is
$P_{t/2}h=h+t\Delta h/8+o_{L^2}(t)$. Combining these two estimates
proves the second claim.
\end{proof}

The full-time factor need not have unit $L^2$ norm, so its square must
be normalized. The next lemma controls that operation and shows how it
centers the first-order coefficient.

\begin{lemma}[Normalization of square roots]\label{core:lem:normalize-roots}
For nonzero $w,z\in L^2(\dd x)$,
\begin{equation}\label{computation:eq:normalize-roots}
 \left\|\frac{w}{\|w\|_2}-\frac{z}{\|z\|_2}\right\|_2
 \le\frac{2\|w-z\|_2}{\|z\|_2}.
\end{equation}
If $h\ge0$, $\|h\|_2=1$ and $w_\varepsilon\ge0$ satisfies
$w_\varepsilon=h+\varepsilon k+o_{L^2}(\varepsilon)$, put
$\kappa=\langle h,k\rangle$. Then
\[
 \|w_\varepsilon\|_2^2=1+2\varepsilon\kappa+o(\varepsilon),\quad
 \frac{w_\varepsilon}{\|w_\varepsilon\|_2}
 =h+\varepsilon(k-\kappa h)+o_{L^2}(\varepsilon),
\]
and its squared normalized density is
$h^2+2\varepsilon h(k-\kappa h)+o_{L^1}(\varepsilon)$.
\end{lemma}
\begin{proof}
Add and subtract $w/\|z\|_2$, then apply the triangle and
reverse-triangle inequalities to get
\[
 \left\|\frac{w}{\|w\|_2}-\frac{z}{\|z\|_2}\right\|_2
 \le\frac{\|w-z\|_2+|\|z\|_2-\|w\|_2|}{\|z\|_2}
 \le\frac{2\|w-z\|_2}{\|z\|_2}.
\]
The squared-norm expansion follows by taking the inner product of the
expansion for $w_\varepsilon$ with itself. Hence
$\|w_\varepsilon\|_2^{-1}=1-\varepsilon\kappa+o(\varepsilon)$ and 
multiplying out gives the normalized-root formula. Squaring is continuous
from $L^2$ to $L^1$, since
$\|v^2-w^2\|_1\le\|v-w\|_2(\|v\|_2+\|w\|_2)$, giving the last expansion.
\end{proof}

\subsubsection{The KDE square root}
Hellinger distance compares square roots, so we also expand the KDE in
that form. Rationalizing its square-root difference expresses the
remainder through $P_t\rho/\rho$. The Gaussian ratio and score moment
bounds above then justify its $L^2$ limit.

\begin{lemma}[Square-root heat expansion]\label{core:lem:kde-root}
Under the \hyperref[main:regularity-base]{base assumption},
\[
 \sqrt{P_t\rho}=h+t\frac{\Delta\rho}{8h}+o_{L^2(\dd x)}(t).
\]
\end{lemma}
\begin{proof}
Put $R_t=P_t\rho/\rho$. Rationalizing the square root gives
$(\sqrt{P_t\rho}-h)/t=h(R_t-1)/[t(\sqrt{R_t}+1)]$.
Since $h^2=\rho$, the squared error in the statement is exactly
\[
 \left\|\frac{\sqrt{P_t\rho}-h}{t}-\frac{\Delta\rho}{8h}\right\|_2^2
 =\int\left|\frac{R_t-1}{t(\sqrt{R_t}+1)}
                    -\frac{\Delta\rho}{8\rho}\right|^2\rho\dd x.
\]
We show that this integrand tends to zero and has an integrable bound
independent of small $t$.
Lemma~\ref{core:lem:gaussian-ratio} with $\alpha=1$ bounds both
deviations. The lower bound gives
$(1-R_t)_+\le1-(1+Lt/2)^{-d/2}\le dLt/4$.
The upper bound is
\[
 R_t\le(1-Lt/2)^{-d/2}
                 \exp\!\left\{\frac{t|\sigma|^2}{4(1-Lt/2)}\right\}.
\]
For small fixed $t_0$, its prefactor differs from one by $O(t)$ uniformly
for $t\le t_0$. Apply $e^z-1\le ze^z$ to the displayed exponent to get
\[
 \left|\frac{R_t-1}{t}\right|
 \le C(1+|\sigma|^2)e^{Ct_0|\sigma|^2},\qquad 0<t\le t_0.
\]
For sufficiently small $t_0$, the square of this bound is
$\rho$-integrable by Lemma~\ref{core:lem:score-moments}.
The limit $\Delta\rho/(8\rho)=(\Div\sigma+|\sigma|^2)/8$ is also in
$L^2(\rho)$. Since $\sqrt{R_t}+1\ge1$, twice the squared bound plus
twice the squared limit dominates the displayed error integrand.
Pointwise heat differentiation gives $(R_t-1)/t\to\Delta\rho/(4\rho)$
and $\sqrt{R_t}+1\to2$. Dominated convergence therefore makes the
squared error tend to zero.
\end{proof}

\subsection{Conditional moments and the score correction}\label{app:core:s3}

We next justify the score and diffusion expansions. Derivatives of a
Gaussian average can be written as conditional means and covariances
under the joint. These identities let us control the derivatives needed
for the comparison without repeatedly differentiating the unknown
balancing factor.

The conditional operator and log-scaling gradient are
\[
 T_\varepsilon g=\frac{P_\varepsilon(u_\varepsilon g)}
                       {P_\varepsilon u_\varepsilon},\qquad
 b_\varepsilon=\nabla\log u_\varepsilon.
\]
For a vector field $g=(g_1,\ldots,g_d)$, this means
$T_\varepsilon g=(T_\varepsilon g_1,\ldots,T_\varepsilon g_d)$.
We will use the moments of $Y-X$ to expand these conditional averages.

\subsubsection{Regularity and displacement}
To differentiate the marginal equation, we need finite, differentiable
Gaussian convolutions. To expand a conditional average, we also need
moments of the endpoint displacement $Y-X$. The next lemma obtains both
from the unit mass of the joint $p_t(x-y)\nu(\dd x)\nu(\dd y)$.
Writing the factor as a measure $\nu$ includes discrete observations.
\begin{lemma}[Gaussian regularity and displacement]\label{core:lem:gaussian-domain}
\label{core:lem:gaussian-displacement}
Let $\nu$ be a nonzero positive locally finite measure with
$\iint p_t(x-y)\nu(\dd x)\nu(\dd y)=1$. Then $w=P_{t/2}\nu$
has $\|w\|_2=1$. The convolution $P_t\nu=P_{t/2}w$ is positive
and smooth everywhere, with
$|\partial^\alpha P_t\nu(x)|\le\|\partial^\alpha p_{t/2}\|_2$.
For $(X,Y)$ with joint $p_t(x-y)\nu(\dd x)\nu(\dd y)$ and $D=Y-X$,
\begin{equation}\label{core:eq:displacement}
 \E e^{\lambda|D|^2/t}\le(1-\lambda)^{-d/2}\quad(0<\lambda<1),
 \qquad \E|D|^k=O(t^{k/2})
\end{equation}
for every fixed $k$. For $\nu=u_t\dd x$, the energy equals one.
Local finiteness follows from
$\nu(B_R)^2\inf_{x,y\in B_R}p_t(x-y)\le1$, so this case is included.
\end{lemma}
\begin{proof}
The Gaussian semigroup identity and Tonelli give
\[
 \|w\|_2^2
 =\iint\!\left[\int p_{t/2}(z-x)p_{t/2}(z-y)\dd z\right]
                         \nu(\dd x)\nu(\dd y)
 =\iint p_t(x-y)\nu(\dd x)\nu(\dd y)=1.
\]
For $s>t/2$, Tonelli also gives $P_s\nu=P_{s-t/2}w$.
Convolution with an $L^2$ Gaussian makes this finite everywhere.
In particular,
\[
 \partial^\alpha P_t\nu(x)
 =\int\partial^\alpha p_{t/2}(x-z)w(z)\dd z,\qquad
 |\partial^\alpha P_t\nu(x)|
 \le\|\partial^\alpha p_{t/2}\|_2\|w\|_2.
\]
Positivity follows from $p_t>0$ and $\nu\ne0$.

For the displacement, set $s=t/(1-\lambda)>t$. Completing the exponent gives
$p_t(z)e^{\lambda|z|^2/t}=(1-\lambda)^{-d/2}p_s(z)$. Hence
\[
 \begin{aligned}
 \E e^{\lambda|D|^2/t}
 &=(1-\lambda)^{-d/2}\|P_{s/2}\nu\|_2^2\\
 &=(1-\lambda)^{-d/2}\|P_{(s-t)/2}w\|_2^2
 \le(1-\lambda)^{-d/2}\|w\|_2^2.
 \end{aligned}
\]
Heat contraction acts on $w\in L^2$, not on the measure $\nu$.
Finally, $r^k\le C_{k,\lambda}e^{\lambda r^2}$ for $r\ge0$, so
$\E|D|^k\le C_{k,\lambda}t^{k/2}\E e^{\lambda|D|^2/t}=O(t^{k/2})$.
\end{proof}

\subsubsection{Differentiating a Gaussian average}
The kernel-weighted law of $Y$ given $x$ is
$p_t(x-y)\nu(\dd y)/P_t\nu(x)$. Differentiating in $x$ gives its mean.
Reweighting $\nu$ by $e^{\theta v}$ instead shows how a change in the
endpoint factor changes each conditional average.

\begin{lemma}[Differentiation of Gaussian conditional expectations]\label{core:lem:gaussian-response}
For a nonzero positive measure $\nu$, write
$K_{t,\nu}f(x)=P_t(f\nu)(x)/P_t\nu(x)$ for the conditional mean of
$f(Y)$ under the law above. When $\nu(\dd y)=H(y)\dd y$, this is
$K_{t,H}f(x)$ from Section~\ref{main:approximate-walks}.
For a perturbation $v$, write $\nu_\theta=e^{\theta v}\nu$.
Suppose $f,v$ have at most polynomial growth and
$P_{2t}\nu_\theta(x)$ is finite for $\theta$ in an open interval containing zero.
Then, on that interval,
\begin{equation}\label{core:eq:gaussian-response}
 \partial_\theta\log P_t\nu_\theta=K_{t,\nu_\theta}v,\qquad
 \partial_\theta K_{t,\nu_\theta}f
                  =\operatorname{Cov}_{K_{t,\nu_\theta}}(f,v).
\end{equation}
With $\theta=0$, Gaussian spatial differentiation gives
\begin{equation}\label{core:eq:gaussian-moments}
 \nabla\log P_t\nu(x)=\frac2t\bigl(K_{t,\nu}\operatorname{id}(x)-x\bigr),
 \qquad \operatorname{id}(y)=y.
\end{equation}
If these conditions hold along $H^{(r)}=He^{-rv/2}$, $0\le r\le1$, then
\begin{equation}\label{computation:eq:tilt}
 K_{t,He^{-v/2}}f-K_{t,H}f
 =-\tfrac12\int_0^1\operatorname{Cov}_{K_{t,He^{-rv/2}}}(f,v)\dd r.
\end{equation}
\end{lemma}
\begin{proof}
Let $Z_\theta=P_t\nu_\theta$. Differentiating the numerator and its
normalizer gives $\partial_\theta\log Z_\theta=K_{t,\nu_\theta}v$ and
\[
 \partial_\theta\frac{P_t(f\nu_\theta)}{Z_\theta}
 =\frac{P_t(fv\nu_\theta)Z_\theta
                  -P_t(f\nu_\theta)P_t(v\nu_\theta)}{Z_\theta^2}
 =\operatorname{Cov}_{K_{t,\nu_\theta}}(f,v).
\]
Since $\nabla_xp_t(x-y)=2(y-x)p_t(x-y)/t$,
\[
 \nabla\log P_t\nu(x)
 =\frac{\int 2(y-x)p_t(x-y)\nu(\dd y)}{tP_t\nu(x)}
 =\frac2t\bigl(K_{t,\nu}\operatorname{id}(x)-x\bigr),
 \qquad \operatorname{id}(y)=y.
\]
Here $K_{t,\nu}\operatorname{id}(x)=\E[Y\mid x]$ by the definition of
$K_{t,\nu}$. This proves \eqref{core:eq:gaussian-moments}.
Equation~\eqref{core:eq:gaussian-response}, applied to $H^{(r)}=He^{-rv/2}$,
gives $\frac{\dd}{\dd r}K_{t,H^{(r)}}f=-\tfrac12\Cov_{K_{t,H^{(r)}}}(f,v)$.
Integrating this identity over $r\in[0,1]$ proves
\eqref{computation:eq:tilt}.
To justify these differentiations, choose $a<b$ in the permitted
parameter interval and restrict $\theta$ to $[a,b]$.
For $x'$ in a fixed compact neighborhood of $x$,
$|x'-y|^2\ge\tfrac34|x-y|^2-3|x'-x|^2$.
The resulting Gaussian decay absorbs the polynomial factors, giving
\[
 |\partial_{x'}^\alpha p_t(x'-y)f(y)v(y)^k|e^{\theta v(y)}
 \le C p_{2t}(x-y)\{e^{av(y)}+e^{bv(y)}\}.
\]
Here $e^{\theta v}\le e^{av}+e^{bv}$, using the right endpoint when
$v\ge0$ and the left endpoint when $v<0$.
The bound has finite $\nu$ integral
$C[P_{2t}\nu_a(x)+P_{2t}\nu_b(x)]$ by hypothesis. Dominated
differentiation therefore applies to each numerator and normalizer.
\end{proof}

The covariance identity describes how changing a factor changes a
walk. To turn it into an error bound, we need the covariance's size.
Over a Gaussian step of size $\sqrt t$, both Lipschitz functions vary
by order $\sqrt t$, giving an order-$t$ covariance. The next lemma
makes this uniform when the factor has bounded log gradient.
As in Appendix~\ref{app:uniform}, $X_j=C_{\rm ub}^j$ requires bounded,
uniformly continuous derivatives through order $j$.

\begin{lemma}[Uniform Gaussian moments and covariance]\label{core:lem:uniform-gaussian}
Let $H>0$ be $C^1$ with $\|\nabla\log H\|_\infty\le M$.
Recall the conditional average $K_{t,H}f=P_t(Hf)/P_tH$.
For every fixed $r>0$ and sufficiently small $t$,
\[
 \sup_x K_{t,H}|Y-x|^r\le C_r t^{r/2},\qquad
 \|\operatorname{Cov}_{K_{t,H}}(f,g)\|_\infty
                         \le Ct\Lip(f)\Lip(g).
\]
The second bound holds for Lipschitz $f,g$. For fixed $f,g\in X_1$,
\begin{equation}\label{core:eq:uniform-covariance}
 t^{-1}\operatorname{Cov}_{K_{t,H}}(f,g)
       \longrightarrow\tfrac12\nabla f\cdot\nabla g
       \quad\text{uniformly in }x\text{ and such }H.
\end{equation}
\end{lemma}
\begin{proof}
Put $Y=x+\sqrt t\,Z$ and
$r_{t,x}(z)=H(x+\sqrt t\,z)/H(x)$. The density of $Z$ is
$p_1(z)r_{t,x}(z)/c_{t,x}$, where $c_{t,x}=\int p_1r_{t,x}$.
The log-gradient bound gives
$e^{-M\sqrt t|z|}\le r_{t,x}(z)\le e^{M\sqrt t|z|}$, so
\[
 \begin{aligned}
 \sup_x|c_{t,x}-1|
 &\le\int p_1(z)(e^{M\sqrt t|z|}-1)\dd z\\
 &\le M\sqrt t\int p_1(z)|z|e^{M\sqrt{t_0}|z|}\dd z=O(\sqrt t).
 \end{aligned}
\]
Thus $c_{t,x}\ge1/2$ for small $t$, uniformly in $x$ and $H$.
For every fixed $k\ge0$, the same domination gives
\[
 \sup_x\int |z|^k p_1(z)
      \left|\frac{r_{t,x}(z)}{c_{t,x}}-1\right|\dd z\longrightarrow0.
\]
Indeed, the absolute difference is at most
$2(|r_{t,x}-1|+|c_{t,x}-1|)$, and the Gaussian dominates
$|z|^ke^{M\sqrt{t_0}|z|}$. It follows that all fixed moments of $Z$
are uniformly bounded and that $\E Z\to0$, $\Cov(Z)\to I/2$
uniformly. Since $Y-x=\sqrt t\,Z$, the displacement bound is
\[
 \sup_xK_{t,H}|Y-x|^r=t^{r/2}\sup_x\E|Z|^r\le C_rt^{r/2}.
\]
Moreover,
\[
 \operatorname{Var}(f(Y))\le\E|f(Y)-f(x)|^2
                 \le\Lip(f)^2\E|Y-x|^2.
\]
Cauchy--Schwarz applied to the covariance now gives
$|\Cov(f(Y),g(Y))|\le Ct\Lip(f)\Lip(g)$.

For the limiting coefficient, apply the fundamental theorem of calculus:
\[
 \frac{f(x+\sqrt t\,Z)-f(x)}{\sqrt t}
 =\nabla f(x)\cdot Z+R_{f,t,x},\qquad
 R_{f,t,x}=\int_0^1[\nabla f(x+\theta\sqrt t\,Z)-\nabla f(x)]\cdot Z\dd\theta.
\]
Let $\omega_f$ be the modulus of continuity of $\nabla f$.
On $|Z|\le A$ the remainder is at most $|Z|\omega_f(\sqrt t A)$.
Everywhere it is at most $2\Lip(f)|Z|$. Split the squared expectation
between $|Z|\le A$ and its complement to get
\[
 \begin{aligned}
 \E|R_{f,t,x}|^2
 &\le\omega_f(\sqrt t A)^2\E|Z|^2
       +4\Lip(f)^2\E[|Z|^2\mathbf1_{\{|Z|>A\}}]\\
 &\le C\omega_f(\sqrt t A)^2
                  +\frac{4\Lip(f)^2}{A^2}\E|Z|^4.
 \end{aligned}
\]
Both moments are uniformly bounded, so taking the supremum in $x$
gives $C\omega_f(\sqrt t A)^2+C_f/A^2$.
The last bound uses the uniform fourth moment. Let $t\downarrow0$,
then $A\to\infty$, to obtain a uniform $L^2$ remainder tending to zero.
The same holds for $g$. Constants do not affect covariance, so
\[
 \begin{aligned}
 t^{-1}\Cov(f(Y),g(Y))
 &=\Cov(\nabla f(x)\cdot Z+R_{f,t,x},
                    \nabla g(x)\cdot Z+R_{g,t,x})\\
 &=\nabla f(x)^\top\Cov(Z)\nabla g(x)+o(1)
 \longrightarrow\tfrac12\nabla f(x)\cdot\nabla g(x).
 \end{aligned}
\]
Cauchy--Schwarz bounds each term containing a remainder. All limits are
uniform in $x$ and in $H$ with the stated log-gradient bound.
\end{proof}

\subsubsection{The conditional score}
Differentiating $u_\varepsilon P_\varepsilon u_\varepsilon=\rho$
gives an equation for $b_\varepsilon=\nabla\log u_\varepsilon$. One copy of this
gradient is evaluated at the starting point and the other is averaged
under $T_\varepsilon$. Gaussian positivity makes the resulting equation
stably invertible in $L^2(\rho)$.

\begin{lemma}[The score equation and its invertibility]\label{core:lem:conditional-score}
Under the \hyperref[main:regularity-base]{base assumption},
$T_\varepsilon$ is positive semidefinite, self-adjoint and Markov on
$L^2(\rho)$, with $\|(I+T_\varepsilon)^{-1}\|_{2\to2}\le1$ and
\begin{equation}\label{core:eq:score-identity}
 (I+T_\varepsilon)b_\varepsilon=\sigma.
\end{equation}
For $2\le q<\infty$,
\[
 \|b_\varepsilon\|_{L^q(\rho)}\le C_q\|\sigma\|_{L^q(\rho)},
 \qquad C_q<\infty.
\]
Moreover
\begin{equation}\label{core:eq:score-resolvent}
 e_\varepsilon:=b_\varepsilon-\sigma/2
 =-\tfrac12(I+T_\varepsilon)^{-1}(T_\varepsilon-I)\sigma.
\end{equation}
\end{lemma}
\begin{proof}
Take $(X,Y)\sim\pi_\varepsilon$ with density
$u_\varepsilon(x)p_\varepsilon(x-y)u_\varepsilon(y)$. Lemma~\ref{core:lem:gaussian-domain}, applied with
$\nu=u_\varepsilon\dd x$, makes $P_\varepsilon u_\varepsilon$ smooth and positive everywhere,
so $u_\varepsilon=\rho/P_\varepsilon u_\varepsilon$ has a differentiable
representative. The Gaussian derivatives are integrable locally by the
same lemma.
The same lemma gives $P_{2\varepsilon}u_\varepsilon<\infty$ everywhere,
so \eqref{core:eq:gaussian-moments} applies to this endpoint measure:
\[
 b_\varepsilon=\nabla\log\rho-\nabla\log P_\varepsilon u_\varepsilon
              =\sigma-\tfrac2\varepsilon\E[Y-X\mid X].
\]
To see that $b_\varepsilon\in L^2(\rho)$, conditional Jensen gives
\[
 \|\E[Y-X\mid X]\|_{L^2(\rho)}^2
 \le\E|Y-X|^2=O(\varepsilon),\qquad
 \|b_\varepsilon\|_2
 \le\|\sigma\|_2+\tfrac2\varepsilon(\E|Y-X|^2)^{1/2}<\infty.
\]
Lemma~\ref{core:lem:gaussian-displacement}, with $k=2$, gives the bound
$\E|Y-X|^2=O(\varepsilon)$. Lemma~\ref{core:lem:score-moments} gives
$\sigma\in L^2(\rho)$.
Use the cutoffs $\chi_R$ defined in Lemma~\ref{core:lem:cutoff}.
Since $\nabla_xp_\varepsilon(x-y)=-\nabla_yp_\varepsilon(x-y)$,
compactly supported integration by parts gives
\begin{equation}\label{core:eq:gaussian-cutoff}
 \nabla_xP_\varepsilon(\chi_Ru_\varepsilon)
 =P_\varepsilon(\chi_R\nabla u_\varepsilon)
                         +P_\varepsilon(u_\varepsilon\nabla\chi_R).
\end{equation}
Divide \eqref{core:eq:gaussian-cutoff} by $P_\varepsilon u_\varepsilon(x)$.
By the definition of $T_\varepsilon$, its two right-hand terms are
\[
 \frac{P_\varepsilon(\chi_R\nabla u_\varepsilon)}{P_\varepsilon u_\varepsilon}
   =T_\varepsilon(\chi_Rb_\varepsilon),\qquad
 \frac{P_\varepsilon(u_\varepsilon\nabla\chi_R)}{P_\varepsilon u_\varepsilon}
   =T_\varepsilon(\nabla\chi_R).
\]
Differentiating the Gaussian on the left therefore gives the exact identity
\[
 \tfrac2\varepsilon\E[(Y-X)\chi_R(Y)\mid X]
 =T_\varepsilon(\chi_Rb_\varepsilon)(X)
       +T_\varepsilon(\nabla\chi_R)(X),
\]
with $|T_\varepsilon(\nabla\chi_R)|\le\|\nabla\chi\|_\infty/R$.
Both conditional terms converge in $L^1(\rho)$. For example,
\[
 \|\E[(1-\chi_R(Y))(Y-X)\mid X]\|_{L^1(\rho)}
 \le\E[(1-\chi_R(Y))|Y-X|]\longrightarrow0.
\]
For the other term, $Y\sim\rho$ and conditional Jensen give
\[
 \|T_\varepsilon((1-\chi_R)b_\varepsilon)\|_{L^1(\rho)}
 \le\E_\rho[(1-\chi_R)|b_\varepsilon|]\longrightarrow0.
\]
Taking the $L^1(\rho)$ limit, then using
\eqref{core:eq:gaussian-moments} for the left-hand side, yields
\[
 T_\varepsilon b_\varepsilon
 =\tfrac2\varepsilon\E[Y-X\mid X]
 =\nabla\log P_\varepsilon u_\varepsilon.
\]
Since $\rho=u_\varepsilon P_\varepsilon u_\varepsilon$, this gives
\[
 \sigma=\nabla\log\rho=b_\varepsilon+\nabla\log P_\varepsilon u_\varepsilon
       =b_\varepsilon+T_\varepsilon b_\varepsilon,
\]
proving \eqref{core:eq:score-identity}. Since $Y\sim\rho$, conditional
Jensen gives $\|T_\varepsilon g\|_2^2\le\E|g(Y)|^2=\|g\|_2^2$,
and $T_\varepsilon1=1$. Symmetry of the joint gives self-adjointness.
For bounded $g$, the Gaussian semigroup identity gives
\[
 \langle g,T_\varepsilon g\rangle_\rho
 =\int(u_\varepsilon g)P_\varepsilon(u_\varepsilon g)\dd x
 =\|P_{\varepsilon/2}(u_\varepsilon g)\|_2^2\ge0.
\]
Contraction extends this inequality by density to every $g\in L^2(\rho)$.
Thus $0\le T_\varepsilon\le I$, and the spectral theorem gives
$\|(I+T_\varepsilon)^{-1}\|_{2\to2}\le1$.
The Markov property also gives $\|T_\varepsilon\|_{\infty\to\infty}\le1$.
For $2<q<\infty$, apply the Riesz--Thorin theorem
\cite[Chapter V, Section 1]{SW71} to $I-T_\varepsilon$.
The endpoint bounds are $\|I-T_\varepsilon\|_{2\to2}\le1$ and
$\|I-T_\varepsilon\|_{\infty\to\infty}\le2$.
The interpolation parameter $\theta=1-2/q$ gives
\[
 \frac1q=\frac{1-\theta}{2}+\frac\theta\infty,\qquad
 \|I-T_\varepsilon\|_{q\to q}
 \le1^{1-\theta}2^\theta=2^{1-2/q}.
\]
Dividing by two gives the bound below, also valid at $q=2$.
The Neumann series then yields
\[
 \|(I-T_\varepsilon)/2\|_{q\to q}\le2^{-2/q}<1,\qquad
 (I+T_\varepsilon)^{-1}
 =\tfrac12\sum_{j=0}^\infty[(I-T_\varepsilon)/2]^j.
\]
The series norm is at most $[2(1-2^{-2/q})]^{-1}$. Applied to
$\sigma\in L^q(\rho)$, its solution agrees with the unique $L^2$ solution,
proving the moment bound. Finally, \eqref{core:eq:score-identity} gives
\[
 (I+T_\varepsilon)(b_\varepsilon-\sigma/2)
 =\sigma-\tfrac12(\sigma+T_\varepsilon\sigma)
 =-\tfrac12(T_\varepsilon-I)\sigma.
\]
Applying $(I+T_\varepsilon)^{-1}$ proves
\eqref{core:eq:score-resolvent}, the identity used below for the score expansion.
\end{proof}

\subsubsection{Conditional expansion}
To read the score correction from the preceding identity, we need to
know how much one conditional step changes a function. We therefore
expand $T_tg-g$ and $K_{t,\rho}g-g$ to first order. Both averages have the form
$K_tg=P_t(H_tg)/P_tH_t$, with $H_t=u_t$ or $H_t=\rho$.
We first expand this quotient for a general factor $H_t$, then make
those two substitutions.

\begin{lemma}[Gaussian conditional generator]\label{core:lem:conditional-taylor}
Let $K_tg=P_t(H_tg)/P_tH_t$ with $H_t>0$ of class $C^1$, and put
$\beta_t=\nabla\log H_t$. For $X\sim\rho$, $Y\mid X\sim K_t$ and
$D=Y-X$, suppose
\[
 \E|D|^6=O(t^3),\quad \sup_{t\le t_0}\E|\beta_t(Y)|^4<\infty,
 \quad K_t\beta_t\longrightarrow\beta\quad\text{in }L^2(\rho).
\]
Assume the Gaussian transform is locally finite, as in
Lemma~\ref{core:lem:gaussian-domain}. If $g\in C^2$ has bounded first
and second derivatives, then
\[
 (K_tg-g)/t\longrightarrow\Delta g/4+\beta\cdot\nabla g/2
                       \quad\text{in }L^2(\rho).
\]
Alternatively, if $\beta_t\to\beta$ in $X_0$, the same limit holds
uniformly for $g\in X_2$, without the joint $L^p(\rho)$ hypotheses above.
\end{lemma}
\begin{proof}
We calculate the first two conditional moments of the displacement,
then insert them into Taylor's formula for $g$. The remaining estimates
control the discarded Taylor term in the stated norm.
Hold $X=x$ fixed and integrate the compactly supported derivative
$\partial_{y_i}[p_t(x-y)\chi_R(y)H_t(y)\psi(y)]$ over $y$.
Using $\partial_{y_i}p_t(x-y)=-2(y_i-x_i)p_t(x-y)/t$ and dividing by
$P_tH_t(x)$ gives
\[
 \begin{aligned}
 \E[D_i\chi_R(Y)\psi(Y)\mid X]
 =\tfrac t2\E[&\chi_R(Y)(\partial_i\psi+\beta_{t,i}\psi)(Y)\\
              &+(\partial_i\chi_R(Y))\psi(Y)\mid X].
 \end{aligned}
\]
For $\psi=1$ or $\psi(y)=y_j-X_j$, the boundary term is at most
$C(1+\E|D|)/R$ in $L^1(\rho)$. The other terms converge there by
conditional dominated convergence and the stated moments.
Letting $R\to\infty$ with these two choices yields
\begin{equation}\label{core:eq:conditional-moments}
 \frac{\E[D\mid X]}t=\tfrac12K_t\beta_t,\qquad
 \frac{\E[D_iD_j\mid X]}t
 =\tfrac12\delta_{ij}+\tfrac12\E[D_j\beta_{t,i}(Y)\mid X].
\end{equation}
Conditional Jensen removes the conditional expectation from the squared
norm. Cauchy--Schwarz then applies to the two squared factors:
\[
 \begin{aligned}
 \|\E[D_j\beta_{t,i}(Y)\mid X]\|_2^2
 &\le\E[|D_j|^2|\beta_{t,i}(Y)|^2]\\
 &\le(\E|D_j|^4)^{1/2}(\E|\beta_{t,i}(Y)|^4)^{1/2}=O(t).
 \end{aligned}
\]
Thus the covariance remainder is $O(\sqrt t)$ in $L^2(\rho)$.
The fourth moments appear because Cauchy--Schwarz squares $|D_j|^2$
and $|\beta_{t,i}(Y)|^2$.
Now Taylor-expand the function being averaged, $g(Y)=g(X+D)$:
\[
 \begin{gathered}
 g(X+D)-g(X)=\nabla g(X)\cdot D
        +\tfrac12D^\top D^2g(X)D+\mathcal R_g(X,D),\\
 \mathcal R_g(X,D)=\int_0^1(1-s)
       D^\top[D^2g(X+sD)-D^2g(X)]D\dd s.
 \end{gathered}
\]
Taking the conditional expectation and dividing by $t$ gives
\[
 \frac{K_tg-g}{t}
 =\nabla g\cdot\frac{\E[D\mid X]}t
 +\frac12\sum_{i,j}\partial_{ij}g\,\frac{\E[D_iD_j\mid X]}t
 +\frac{\E[\mathcal R_g(X,D)\mid X]}t.
\]
The moment identities \eqref{core:eq:conditional-moments} make the first
two terms tend to $\beta\cdot\nabla g/2$ and $\Delta g/4$.
It remains to show that the last term tends to zero in $L^2(\rho)$.
Write
\[
 \omega(X,D)=\int_0^1(1-s)
               \|D^2g(X+sD)-D^2g(X)\|\dd s,
 \qquad |\mathcal R_g(X,D)|\le|D|^2\omega(X,D).
\]
This $\omega$ is bounded and tends to zero in probability, by continuity
of $D^2g$ on compact sets, tightness of $X$, and $D\to0$.
The sixth moment gives
\[
 \E\left[(|D|^4/t^2)^{3/2}\right]=\E|D|^6/t^3=O(1).
\]
Thus $|D|^4/t^2$ is uniformly integrable. Since $\omega$ is bounded and
tends to zero in probability, conditional Jensen gives
\[
 t^{-2}\|\E[|D|^2\omega\mid X]\|_2^2
 \le\E[(|D|^4/t^2)\omega^2]\longrightarrow0.
\]

In the uniform case, $\|\beta_t\|_\infty\le M$ gives
$H_t(y)\le H_t(x)e^{M|y-x|}$. Gaussian domination therefore passes the
cutoff identity to the limit at each $x$, proving
\eqref{core:eq:conditional-moments} pointwise.
Lemma~\ref{core:lem:uniform-gaussian} supplies the moments uniformly in $x$. Uniform convergence of $\beta_t$ to the
uniformly continuous $\beta$ gives $K_t\beta_t\to\beta$ uniformly.
The covariance-moment remainder is bounded by
$\|\beta_t\|_\infty K_t|D|=O(\sqrt t)$.
Let $\omega_g$ be a modulus of continuity for $D^2g$. On
$|D|\le\delta$, the Taylor remainder is bounded by
$\omega_g(\delta)|D|^2$. On its complement,
\[
 K_t(|D|^2\mathbf1_{\{|D|>\delta\}})
          \le\delta^{-2}K_t|D|^4\le Ct^2/\delta^2.
\]
Together these estimates give
\[
 t^{-1}\sup_xK_t|\mathcal R_g|
                  \le C\omega_g(\delta)+Ct/\delta^2.
\]
Let $t\downarrow0$, then $\delta\downarrow0$, for the uniform remainder.
\end{proof}

We can now substitute the two endpoint factors. For self-EOT the factor's
log gradient tends to $\sigma/2$, whereas for KDE it is $\sigma$.
The next corollary verifies the hypotheses and records both limits.

\begin{corollary}[Infinitesimal generators of the self-EOT and KDE walks]\label{core:lem:conditional-moments}
\label{core:lem:kde-score}
Under the \hyperref[main:regularity-base]{base assumption}, $T_t\to I$ and
$(I+T_t)^{-1}\to I/2$ strongly on $L^2(\rho)$. For $g\in C^2$ with
bounded first and second derivatives,
\begin{equation}\label{core:eq:generator}
 (T_tg-g)/t\longrightarrow \mathcal Lg=\tfrac14(\Delta g+\sigma\cdot\nabla g)
                       \quad\text{in }L^2(\rho).
\end{equation}
For $K_{t,\rho}g=P_t(\rho g)/P_t\rho$ under the same hypotheses,
\[
 (K_{t,\rho}g-g)/t\longrightarrow\Delta g/4+\sigma\cdot\nabla g/2.
\]
Under the \hyperref[main:regularity-score]{strong assumption}, both generator
limits apply componentwise to $g=\sigma$.
\end{corollary}
\begin{proof}
For EOT take $H_t=u_t$. Lemmas~\ref{core:lem:gaussian-displacement}
and~\ref{core:lem:conditional-score} give the displacement moments
and the uniform fourth moment of $b_t(Y)$, since $Y\sim\rho$.
For bounded Lipschitz $g$, conditional Jensen gives
\[
 \begin{aligned}
 \|(T_t-I)g\|_2^2
 &=\E|\E[g(Y)-g(X)\mid X]|^2\\
 &\le\E|g(Y)-g(X)|^2
 \le\Lip(g)^2\E|Y-X|^2\longrightarrow0.
 \end{aligned}
\]
To extend this to $f\in L^2(\rho)$, approximate $f$ by such a $g$ and use
$\|(T_t-I)f\|_2\le2\|f-g\|_2+\|(T_t-I)g\|_2$.
First let $t\downarrow0$, then $\|f-g\|_2\downarrow0$.
Then \eqref{core:eq:score-resolvent} gives $b_t\to\sigma/2$,
so $T_tb_t\to\sigma/2$. Also
\[
 (I+T_t)^{-1}-I/2=\tfrac12(I+T_t)^{-1}(I-T_t)\longrightarrow0
\]
strongly. The lemma applies with $\beta=\sigma/2$.

For KDE take $H_t=\rho$. The lower bound
\eqref{core:eq:gaussian-ratio} gives $P_t\rho/\rho\ge c_t$,
where $c_t=(1+Lt/2)^{-d/2}$. Its joint law is therefore dominated by
\begin{equation}\label{core:eq:kde-joint-domination}
 \rho(x)K_{t,\rho}(x,\dd y)\dd x
 \le c_t^{-1}p_t(x-y)\rho(y)\dd x\dd y.
\end{equation}
Thus $\E|Y-X|^r=O(t^{r/2})$ for every fixed $r$, and
$\operatorname{Law}(Y)\le c_t^{-1}\rho\dd y$ supplies the score fourth
moment. Lipschitz continuity of $\sigma$ gives
$\|K_{t,\rho}\sigma-\sigma\|_2^2\le L^2\E|Y-X|^2\to0$.
The lemma applies with $\beta=\sigma$. Finally differentiation gives
$\nabla\log P_t\rho=K_{t,\rho}\sigma$. The derivatives $D\sigma,D^2\sigma$ are bounded
by the \hyperref[main:regularity-score]{strong assumption}.
\end{proof}
\par\Needspace{4\baselineskip}\section{Bounds for Gaussian updates}\label{tech:updates}
For a fixed number of Gaussian updates, we must turn coefficient
cancellation into an error bound relative to exact balancing. 

Retain $h=\sqrt\rho$, $b=\nabla\log h$, $a=\Delta h/h$ and
$X_s=C_{\rm ub}^s$. Recall the two operators used in the proof of
Proposition~\ref{extensions:prop:midpoint-second},
\[
 P_t^hv=h^{-1}P_t(hv),\qquad
 L_hv=h^{-1}\Delta(hv)=\Delta v+2b\cdot\nabla v+av.
\]
The relative heat generator is $L_h/4$.

\subsection{Uniform stability of the marginal equation}\label{uniform:sec:generator}

A proposed factor $he^z$ has relative marginal
$e^zP_t^h(e^z)$. Its logarithmic error is therefore
\begin{equation}\label{main:psi}
 \Psi_t(z):=z+\log P_t^h(e^z)
   =\log\frac{(he^z)P_t(he^z)}\rho,
 \qquad \Psi_t(\phi_t)=0,\qquad \Psi_0(z)=2z.
\end{equation}
At $t=0$ the log marginal error is exactly twice the log scaling
error. As $t\downarrow0$, Gaussian averaging converges to the identity
on each fixed function, but we need an estimate uniform over the possible
errors. We therefore compare the derivative $D\Psi_t(0)$ with $I+P_t$.
The latter has a uniformly bounded inverse, and the two operators differ
by only $O(\sqrt t)$ in operator norm.

\begin{lemma}[Uniform operator estimates]\label{uniform:lem:uniform-operators}
If $b=\nabla\log h\in X_s$, then for sufficiently small $t$,
\[
 \norm{P_t^h-P_t}_{X_s\to X_s}\le C\sqrt t,
 \qquad \inf P_t^h1\ge1-C\sqrt t.
\]
The operators $P_t^h$ are uniformly bounded and strongly continuous at
zero on $X_s$. Write $K_t^h u=P_t^h u/P_t^h1=K_{t,h}u$.
The derivative $A_t=D\Psi_t(0)=I+K_t^h$ of \eqref{main:psi} at zero
has a uniformly bounded inverse on $X_s$, and $A_t^{-1}\to I/2$
strongly. For $\|\phi\|_{X_s},\|\psi\|_{X_s}\le R$,
\[
 \norm{D\Psi_t(\phi)-D\Psi_t(\psi)}_{X_s\to X_s}
                       \le C_R\norm{\phi-\psi}_{X_s}.
\]
\end{lemma}
\label{app:uniform-operator-proof}
\begin{proof}
The weight changes Gaussian convolution only through
$r_z(x)=h(x+z)/h(x)$. Its logarithm satisfies
\[
 \ell_z(x)=\int_0^1b(x+\theta z)\cdot z\dd\theta,\qquad
 \partial^\alpha\ell_z(x)
 =\int_0^1\partial^\alpha b(x+\theta z)\cdot z\dd\theta
                      \quad(|\alpha|\le s).
\]
Thus $\|\ell_z\|_{X_s}\le\|b\|_{X_s}|z|$ and $r_z\le e^{M|z|}$,
where $M=\|b\|_\infty$. Each derivative of $r_z=e^{\ell_z}$ is $r_z$
times a sum of products of derivatives of $\ell_z$. The chain and product
rules give
\[
 \|r_z-1\|_{X_s}\le C|z|(1+|z|^s)e^{M|z|}.
\]
Since $(P_t^h-P_t)v(x)=\int p_t(z)(r_z(x)-1)v(x+z)\dd z$,
\[
 \|(P_t^h-P_t)v\|_{X_s}
 \le C\|v\|_{X_s}\int p_t(z)|z|(1+|z|^s)e^{M|z|}\dd z
 \le C\sqrt t\,\|v\|_{X_s}.
\]
The last bound follows by $z=\sqrt t\,y$ and Gaussian integrability.
Taking $v=1$ gives $P_t^h1=1+O_{X_s}(\sqrt t)$ and its lower bound.
For a fixed $v\in X_s$, ordinary heat averaging converges to $v$ in
$X_s$ because its derivatives are uniformly continuous. Hence
\[
 \|P_t^hv-v\|_{X_s}
 \le C\sqrt t\,\|v\|_{X_s}+\|P_tv-v\|_{X_s}\longrightarrow0.
\]
Division by $P_t^h1$ also gives
\[
 K_t^h-P_t
 =\frac{P_t^h-P_t}{P_t^h1}
       +\left(\frac1{P_t^h1}-1\right)P_t
 =O_{X_s\to X_s}(\sqrt t).
\]

To invert $I+K_t^h$, we first invert $I+P_t$, then treat $K_t^h-P_t$
as a small perturbation. For ordinary heat, Fourier inversion
\cite[Chapter I]{SW71} gives
\[
 (I+P_t)^{-1}=I-\kappa_t*,\qquad
 \widehat{\kappa}_1(\xi)=\frac1{1+e^{|\xi|^2/4}},\qquad
 \kappa_t(x)=t^{-d/2}\kappa_1(x/\sqrt t).
\]
Here $\widehat{\kappa}_1$ is Schwartz, so $\kappa_1\in L^1$ and
$\|\kappa_t\|_1=\|\kappa_1\|_1$. The multiplier identity gives
$\kappa_t+p_t*\kappa_t=p_t$, verifying the inverse also on bounded functions.
Convolution commutes with derivatives, so the inverse norm on every
$X_s$ is at most $B=1+\|\kappa_1\|_1$.
Now factor
\[
 A_t=(I+P_t)(I+E_t),\qquad
 E_t=(I+P_t)^{-1}(K_t^h-P_t),\qquad \|E_t\|\le BC\sqrt t.
\]
For small $t$, $\|E_t\|\le1/2$. The Neumann series gives
$A_t^{-1}=(I+E_t)^{-1}(I+P_t)^{-1}$ with norm at most $2B$.
For fixed $v\in X_s$,
$(A_t^{-1}-I/2)v=\tfrac12A_t^{-1}(I-K_t^h)v\to0$.

Finally,
\[
 D\Psi_t(\phi)v=v+\frac{P_t^h(e^\phi v)}{P_t^h(e^\phi)}.
\]
Put $d_\phi=P_t^h(e^\phi)$. On $\|\phi\|_{X_s}\le R$, the
uniform heat bound and product rule give
\[
 d_\phi\ge e^{-R}\inf P_t^h1,\qquad
 \|d_\phi^{-1}\|_{X_s}+\|e^\phi\|_{X_s}\le C_R,\qquad
 \|e^\phi-e^\psi\|_{X_s}\le C_R\|\phi-\psi\|_{X_s}.
\]
Subtract the two quotients before estimating them:
\[
 (D\Psi_t(\phi)-D\Psi_t(\psi))v
 =\frac{P_t^h((e^\phi-e^\psi)v)}{d_\phi}
  +\frac{P_t^h(e^\psi v)(d_\psi-d_\phi)}{d_\phi d_\psi}.
\]
Since $d_\psi-d_\phi=P_t^h(e^\psi-e^\phi)$, both terms are bounded
in $X_s$ by $C_R\|\phi-\psi\|_{X_s}\|v\|_{X_s}$. Taking the
supremum over $\|v\|_{X_s}\le1$ gives the stated operator bound.
\end{proof}

We next estimate how far $h$ is from being balanced. Its relative
marginal is $P_t^h1$, so the heat expansion at the constant input
will determine the initial error for the contraction argument.

\begin{lemma}[Generator identity]\label{uniform:lem:duhamel}
Let $h>0$ be $C^2$, with $\int h^2=1$, and assume
\begin{equation}\label{uniform:eq:generator-hypotheses}
 b:=\nabla\log h\in X_s,\qquad a:=\Delta h/h\in X_s.
\end{equation}
For $u\in X_{s+2}$ put
$L_hu=\Delta u+2b\cdot\nabla u+a u$. Then
\begin{equation}\label{uniform:eq:duhamel}
 P_\varepsilon^h u-u=\frac14\int_0^\varepsilon P_t^h(L_hu)\dd t,
 \qquad
 \frac{P_\varepsilon^h u-u}{\varepsilon}\longrightarrow\frac14L_hu
 \quad\text{in }X_s.
\end{equation}
For $u=1$, $L_h1=a$. For fixed $w\in X_s$ and $r_t=o_{X_s}(t)$,
\begin{equation}\label{uniform:eq:linear-heat-log}
 \log P_t^h(e^{tw+r_t})=t(w+a/4)+o_{X_s}(t).
\end{equation}
\end{lemma}
\begin{proof}
The product rule gives
\[
 \Delta(hu)=h\Delta u+2\nabla h\cdot\nabla u+u\Delta h=hL_hu.
\]
Both $u$ and $L_hu$ are bounded, while $h\in L^2$.
Thus $hu,\Delta(hu)\in L^2$, so $hu\in H^2$, the $L^2$ domain of the
heat generator. Apply the standard semigroup identity
\cite[Lemma II.1.3(iv) and Section II.2.13]{EN00} to this function:
\[
 P_\varepsilon(hu)-hu
 =\tfrac14\int_0^\varepsilon P_t\Delta(hu)\dd t
 =\tfrac14\int_0^\varepsilon P_t(hL_hu)\dd t.
\]
Dividing by $h$ gives \eqref{uniform:eq:duhamel} almost everywhere.
Both sides are continuous by Lemma~\ref{uniform:lem:uniform-operators},
so the equality holds everywhere. Its right-hand side is an $X_s$ integral by
Lemma~\ref{uniform:lem:uniform-operators}, since $L_hu\in X_s$.
Strong continuity on this fixed input gives
\[
 \left\|\frac{P_\varepsilon^hu-u}{\varepsilon}-\frac14L_hu\right\|_{X_s}
 \le\frac1{4\varepsilon}\int_0^\varepsilon
                     \|P_t^hL_hu-L_hu\|_{X_s}\dd t\longrightarrow0.
\]
For \eqref{uniform:eq:linear-heat-log}, the Banach-algebra expansion
$e^{tw+r_t}=1+tw+o_{X_s}(t)$ gives
\[
 P_t^h(e^{tw+r_t})=P_t^h1+tP_t^hw+o_{X_s}(t)
                =1+t(a/4+w)+o_{X_s}(t).
\]
Taking the logarithm near one proves the claim.
\end{proof}

\begin{theorem}[Marginal error controls the log scaling in \(X_s\)]\label{uniform:thm:generator}
Assume \eqref{uniform:eq:generator-hypotheses} and finite second moment for $h^2$.
For sufficiently small $t>0$, the marginal equation has a unique bounded
solution $\phi_t\in X_s$, with $\|\phi_t\|_{X_s}=O(t)$.
There are fixed $R,M>0$ such that every $\|z\|_{X_s}\le R$ satisfies
\begin{equation}\label{uniform:eq:residual-transfer}
 \|z-\phi_t\|_{X_s}\le2M\|\Psi_t(z)\|_{X_s}.
\end{equation}
In particular, $\phi_t=-ta/8+o_{X_s}(t)$ and the actual potential obeys
\[
 \|f_t+td\log(\pi t)/4+t\log h+t^2a/8\|_{X_s}=o(t^2).
\]
\end{theorem}
\begin{proof}
We correct a proposed log factor by subtracting a linear inverse applied
to its marginal error. The derivative of this correction map vanishes at
zero, so it contracts on a small ball. Its fixed point solves the
marginal equation. The same contraction then bounds the distance from
any nearby proposal to that solution.

Recall $\Psi_t$ from \eqref{main:psi} and its derivative
$A_t=D\Psi_t(0)=I+K_t^h$.
Lemma~\ref{uniform:lem:uniform-operators} bounds $A_t^{-1}$ uniformly
by $M$ and makes $D\Psi_t$ uniformly Lipschitz, with constant $C_1$,
on a fixed unit ball.
For $N_t(z)=z-A_t^{-1}\Psi_t(z)$,
\[
 DN_t(z)=A_t^{-1}\{D\Psi_t(0)-D\Psi_t(z)\},\qquad
 \|DN_t(z)\|\le MC_1\|z\|_{X_s}.
\]
Choose $R\le1$ with $MC_1R\le1/4$. To check that $N_t$ preserves this
ball, use Lemma~\ref{uniform:lem:duhamel} at $1$ to obtain
\[
 \Psi_t(0)=\log P_t^h1=ta/4+o_{X_s}(t),\qquad
 \|N_t(0)\|_{X_s}=O(t).
\]
For small $t$, $\|N_t(0)\|_{X_s}\le3R/4$, and hence
$\|N_t(z)\|_{X_s}\le3R/4+\|z\|_{X_s}/4\le R$ on the ball.
The contraction theorem gives its fixed point and
$\|\phi_t\|\le\|N_t(0)\|+\|\phi_t\|/4=O(t)$.
For any proposed log factor $z$ in the same ball,
\[
 \|z-\phi_t\|\le\|N_t(z)-N_t(\phi_t)\|+\|z-N_t(z)\|
 \le\tfrac14\|z-\phi_t\|+M\|\Psi_t(z)\|.
\]
Rearrange to obtain \eqref{uniform:eq:residual-transfer}.

To identify the coefficient, test $z=-ta/8$ in
\eqref{uniform:eq:linear-heat-log}:
\[
 \Psi_t(-ta/8)=t(-a/8-a/8+a/4)+o_{X_s}(t)=o_{X_s}(t).
\]
The same residual bound gives $\phi_t=-ta/8+o_{X_s}(t)$.
Multiplication by $t$ gives the potential error.
The equation is exactly $(he^{\phi_t})P_t(he^{\phi_t})=\rho$.
Thus the positive Gibbs joint $\pi_t$ has the required marginals.
Bounded score gives $|\log\rho(x)|\le C(1+|x|)$. Since $\phi_t$ is
bounded, the potential is integrable. The cost is integrable under $\rho\otimes\rho$ by the second moment
assumption. The standard Gibbs characterization
\cite[Theorem 4.2]{Nutz} therefore identifies this marginal solution
with the unique EOT optimizer. Its symmetric potential is unique as
well: the opposite additive constants allowed for two endpoint
potentials must coincide in the symmetric pair. Any other bounded
solution gives the same potential, and continuity upgrades equality
$\rho$-almost everywhere to equality everywhere.
\end{proof}

The bound \eqref{uniform:eq:residual-transfer} is the uniform analogue
of Lemma~\ref{core:lem:heat-energy}. We will apply it to the log factors
of the actual Gaussian updates.

These hypotheses can be checked directly from the input score. If
$\sigma=2b\in X_{s+1}$, then
$a=\Div b+|b|^2\in X_s$, as required by
\eqref{uniform:eq:generator-hypotheses}.
We will also use boundedness of $h$ when applying the heat identity with
weight $\rho=h^2$. It follows from bounded $b$ and $\int h^2=1$:
\[
 h(x+z)\ge h(x)e^{-\|b\|_\infty|z|},\qquad
 1\ge h(x)^2\int_{|z|\le1}e^{-2\|b\|_\infty|z|}\dd z.
\]
The last integral is a fixed positive constant, so $\|h\|_\infty<\infty$.

\subsection{Stabilization of the correction coefficients}\label{app:explicit-potential}
The recursion \eqref{uniform:eq:coefficient-recursion} already constructs
the unique marginal correction in the main text. What remains is to
show that the actual update selects these same coefficients, one
additional degree at a time.

All calculations in this subsection discard degrees $m$ and higher.
Conjugating the heat polynomial by $h$ gives the notation
\[
 \begin{gathered}
 C(t)=\sum_{n=1}^{m-1}t^nc_n,\qquad
 L_h=\mathcal D+a,\quad\mathcal D=\Delta+2b\cdot\nabla,\\
 h^{-1}\mathsf H_t(hg)=\sum_{k=0}^{m-1}\frac{t^k}{4^kk!}L_h^kg
                  =e^{tL_h/4}g\pmod{t^m}.
 \end{gathered}
\]
Thus the exponential denotes its finite polynomial here. Products,
exponentials of $C$, and logarithms are truncated in the same way.

\begin{lemma}[Odd powers and stabilization of the expansion coefficients]\label{uniform:lem:finite-algebra}
Let $m\ge2$ and $a,b\in C^{2m-2}(\mathbb R^d)$. The recursion selects
the unique coefficients satisfying
\begin{equation}\label{uniform:eq:formal-marginal}
 e^{C(t)}e^{tL_h/4}(e^{C(t)})=1\pmod{t^m}.
\end{equation}
They obey $C(-t)=-C(t)$, and the formal updates satisfy
$z_j-C=O(t^{\min(j,m)})$ for $j\ge1$.
\end{lemma}
\begin{proof}
The coefficient construction and uniqueness follow from
\eqref{uniform:eq:coefficient-recursion}. The finite symmetry proof
following Corollary~\ref{main:potential-series} also gives
$C(-t)=-C(t)$. Conjugating its heat polynomial by $h$ gives precisely
\eqref{uniform:eq:formal-marginal}. We need only prove stabilization
under the updates.

For finite series with zero constant term and
$A-B=t^jv+O(t^{j+1})$, the leading difference survives each operation:
\[
 \begin{gathered}
 e^A-e^B=t^jv+O(t^{j+1}),\qquad
 e^{tL_h/4}(e^A-e^B)=t^jv+O(t^{j+1}),\\
 \log\bigl(e^{tL_h/4}e^A\bigr)
   -\log\bigl(e^{tL_h/4}e^B\bigr)=t^jv+O(t^{j+1}).
 \end{gathered}
\]
The last step uses that both heat polynomials have constant term one.
The update therefore cancels this difference

\[
 U_t(A)-U_t(B)=\tfrac12(t^jv-t^jv)+O(t^{j+1})=O(t^{j+1}).
\]
Equation~\eqref{uniform:eq:formal-marginal} gives $U_t(C)=C\pmod{t^m}$.
Starting with $z_1-C=O(t)$, one further coefficient stabilizes at each
update. Section~\ref{app:weighted-updates} justifies these operations on
the true iterates.
\end{proof}

The midpoint and transition coefficients follow by passing the same
endpoint polynomial through Gaussian averaging. In the finite polynomial
algebra above, put
\[
 W(t)=e^{tL_h/8}(e^{C(t)}),\qquad
 \mathsf T(t)g=e^{C(t)}e^{tL_h/4}(e^{C(t)}g).
\]
The first represents the midpoint root divided by $h$. For the exact
transition, $P_tu_t=he^{-\phi_t}$ gives
\begin{equation}\label{computation:eq:transition-conjugation}
 T_tg=\frac{P_t(u_tg)}{P_tu_t}
     =e^{\phi_t}P_t^h(e^{\phi_t}g).
\end{equation}
This gives the formal transition expansion $\mathsf T(t)$ used in
Section~\ref{development:sec:langevin}. We use marginal symmetry to determine
the leading midpoint bias and the quadratic transition coefficient. In
\eqref{uniform:eq:formal-marginal}, $e^{-C(t)}=e^{tL_h/4}(e^{C(t)})$.
Applying the inverse polynomials gives
\begin{equation}\label{uniform:eq:formal-symmetry}
 \begin{gathered}
 W(-t)=e^{-tL_h/8}(e^{-C(t)})
       =e^{-tL_h/8}e^{tL_h/4}(e^{C(t)})=W(t),\\
 \mathsf T(-t)\mathsf T(t)g
 =e^{-C}e^{-tL_h/4}\bigl(e^{-C}e^C e^{tL_h/4}(e^Cg)\bigr)=g .
 \end{gathered}
\end{equation}
These identities are modulo $t^m$. Adjacent multiplication factors
cancel before the heat polynomials do. None is commuted through $L_h$.
For $m\ge3$, write $B_k=[t^k]\mathsf T(t)$.
Use $c_2=0$, $L_h1=a$ and $L_ha=\mathcal Da+a^2$ to obtain
\begin{equation}\label{uniform:eq:formal-readouts}
 \begin{gathered}
 [t^2]W=\tfrac12c_1^2+\tfrac18L_hc_1+\tfrac1{128}L_h^21
       =\frac{a^2-L_ha}{128}=-\frac{\mathcal Da}{128},\\
 B_1=L_h/4+2c_1=\mathcal D/4,\qquad 2B_2=B_1^2 .
 \end{gathered}
\end{equation}
Indeed $[t^2]\{\mathsf T(-t)\mathsf T(t)\}=2B_2-B_1^2=0$.

\subsection{Analytic remainder estimates}\label{app:weighted-updates}
Matching coefficients does not yet bound the error in the actual
updates. We must justify exponentiation, Gaussian averaging and taking
a logarithm while keeping the same remainder order. When the score is
unbounded, we also need growth bounds to control the exponential and
reciprocal terms.

For $\alpha\in\{1/2,1\}$ put
$P_t^\alpha v=\rho^{-\alpha}P_t(\rho^\alpha v)$ and
$G_\alpha v=(4\rho^\alpha)^{-1}\Delta(\rho^\alpha v)$.
Thus $P_t^{1/2}=P_t^h$ and $G_{1/2}=L_h/4$.
The weight $\rho$ is used in the first update, and $h$ in later updates.
This notation lets us control both Gaussian averages together.

\begin{lemma}[Relative heat bounds]\label{uniform:lem:relative-heat-bounds}
Suppose $\rho=e^{-V}$ satisfies the \hyperref[main:regularity-base]{base assumption}. Put $\sigma=\nabla\log\rho$ and
$\mathcal W=1+|\sigma|^2$. For $1\le p<\infty$ and sufficiently small $t$,
\[
 \|P_t^\alpha v\|_{L^p(\rho)}\le C_p\|v\|_{L^{2p}(\rho)},\qquad
 |\log P_t^\alpha(e^z)(x)|\le C't\mathcal W(x)
 \quad\text{if }|z(x)|\le Ct\mathcal W(x).
\]
\end{lemma}
\begin{proof}
Write $\ell=\log\rho$. Apply Jensen under the Gaussian probability
law $p_t(z)\dd z$, then set $y=x+z$ and use $p_t(-z)=p_t(z)$.
Integration in the starting point gives
\[
 \int\rho|P_t^\alpha v|^p
 \le\int\rho(y)|v(y)|^p
 \left\{\int p_t(z)e^{(1-\alpha p)(\ell(y+z)-\ell(y))}\dd z\right\}\dd y.
\]
In \eqref{core:eq:gaussian-integral}, take
$c=(1-\alpha p)\sigma(y)$ and
$\lambda=1-|1-\alpha p|Lt/2$, with $L=\|D^2V\|_\infty$.
For small $t$, $\lambda\ge1/2$, so the braces are bounded by
$C_pe^{C_pt|\sigma(y)|^2}$. Consequently
\[
 \begin{aligned}
 \|P_t^\alpha v\|_{L^p(\rho)}^p
 &\le C_p\int\rho|v|^p e^{C_pt|\sigma|^2}\\
 &\le C_p\left(\int\rho|v|^{2p}\right)^{1/2}
              \left(\E_\rho e^{2C_pt|\sigma|^2}\right)^{1/2}.
 \end{aligned}
\]
Lemma~\ref{core:lem:score-moments} bounds the last factor for small $t$.
Taking the $p$th root proves the norm bound.
For the log bound, Lipschitz continuity of $\sigma$ gives
$\mathcal W(x+y)\le2\mathcal W(x)+2L^2|y|^2$, hence
$|z(x+y)|\le2Ct\mathcal W(x)+2CL^2t|y|^2$.
In the exponent $z(x+y)+\alpha[\ell(x+y)-\ell(x)]$, the log-density
increment contributes $\alpha\sigma(x)\cdot y$ and a remainder bounded
by $\alpha L|y|^2/2$. Put
$K=\alpha L/2+2CL^2t$. The terms $\pm2Ct\mathcal W(x)$ are
independent of $y$ and pull out of the logarithmic average.
Completing the Gaussian square gives
\[
 \begin{aligned}
 -2Ct\mathcal W(x)-\tfrac d2\log(1+Kt)
  +\frac{t\alpha^2|\sigma(x)|^2}{4(1+Kt)}
 &\le\log P_t^\alpha(e^z)(x)\\
 &\le2Ct\mathcal W(x)-\tfrac d2\log(1-Kt)
  +\frac{t\alpha^2|\sigma(x)|^2}{4(1-Kt)}.
 \end{aligned}
\]
Both bounds are $O(t\mathcal W(x))$ for small $t$.
\end{proof}

A coefficient of time degree $k$ uses at most $2k$ spatial derivatives.
We track the derivatives left for each remaining heat step, and check
that the coefficients have enough moments to bound the remainders.

\begin{lemma}[Coefficient regularity]\label{uniform:lem:coefficient-regularity}
\label{computation:lem:coefficient-regularity}
Fix $m\ge1$ and $s\ge0$. Under the integral assumptions of
Theorem~\ref{main:fixed-updates}, every degree-$k$ scalar coefficient of the marginal recursion or finite
updates uses log-density derivatives through order $2k$
and belongs to every finite $L^p(\rho)$.
Under $a,b\in X_{s+2m-2}$, these coefficients satisfy
\begin{equation}\label{computation:eq:coefficient-regularity}
 v_k\in X_{s+2m-2k}\quad(1\le k<m),\qquad v_0\text{ is constant}.
\end{equation}
This includes $c_k$, $E_k=[t^k]e^{C(t)}$, the update coefficients
$z_{j,k}$ and the coefficients of their finite exponential polynomials.
In either setting, $G_\alpha^{m-k}v_k$ belongs to every finite
$L^p(\rho)$, or to $X_s$, respectively.
\end{lemma}
\begin{proof}
Write $\ell=\log\rho$. Let $\mathcal P_0=\mathbb R$ and, for $r\ge1$,
let $\mathcal P_r$ be the polynomials in derivatives $\partial^\beta\ell$
with $1\le|\beta|\le r$. Products keep the larger derivative index, whereas a spatial
derivative increases it by one:
\[
 \mathcal P_r\mathcal P_q\subseteq\mathcal P_{\max(r,q)},\qquad
 \partial_i\mathcal P_r\subseteq\mathcal P_{r+1},\qquad
 G_\alpha=\tfrac14\Delta+\tfrac\alpha2\sigma\cdot\nabla
              +\tfrac\alpha4\Div\sigma+\tfrac{\alpha^2}4|\sigma|^2.
\]
Thus $G_\alpha\mathcal P_r\subseteq\mathcal P_{r+2}$.
Each heat power contributes one time degree and at most two spatial
derivatives while products add time degrees. Starting from constants gives
\[
 v_k\in\mathcal P_{2k},\qquad
 G_\alpha^{m-k}v_k\in\mathcal P_{2m}.
\]
Derivatives of $\ell$ of orders $2,\ldots,2m$ are bounded. Only
$\sigma$ can grow. The exponential score bound in
Lemma~\ref{core:lem:score-moments} therefore makes these polynomials
integrable to every finite power.

For uniform estimates, track instead how many bounded derivatives
remain. The first heat action on a constant gives
\[
 L_h1=a,\qquad 4G_1 1=2a+2|b|^2,\qquad
 G_\alpha^j1\in X_{s+2m-2j}\quad(1\le j\le m).
\]
The first action uses no derivatives of $a,b$. Each subsequent action
uses two. For positive-degree inputs and products, the corresponding rules are
\[
 \begin{gathered}
 G_\alpha^j:X_{s+2m-2q}\longrightarrow X_{s+2m-2(q+j)}
                    \quad(q\ge1,\ q+j\le m),\\
 X_{s+2m-2k_1}\,X_{s+2m-2k_2}
 \subseteq X_{s+2m-2\max(k_1,k_2)}
 \subseteq X_{s+2m-2(k_1+k_2)}
                    \quad(k_1,k_2\ge1,\ k_1+k_2\le m).
 \end{gathered}
\]
Here $X_r\subseteq X_{r'}$ for $r\ge r'$, since fewer derivatives
are required in the latter space. Induction through products and heat powers proves
\eqref{computation:eq:coefficient-regularity} and leaves
$G_\alpha^{m-k}v_k\in X_s$.
The stronger assumption $\sigma=2b\in X_{s+2m-1}$ implies the same
bounds because $a=\Div b+|b|^2$.
\end{proof}

A coefficient already multiplied by $t^k$ only needs a heat expansion
through degree $m-k-1$. The following integral formula produces those
terms and controls the discarded part.

\begin{lemma}[Relative heat Taylor formula]\label{uniform:lem:calculus}
For a coefficient $v_k$ in Lemma~\ref{uniform:lem:coefficient-regularity},
including the constant $v_0$, put $N=m-k$. Then
\begin{equation}\label{uniform:eq:coefficient-heat}
 P_t^\alpha v_k-\sum_{j=0}^{N-1}\frac{t^j}{j!}G_\alpha^jv_k
 =\frac1{(N-1)!}\int_0^t(t-u)^{N-1}
                     P_u^\alpha G_\alpha^Nv_k\dd u .
\end{equation}
In the integral setting its $L^p(\rho)$ norm is at most
$C_pt^N\|G_\alpha^Nv_k\|_{L^{2p}(\rho)}/N!$.
In $X_s$, use the uniform heat bound with the same derivative count.
For $P_t^h$, $r\ge0$, $v\in X_{s+2r+2}$ and $a,b\in X_{s+2r}$,
the same formula with $N=r+1$ has remainder bounded by
$Ct^{r+1}\|L_h^{r+1}v\|_{X_s}/[4^{r+1}(r+1)!]$.
\end{lemma}
\begin{proof}
The identity is the ordinary Taylor formula in time for a conjugated
heat average. Conjugation gives
\[
 \partial_uP_u^\alpha v
 =\rho^{-\alpha}P_u\Delta(\rho^\alpha v)/4
 =P_u^\alpha G_\alpha v,
 \qquad
 \partial_u^{j+1}P_u^\alpha v_k=P_u^\alpha G_\alpha^{j+1}v_k.
\]
Taylor's integral remainder therefore gives
\eqref{uniform:eq:coefficient-heat}. Lemma~\ref{uniform:lem:relative-heat-bounds}
bounds its integrand uniformly for $0\le u\le t$. For example, in the integral setting the norm estimate is
\[
 \begin{aligned}
 \|\text{remainder}\|_{L^p(\rho)}
 &\le\frac1{(N-1)!}\int_0^t(t-u)^{N-1}
       \|P_u^\alpha G_\alpha^Nv_k\|_{L^p(\rho)}\dd u\\
 &\le C_p\|G_\alpha^Nv_k\|_{L^{2p}(\rho)}
              \frac{t^N}{N!}.
 \end{aligned}
\]
The last step integrates the scalar kernel:
$\int_0^t(t-u)^{N-1}\dd u=t^N/N$.

For unbounded-score inputs, we justify the time derivatives by inserting
spatial cutoffs. At fixed $x$, bounded log curvature dominates each
differentiated integrand by a polynomial times
$e^{C_x|y-x|+C|y-x|^2}$ before Gaussian integration. Choose $t_0$ with
$Ct_0\le1/2$. For $0<u\le t_0$,
\[
 p_u(y-x)e^{C|y-x|^2}
 \le(\pi u)^{-d/2}e^{-|y-x|^2/(2u)}.
\]
The remaining Gaussian decay absorbs the polynomial and linear
exponential factors. This justifies the cutoff limits and time derivatives
for $u>0$. The Gaussian approximate identity gives continuity at zero.
Lemma~\ref{uniform:lem:coefficient-regularity} supplies the moments of
$G_\alpha^Nv_k$ required by the norm bound.

For uniform inputs, Lemma~\ref{uniform:lem:duhamel} and the standard
semigroup Taylor formula \cite[Lemma II.1.3(iv)]{EN00} give the same
identity in $X_s$. For weight $\rho=h^2$, bounded $h$ and $\int\rho=1$
give $0<\|\rho\|_2<\infty$. Apply that lemma with weight
$\rho/\|\rho\|_2$. The constant cancels from the relative heat ratio.
Its log gradient and relative Laplacian are $2b$ and
$2a+2|b|^2$. The derivative bounds in
Lemma~\ref{uniform:lem:coefficient-regularity} verify each generator
input for either weight.
For the final, arbitrary-test bound,
\[
 L_h^jv\in X_{s+2(r-j)+2}\quad(0\le j\le r),\qquad
 L_h^{r+1}v\in X_s.
\]
The same Taylor formula, with $G_{1/2}=L_h/4$, proves the stated bound.
\end{proof}

The heat step is now controlled. We still have to check that composing
it with exponentiation and logarithm preserves the remainder order.
The pointwise growth bound below keeps those nonlinear operations
integrable throughout any fixed number of updates.

\begin{lemma}[Expansions of the finite updates]\label{uniform:lem:iterate-taylor}
For the Gaussian density iterates $q_{t,j}$, $j\ge1$, put
$z_j=\tfrac12\log(\rho/q_{t,j})$ as in
\eqref{uniform:eq:logfactor-update}.
Under the integral assumptions of Theorem~\ref{main:fixed-updates}, each
fixed $z_j$ has an expansion through degree $m-1$ with
$O_{L^p(\rho)}(t^m)$ remainder for every finite $p$, and
$|z_j(x)|\le C_jt(1+|\sigma(x)|^2)$.
Under $a,b\in X_{s+2m-2}$, the remainder is $O_{X_s}(t^m)$.
The coefficients are those obtained from the finite update algebra above.
\end{lemma}
\begin{proof}
We propagate the expansion through the log-factor update
$z_{j+1}=\tfrac12\{z_j-\log P_t^h(e^{z_j})\}$.
At each step we retain powers below $t^m$ and bound the discarded part.
The pointwise bound controls exponentiation even when the coefficients
are unbounded.

Write $[\,\cdot\,]_{<m}$ for truncation at degree $m-1$. Suppose
\[
 z_j=\zeta_j(t)+O_{L^p(\rho)}(t^m)\quad\text{for every finite }p,
 \qquad |z_j|\le C_jt\mathcal W,\qquad
 \zeta_j(t)=\sum_{k=1}^{m-1}t^kz_{j,k}.
\]
Here $\mathcal W=1+|\sigma|^2$. For each fixed $(j,p)$, only finitely
many larger moment exponents are used below, so their small-time
thresholds have a positive minimum.

\emph{Exponentiation.}
Taylor's formula and the pointwise bound give
\[
 \left|e^{z_j}-\sum_{r=0}^{m-1}\frac{z_j^r}{r!}\right|
 \le\frac{|z_j|^m}{m!}e^{|z_j|},\qquad
 \||z_j|^me^{|z_j|}\|_{L^p(\rho)}
 \le C_j^mt^m\|\mathcal W^me^{C_jt\mathcal W}\|_{L^p(\rho)}=O(t^m).
\]
The last bound is Lemma~\ref{core:lem:score-moments}.
To replace the actual powers by coefficient powers, use
\begin{equation}\label{uniform:eq:power-substitution}
 A^r-B^r=(A-B)\sum_{a=0}^{r-1}A^aB^{r-1-a}.
\end{equation}
For $A=z_j$, $B=\zeta_j$, both factors are $O_{L^q(\rho)}(t)$ for
every finite $q$. H\"older and the induction hypothesis therefore give
$z_j^r-\zeta_j^r=O_{L^p(\rho)}(t^{m+r-1})$ for $r\ge1$.
Discarded coefficient terms of degree at least $m$ are also $O(t^m)$,
by Lemma~\ref{uniform:lem:coefficient-regularity}. Thus
\[
 E^{(j)}(t)=\left[\sum_{r=0}^{m-1}\frac{\zeta_j(t)^r}{r!}\right]_{<m}
          =\sum_{k=0}^{m-1}t^kv_k,\qquad
 e^{z_j}=E^{(j)}+O_{L^p(\rho)}(t^m),\quad v_0=1.
\]

\emph{Heat averaging.}
Put $H=P_t^h(e^{z_j})$ and expand each coefficient of $E^{(j)}$:
\[
 H^{(j)}(t)=\sum_{k+r<m}\frac{t^{k+r}}{r!}G_{1/2}^rv_k,
 \qquad H=H^{(j)}+O_{L^p(\rho)}(t^m).
\]
The indices $k,r$ are nonnegative. For $v_k$, the heat remainder in
Lemma~\ref{uniform:lem:calculus} is $O(t^{m-k})$, hence $O(t^m)$
after multiplication by $t^k$.
Lemma~\ref{uniform:lem:relative-heat-bounds} carries the input remainder
from $L^{2p}(\rho)$ to $L^p(\rho)$.
We also need that this actual heat average is close to one. Since
$|e^{z_j}-1|\le C_jt\mathcal W e^{C_jt\mathcal W}$,
\[
 H-1=P_t^h(e^{z_j}-1)+(P_t^h1-1)=O_{L^p(\rho)}(t).
\]
The two terms use the relative heat bound and the constant-input case
of Lemma~\ref{uniform:lem:calculus}, respectively.

\emph{Logarithm.}
Taylor's formula at one gives
\[
 \log H=\sum_{r=1}^{m-1}\frac{(-1)^{r-1}}r(H-1)^r+\mathcal R_m(H),
 \qquad |\mathcal R_m(H)|\le\frac{|H-1|^m}{m}\max(1,H^{-m}).
\]
To control the logarithm near zero, use the pointwise heat bound:
\[
 -\log H\le|\log H|\le C'_jt\mathcal W,\qquad
 \|H^{-1}\|_{L^{2mp}(\rho)}
 \le\bigl(\E_\rho e^{2mpC'_jt\mathcal W}\bigr)^{1/(2mp)}\le C.
\]
The last inequality is the exponential score bound for small $t$.
Consequently
\[
 \bigl\||H-1|^mH^{-m}\bigr\|_{L^p(\rho)}
 \le\|H-1\|_{L^{2mp}(\rho)}^m
       \|H^{-1}\|_{L^{2mp}(\rho)}^m=O(t^m).
\]
The term without $H^{-m}$ is $O(t^m)$ as well.
Apply \eqref{uniform:eq:power-substitution} to $H-1$ and
$H^{(j)}-1$, both $O_{L^q(\rho)}(t)$, to obtain
\[
 L^{(j)}(t)=\left[\sum_{r=1}^{m-1}\frac{(-1)^{r-1}}r
                        (H^{(j)}(t)-1)^r\right]_{<m},\qquad
 \log H=L^{(j)}+O_{L^p(\rho)}(t^m).
\]
It follows that
$z_{j+1}=(\zeta_j-L^{(j)})/2+O_{L^p(\rho)}(t^m)$, exactly the
next formal update. Independently of this $L^p$ expansion, the exact
update preserves the pointwise bound:
\[
 |z_{j+1}|\le\tfrac12(|z_j|+|\log H|)
 \le\tfrac12(C_j+C'_j)t\mathcal W=:C_{j+1}t\mathcal W.
\]

For the base case, apply the same three operations to $z=0$ with
weight $\alpha=1$, using $z_1=-\tfrac12\log P_t^1 1$.
The coefficient heat formula supplies its polynomial and the log bound
supplies $|z_1|\le C_1t\mathcal W$. We now proceed inductively.

For uniform inputs, the normalized weight-$\rho$ generator identity gives
$z_1=O_{X_s}(t)$. On a small $X_s$ ball,
\[
 P_t^h(e^z)-1=(P_t^h1-1)+P_t^h(e^z-1)
                           =O_{X_s}(t+\|z\|_{X_s}).
\]
Composing with $\log$ gives $\|U_t(z)\|_{X_s}\le C(t+\|z\|_{X_s})$.
For each fixed update count $J$, choose $t$ small enough that the
bounds $C_jt$ stay in this ball for $j\le J$. The same three operations
now have Banach-algebra Taylor remainders $O_{X_s}(t^m)$.
Lemma~\ref{uniform:lem:uniform-operators} carries the input remainders,
and Lemma~\ref{uniform:lem:calculus} supplies the heat remainders.
\end{proof}

\subsection{Error bounds for the finite Sinkhorn iterates}\label{app:fixed-update-proof}
To estimate how close the $m$th iterate is to exact balancing, we
compute one more iterate. As in \eqref{main:iterate-marginal}, the
ratio $q_{t,m+1}/q_{t,m}$ is the marginal produced by the current
scaling divided by the desired marginal $\rho$. The two log scalings
agree through degree $m-1$, so $\log(q_{t,m+1}/q_{t,m})=O(t^m)$.
The stability estimates then give the error in the scaling itself.

\begin{proof}[Proof of Proposition~\ref{uniform:prop:potential-series} and Theorems~\ref{main:fixed-updates}, \ref{uniform:thm:iterations}]
\emph{The marginal error.}
The $m$th density iterate gives the proposed factor $v_m$. Write its
log correction relative to $h=\sqrt\rho$ as $z_m$,
\[
 \begin{gathered}
 v_m=\rho/\sqrt{q_{t,m}},\qquad
 z_m=\log(v_m/h)=\tfrac12\log(\rho/q_{t,m}),\\
 C(t)=\sum_{n=1}^{m-1}t^nc_n.
 \end{gathered}
\]
Here $c_n$ are selected by \eqref{uniform:eq:coefficient-recursion},
and $C=0$ when $m=1$. Define $z_{m+1}$ analogously.
Lemma~\ref{uniform:lem:iterate-taylor} realizes the formal stabilization
in Lemma~\ref{uniform:lem:finite-algebra} with controlled remainders.
Thus $z_m=C+O(t^m)$ and $z_{m+1}-z_m=O(t^m)$ in every finite
$L^p(\rho)$, or in $X_s$. The exact identities
\begin{equation}\label{uniform:eq:trial-remainder}
 \begin{gathered}
 \eta_m:=\frac{v_mP_tv_m}{\rho}
       =e^{z_m}P_t^h(e^{z_m})=\frac{q_{t,m+1}}{q_{t,m}},\\
 \log\eta_m=\Psi_t(z_m)=2(z_m-z_{m+1})
 \end{gathered}
\end{equation}
give $\log\eta_m=O_{L^p(\rho)}(t^m)$ for every finite $p$.
The pointwise bound $|\log\eta_m|\le C_mt(1+|\sigma|^2)$ from
Lemma~\ref{uniform:lem:iterate-taylor} and the exponential score moment
in Lemma~\ref{core:lem:score-moments} give
\[
 \|\eta_m-1\|_{L^p(\rho)}
 \le\|\log\eta_m\|_{L^{2p}(\rho)}
       \|e^{|\log\eta_m|}\|_{L^{2p}(\rho)}=O(t^m).
\]
Also $\|(-\log\eta_m)_+\|_{L^2(\rho)}
\le\|\log\eta_m\|_{L^2(\rho)}=O(t^m)$.

\emph{The factor error.}
These are exactly the two residual norms in
Lemma~\ref{core:lem:heat-energy}. For the Gaussian root, use
Lemma~\ref{core:lem:kernel-energy} and $|\sqrt\eta-1|\le|\eta-1|$.
Together they give
\begin{equation}\label{uniform:eq:correction-error}
 \begin{gathered}
 \|\phi_t-z_m\|_{L^2(\rho)}
 \le2\bigl(\|\eta_m-1\|_{L^2(\rho)}
           +\|(-\log\eta_m)_+\|_{L^2(\rho)}\bigr)=O(t^m),\\
 \|P_{t/2}(u_t-v_m)\|_2
 \le\|\eta_m-1\|_{L^2(\rho)}=O(t^m).
 \end{gathered}
\end{equation}
Together with $z_m=C+O(t^m)$ this proves the integral coefficient estimate.
For uniform inputs, $z_m=O_{X_s}(t)$ lies in the ball of
Theorem~\ref{uniform:thm:generator}. Applying its residual bound to
$\Psi_t(z_m)=\log\eta_m$ loses no further derivatives and gives
\begin{equation}\label{uniform:eq:uniform-correction-error}
 \|\phi_t-z_m\|_{X_s}+\|\phi_t-C(t)\|_{X_s}=O(t^m).
\end{equation}

\emph{The density error.}
For the density roots, recall $\sqrt{q_t}=P_tu_t$ and
$\sqrt{q_{t,m}}\eta_m=P_tv_m$. Thus the exact split is
\[
 \sqrt{q_{t,m}}-P_tu_t
   =\sqrt{q_{t,m}}(1-\eta_m)+P_t(v_m-u_t).
\]
Since $\sqrt{q_{t,m}}=he^{-z_m}$,
\[
 \|\sqrt{q_{t,m}}(1-\eta_m)\|_2
 \le\|e^{-z_m}\|_{L^4(\rho)}\|1-\eta_m\|_{L^4(\rho)}=O(t^m).
\]
The pointwise bound in Lemma~\ref{uniform:lem:iterate-taylor}
bounds the first factor. Heat contraction and
\eqref{uniform:eq:correction-error} control the other term.
Lemma~\ref{core:lem:smoothed-factor} gives
$\|\sqrt{q_t}\|_2=\|P_tu_t\|_2\to1$.
Lemma~\ref{core:lem:normalize-roots}, anchored at this exact root, gives
\[
 H(\bar q_{t,m},\bar q_t)
 \le\frac{2\|\sqrt{q_{t,m}}-\sqrt{q_t}\|_2}{\|\sqrt{q_t}\|_2}=O(t^m).
\]

\emph{Potential, score and cost.}
Insert the factor error into
\[
 \log(q_{t,m}/q_t)=-2(z_m-\phi_t),\qquad
 f_{t,m}-f_t=-\tfrac t2\log(q_{t,m}/q_t)=t(z_m-\phi_t).
\]
Exponentiating and differentiating the first identity gives the uniform
density and score bounds. Multiplying the factor error by $t$ gives
$\|f_{t,m}-f_t\|_{L^2(\rho)}=t\|z_m-\phi_t\|_{L^2(\rho)}=O(t^{m+1})$.
Likewise $R_{t,m}=t(\phi_t-C(t))$ is $O(t^{m+1})$ in $L^2(\rho)$
or $X_s$, proving \eqref{uniform:eq:differentiated-series-remainder}. Integrate
$\mathcal C_t=2\E_\rho f_t$ for the cost expansion.
\end{proof}

\subsection{Mean coefficients and the quartic correction}\label{tech:coefficient-readouts}
The cost depends only on spatial averages of the potential coefficients.
These averages can be simpler to calculate than the full coefficients.
We differentiate the finite marginal equation and average it under
$\rho$: the transition preserves that average, and the divergence term
integrates to zero. This gives a recursion for the mean coefficients
and the quartic cost correction.
\begin{lemma}[Differentiating the coefficient equation]\label{uniform:lem:coefficient-response}
Under the hypotheses of Proposition~\ref{uniform:prop:potential-series},
let $C(t)=\sum_{n=1}^{m-1}t^nc_n$ and let $C'(t)$ denote its formal derivative.
Then, modulo $t^{m-1}$,
\begin{equation}\label{uniform:eq:coefficient-response}
 (I+\mathsf T(t))C'(t)
 =-\tfrac14\mathsf T(t)\bigl(a+\mathcal DC(t)+|\nabla C(t)|^2\bigr).
\end{equation}
The mean coefficients satisfy
\begin{equation}\label{uniform:eq:mean-coefficients}
 \E_\rho c_1=I(\rho)/32,\qquad
 \E_\rho c_n=-\frac1{8n}\sum_{j+k=n-1}
                  \E_\rho[\nabla c_j\cdot\nabla c_k]
                  \quad(2\le n<m),
\end{equation}
where $j,k\ge1$.
\end{lemma}
\begin{proof}
Put $F=e^{C(t)}$. Differentiate the finite marginal identity
$F e^{tL_h/4}(F)=1$, using $L_h e^{tL_h/4}=e^{tL_h/4}L_h$. Its three factors give
\[
 \begin{aligned}
 0&=C'F e^{tL_h/4}(F)+F e^{tL_h/4}(FC')+\tfrac14F e^{tL_h/4}(L_hF)\\
  &=C'+\mathsf T(t)C'+\tfrac14\mathsf T(t)\bigl(F^{-1}(L_hF)\bigr).
 \end{aligned}
\]
The product rule for $L_h=\mathcal D+a$ gives
$F^{-1}(L_hF)=a+\mathcal DC+|\nabla C|^2$, proving
\eqref{uniform:eq:coefficient-response}. 

For coefficient functions $u,v$,
\[
 \rho(uL_hv-vL_hu)=\Div[\rho(u\nabla v-v\nabla u)].
\]
The field and its divergence are integrable by
Lemma~\ref{uniform:lem:coefficient-regularity}, so Lemma~\ref{core:lem:cutoff}
makes the integral zero. Thus $L_h$ and the symmetric product
$\mathsf T(t)$ are symmetric under $\rho$. The marginal equation
\eqref{uniform:eq:formal-marginal} gives $\mathsf T(t)1=1\pmod{t^m}$, hence
\[
 \E_\rho[\mathsf T(t)g]
       =\langle\mathsf T(t)1,g\rangle_\rho=\E_\rho g,
 \qquad \rho\mathcal DC=\Div(\rho\nabla C).
\]
These are coefficientwise identities. The coefficient functions and
their required derivatives have polynomial score growth in the integral
case and are bounded in the uniform case, by
Lemma~\ref{uniform:lem:coefficient-regularity}. Both $\rho\nabla C$ and
$\Div(\rho\nabla C)=\rho\mathcal DC$ are integrable coefficientwise.
Lemma~\ref{core:lem:cutoff} therefore gives
$\E_\rho\mathcal DC=\int\Div(\rho\nabla C)=0$, and
\begin{equation}\label{uniform:eq:mean-response}
 2\E_\rho C'=-\tfrac14\E_\rho a-\tfrac14\E_\rho|\nabla C|^2
            =\frac{I(\rho)}{16}-\tfrac14\E_\rho|\nabla C|^2.
\end{equation}
The constant term gives $2\E_\rho c_1=I(\rho)/16$. For $n\ge2$,
the coefficient of $t^{n-1}$ is
\[
 2n\E_\rho c_n
 =-\tfrac14\sum_{j+k=n-1}\E_\rho[\nabla c_j\cdot\nabla c_k],
\]
which is \eqref{uniform:eq:mean-coefficients}.
\end{proof}

To recover the pointwise quartic correction as well, we extract the
quadratic coefficient of the differentiated equation. The cost
coefficient then follows by averaging, without another expansion.

\begin{proof}[Proof of Example~\ref{uniform:ex:quartic-potential}]
Use $C(t)=tc_1+t^3c_3\pmod{t^4}$ and
$\mathsf T(t)=I+tB_1+t^2B_2\pmod{t^3}$, with
$B_1=\mathcal D/4$ and $B_2=\mathcal D^2/32$ from
\eqref{uniform:eq:formal-readouts}. Since $C'=c_1+3t^2c_3$,
the degree-two terms of \eqref{uniform:eq:coefficient-response} pair as
\[
 2(3c_3)+B_2c_1
 =-\frac14\bigl(|\nabla c_1|^2+B_1(\mathcal Dc_1)+B_2a\bigr).
\]
Substitute $B_1,B_2$ and $c_1=-a/8$. The two terms on the right
involving $\mathcal D^2a$ cancel:
\[
 6c_3-\frac{\mathcal D^2a}{256}
 =-\frac14\left(\frac{|\nabla a|^2}{64}
                    -\frac{\mathcal D^2a}{32}+\frac{\mathcal D^2a}{32}\right)
 =-\frac{|\nabla a|^2}{256}.
\]
This gives the displayed $c_3$. The mean identity
\eqref{uniform:eq:mean-coefficients} at $n=1,3$ gives
\[
 2\E_\rho c_1=I(\rho)/16,\qquad
 2\E_\rho c_3=-\tfrac1{12}\E_\rho|\nabla c_1|^2
             =-\E_\rho|\nabla a|^2/768,
\]
which proves the cost coefficients.
\end{proof}
\par\Needspace{4\baselineskip}\section{Diffusion operator estimates}\label{tech:diffusion}
A Gaussian walk approximates a diffusion through the mean and spread of
its small steps. We first identify those leading terms for the kernel
normalizations in Appendix~\ref{app:computation}, then calculate the
finite-bandwidth error of one scaling update. Higher accuracy comes
from expanding the balanced transition itself. The final flow estimate
lets us repeat a one-step error bound over a fixed time interval.
Retain $b=\nabla\log\sqrt\rho$, $a=\Delta\sqrt\rho/\sqrt\rho$ and
$X_s=C_{\rm ub}^s$.

\subsection{Generator calculations}\label{app:diffusion-limit-proof}

At a given heat time, the endpoint factor determines the drift of the
Gaussian conditional average. We therefore identify the factor produced
by one update before comparing the normalizations.

Recall the log scaling $z_j$ and update $U_\varepsilon$ from
\eqref{uniform:eq:logfactor-update}. The initial weight $\rho$ has
log gradient $2b$ and relative
Laplacian $2a+2|b|^2$. Apply \eqref{uniform:eq:linear-heat-log} to
that weight, up to a harmless constant normalization, and then to $h$.
For $a,b\in X_s$ and fixed $w\in X_s$, this gives
\begin{equation}\label{uniform:eq:first-update}
 \begin{gathered}
 z_1=-\varepsilon(a+|b|^2)/4+o_{X_s}(\varepsilon),\\
 U_\varepsilon(\varepsilon w+o_{X_s}(\varepsilon))
                  =-\varepsilon a/8+o_{X_s}(\varepsilon).
 \end{gathered}
\end{equation}
Thus the second update recovers $c_1=-a/8$.

\begin{proof}[Proof of Proposition~\ref{main:diffusion-limit}]
Use the uniform case of Lemma~\ref{core:lem:conditional-taylor}.
For self-EOT the endpoint factor is $H_\varepsilon=u_\varepsilon$.
Theorem~\ref{uniform:thm:generator} in $X_1$ gives
$\nabla\log H_\varepsilon=b+\nabla\phi_\varepsilon\to b$ uniformly.
For $D_1$, the factor is $H_1=he^{z_1}$. Equation~\eqref{uniform:eq:first-update}
gives $z_1=O_{X_1}(\varepsilon)$, hence the same limiting
log gradient $b$. The common generator is therefore
$\Delta/4+b\cdot\nabla/2=\mathcal L$.
For KDE take $H=\rho$, log gradient $\sigma$ and kernel time
$t=\varepsilon/2$. The change of time is explicit:
\[
 \frac{Q_\varepsilon g-g}{\varepsilon}
 =\frac12\frac{K_{\varepsilon/2,\rho}g-g}{\varepsilon/2}
 \longrightarrow\frac18\Delta g+\frac14\sigma\cdot\nabla g.
\]
\end{proof}

\subsection{The leading bias in diffusion maps}\label{tech:diffusion-map-bias}
One update has the correct limiting diffusion but need not preserve
$\rho$ at positive bandwidth. We now identify its leading error. The
factor coefficient gives the bias in the invariant density directly. The conditional
covariance identity converts the same difference into a bias in the drift.
Recall $\gamma=a/4+|b|^2/2$ from
Proposition~\ref{computation:prop:dm-bias}.

\begin{proof}
Equation~\eqref{uniform:eq:first-update} gives
\[
 z_1=-\varepsilon(a+|b|^2)/4+o_{X_1}(\varepsilon),
 \qquad z_2=-\varepsilon a/8+o_{X_1}(\varepsilon).
\]
Theorem~\ref{uniform:thm:generator} gives
$\phi_\varepsilon=-\varepsilon a/8+o_{X_1}(\varepsilon)$.
The factor and marginal errors are therefore
\[
 z_1-\phi_\varepsilon=-\varepsilon\gamma/2+o_{X_1}(\varepsilon),\qquad
 \log(q_2/q_1)=2(z_1-z_2)=-\varepsilon\gamma+o_{X_1}(\varepsilon).
\]
The invariant ratio is proportional to $q_2/q_1$. Normalizing centers
its first coefficient, proving \eqref{computation:eq:dm-bias} in $X_1$.
Also $\E\gamma=\E a/4+\E|b|^2/2=-I(\rho)/16+I(\rho)/8=I(\rho)/16$.

For the transition put $v_1=-2(z_1-\phi_\varepsilon)$, so
$H_1=u_\varepsilon e^{-v_1/2}$.

Along the path $H^{(r)}=u_\varepsilon e^{-rv_1/2}$ from
Section~\ref{main:approximate-walks}, the log gradients have a
common bound independent of $r\in[0,1]$ and small $\varepsilon$.
Put $R_\varepsilon=v_1-\varepsilon\gamma=o_{X_1}(\varepsilon)$.
Bilinearity and Lemma~\ref{core:lem:uniform-gaussian} give
\[
 \begin{aligned}
 \operatorname{Cov}_{K_{\varepsilon,H^{(r)}}}(f,v_1)
 &=\varepsilon\operatorname{Cov}_{K_{\varepsilon,H^{(r)}}}(f,\gamma)
       +O_\infty(\varepsilon\Lip(f)\|\nabla R_\varepsilon\|_\infty)\\
 &=\tfrac{\varepsilon^2}{2}\nabla f\cdot\nabla\gamma
                            +o_\infty(\varepsilon^2).
 \end{aligned}
\]
The covariance limit is uniform over this entire family $H^{(r)}$.
Integrate against $-1/2$ in \eqref{computation:eq:tilt} to obtain
$D_1f-T_\varepsilon f=-\varepsilon^2\nabla\gamma\cdot\nabla f/4
+o_\infty(\varepsilon^2)$.
Finally \eqref{computation:eq:dm-bias} gives
$\nabla\log(\rho_1/\rho)=-\varepsilon\nabla\gamma+o_\infty(\varepsilon)$,
identifying the same invariant-law correction in the drift.
\end{proof}

\subsection{Higher-order expansion of the self-EOT transition operator}
Recall from \eqref{computation:eq:transition-conjugation} that
$T_tg=e^{\phi_t}P_t^h(e^{\phi_t}g)$, with $\phi_t=\log(u_t/h)$.
We therefore expand two factors and one Gaussian average. The quadratic
term gives Langevin accuracy, while the longer expansion permits
higher-order Laplacian approximation.

Fix $p\ge2$ and suppose $b=\nabla\log h\in X_{2p+1}$ and $\rho=h^2$ has
finite second moment. Set $a=\Delta h/h$ and
$L_h=\Delta+2b\cdot\nabla+a$.
Let $c_1,\ldots,c_p$ be the coefficients of
\eqref{uniform:eq:coefficient-recursion}, and define the multiplication
functions
\[
 E_j=[t^j]\exp\!\left(\sum_{n=1}^p t^n c_n\right),\qquad E_0=1.
\]

The coefficient regularity is supplied by Lemma~\ref{computation:lem:coefficient-regularity}
with $m=p+1$, $s=0$. In the formula below, $i,j,\ell$ record the
powers supplied by the left factor, heat step and right factor. Their
sum is the total bandwidth power.
\begin{lemma}[Transition expansion]\label{computation:lem:operator-series}
For $g\in X_{2p+2}$, there are differential operators
\begin{equation}\label{computation:eq:operator-coefficients}
 B_k g=\sum_{i+j+\ell=k}\frac{E_i}{4^j j!}
                       L_h^j(E_\ell g),\qquad 0\le k\le p,
\end{equation}
with $B_0=I$, $B_1=\mathcal L$ and $B_2=\mathcal L^2/2$, such that
\begin{equation}\label{computation:eq:operator-series}
 \left\|T_\varepsilon g-\sum_{k=0}^p\varepsilon^k B_k g\right\|_\infty
       \le C_p\varepsilon^{p+1}\|g\|_{X_{2p+2}}.
\end{equation}
\end{lemma}
\begin{proof}
We replace the two endpoint factors by their coefficient polynomials,
then expand the remaining heat average. Bounding these errors separately
avoids differentiating the unknown factor.
Write $F_t=e^{\phi_t}$ in \eqref{computation:eq:transition-conjugation}.
Subtracting the leading potential terms and dividing by $t$ in
Proposition~\ref{uniform:prop:potential-series}, with $m=p+1$, gives
$\phi_t=\sum_{n=1}^pt^nc_n+O_\infty(t^{p+1})$.
Since $\phi_t$ and its coefficient polynomial are $O_\infty(t)$,
exponentiation yields $F_t=F_t^{(p)}+O_\infty(t^{p+1})$, where
$F_t^{(p)}=\sum_{j=0}^pt^jE_j$. Separate the two endpoint errors:
\[
 \begin{aligned}
 T_tg-F_t^{(p)}P_t^h(F_t^{(p)}g)
  &=(F_t-F_t^{(p)})P_t^h(F_tg)\\
  &\quad+F_t^{(p)}P_t^h((F_t-F_t^{(p)})g).
 \end{aligned}
\]
The factors and the $X_0$ heat operator are bounded, so both terms are
$O_\infty(t^{p+1})\|g\|_\infty$. Expand the polynomial part as
\[
 F_t^{(p)}P_t^h(F_t^{(p)}g)
       =\sum_{i,\ell=0}^p t^{i+\ell}E_iP_t^h(E_\ell g).
\]
Pairs with $i+\ell\ge p+1$ are already
$O_\infty(t^{p+1})\|g\|_\infty$ by bounded relative heat.
For $i+\ell\le p$, use the final bound of
Lemma~\ref{uniform:lem:calculus} with $s=0$, $r=p-i-\ell$ and
$v=E_\ell g$. Both derivative requirements hold,
\[
 a,b\in X_{2p}\subseteq X_{2r},\qquad
 E_\ell g\in X_{2p+2-2\ell}\subseteq X_{2r+2},
\]
using $E_0=1$ and $g\in X_{2p+2}$.
The heat remainder times $t^{i+\ell}E_i$ is at most
$Ct^{p+1}\|L_h^{r+1}(E_\ell g)\|_\infty
\allowbreak\le C't^{p+1}\|g\|_{X_{2p+2}}$. Collecting the finite powers gives
\eqref{computation:eq:operator-coefficients} and
\eqref{computation:eq:operator-series}.

These are the coefficients of $\mathsf T(t)$ in
\eqref{uniform:eq:formal-readouts}, with $\mathcal L=\mathcal D/4$. Its finite reversal identity gives
$B_0=I$, $B_1=\mathcal L$ and $B_2=\mathcal L^2/2$.
\end{proof}

\subsection{Regularity along the Langevin flow}
The fixed-time approximation repeats a one-step estimate on functions
$S_tf$. To reuse that estimate, their derivatives must stay bounded
throughout the time interval. We obtain this control by differentiating
the stochastic flow with respect to its starting point.

\begin{lemma}[Regularity of Langevin test functions]\label{tech:lem:langevin-regularity}
If $b\in X_6$ and $S_t=e^{t\mathcal L}$ with
$\mathcal L=\Delta/4+b\cdot\nabla/2$, then, for $f\in X_6$ and fixed $t_0$,
\[
 \sup_{t\le t_0}\|S_tf\|_{X_6}\le C_{t_0}\|f\|_{X_6}.
\]
\end{lemma}
\begin{proof}
The diffusion with generator
$\mathcal L=\Delta/4+b\cdot\nabla/2$ has the additive-noise flow
\[
 \begin{gathered}
 \Phi_t^x=x+\tfrac12\int_0^t b(\Phi_s^x)\dd s+\tfrac1{\sqrt2}B_t,\\
 D_x\Phi_t^x=I+\tfrac12\int_0^t Db(\Phi_s^x)D_x\Phi_s^x\dd s.
 \end{gathered}
\]
Here $B_t$ is standard Brownian motion. Gr\"onwall bounds the first flow
derivative uniformly in $x$. Differentiating again gives
\[
 \frac\dd{\dd t}D_x^2\Phi_t^x
 =\tfrac12Db(\Phi_t^x)D_x^2\Phi_t^x
   +\tfrac12D^2b(\Phi_t^x)[D_x\Phi_t^x,D_x\Phi_t^x],\qquad D_x^2\Phi_0^x=0.
\]
At order $k\ge2$, the only term involving $D_x^k\Phi_t^x$ is
$\tfrac12Db(\Phi_t^x)D_x^k\Phi_t^x$. Every other term contains only
lower derivatives of the flow and derivatives of $b$ of order at most
$k$. Since $D_x^k\Phi_0^x=0$, the same Gr\"onwall estimate bounds the
derivatives through order six by induction, uniformly in the initial
point and the Brownian path. These bounds justify differentiating
$S_tf(x)=\E f(\Phi_t^x)$ under the expectation. The chain rule gives
\[
 \sup_{t\le t_0}\|S_t f\|_{X_6}
                         \le C_{t_0}\|f\|_{X_6}.
\]
\end{proof}
\end{document}